\documentclass[11pt]{article}
\usepackage[a4paper,margin=1in]{geometry}
\usepackage[T1]{fontenc}
\usepackage{amsmath,amssymb,amsthm}
\usepackage{aliascnt}
\usepackage{algorithm,algpseudocode}
\usepackage{longtable,booktabs,array,needspace}
\usepackage{tikz}
\tikzset{paper edge/.style={draw=black,line width=.55pt},
paper vertex/.style={circle,draw=black,fill=black,inner sep=0pt,minimum size=3.4pt,line width=.5pt},
paper inserted/.style={paper vertex,fill=white,minimum size=3.8pt}}
\newcommand{\PaperPentagonCoordinates}{%
  \foreach \vertex/\vertexangle in {0/90,1/162,2/18,3/234,4/306}{%
    \coordinate (v\vertex) at (\vertexangle:1.2cm);
  }%
}
\newcommand{\PaperPentagonVertices}{%
  \foreach \vertex/\side in {0/above,1/above left,2/above right,3/below,4/below}{%
    \node[paper vertex,label={[inner sep=1.2pt]\side:$\vertex$}] at (v\vertex) {};
  }%
}

\newcommand{\PaperGraphVPanel}[1]{%
\begin{tikzpicture}[x=1cm,y=1cm,font=\footnotesize,line cap=round,line join=round,
  variable path/.style={paper edge,line width=.9pt,
    dash pattern=on 7pt off 2.6pt on .3pt off 2.6pt,dash phase=2pt}]
  \PaperPentagonCoordinates
  \draw[paper edge] #1;
  \draw[paper edge] (v1) -- (v3) -- (v0) -- (v4) -- (v2);
  \draw[variable path] (v1) --
    node[pos=.33,below left,inner sep=2.65pt] {$p$} (v4);
  \draw[variable path] (v2) --
    node[pos=.33,below right,inner sep=2.65pt] {$q$} (v3);
  \PaperPentagonVertices
\end{tikzpicture}%
}
\newcommand{\PaperGraphH}{\PaperGraphVPanel{(v0) -- (v1) -- (v2) -- cycle}}
\newcommand{\PaperGraphS}{\PaperGraphVPanel{(v0) -- (v2) -- (v1)}}
\newcommand{\PaperGraphR}{\PaperGraphVPanel{(v1) -- (v0) -- (v2)}}
\newcommand{\PaperGraphC}{\PaperGraphVPanel{(v1) -- (v2)}}
\newcommand{\PaperGraphAFamily}{%
\begin{tikzpicture}[x=1cm,y=1cm,font=\footnotesize,line cap=round,line join=round]
\foreach \variant/\offset/\firstedge/\secondedge in {
    0/0/-/-, 1/3.1/m03/m04, 2/6.2/m03/m13, 3/9.3/m01/m23, 4/12.4/m01/m23}{%
  \begin{scope}[xshift=\offset cm]
  \PaperPentagonCoordinates

  \draw[paper edge] (v0) -- coordinate[midway] (m01) (v1) -- (v2) -- cycle;
  \draw[paper edge] (v0) -- coordinate[pos=.23] (m03) (v3);
  \draw[paper edge] (v0) -- coordinate[pos=.23] (m04) (v4);
  \draw[paper edge] (v1) -- coordinate[midway] (m13) (v3);
  \draw[paper edge] (v1) -- (v4);
  \draw[paper edge] (v2) -- coordinate[pos=.23] (m23) (v3);
  \draw[paper edge] (v2) -- (v4);
  \ifnum\variant=4\relax
    \draw[paper edge] (v3) -- (v4);
  \fi

  \ifnum\variant>0\relax
    \node[paper inserted] at (\firstedge) {};
    \node[paper inserted] at (\secondedge) {};
  \fi
  \PaperPentagonVertices
  \node[font=\normalsize] at (0,-1.63)
    {\ifnum\variant=0\relax $\HH$\else $A_7^{\variant}$\fi};
  \end{scope}
}
\end{tikzpicture}%
}
\newcommand{\PaperSubdivisionMark}[3][]{%
  \path (#2.center) -- node[midway,paper inserted,#1] {} (#3.center);
}
\newcommand{\PaperTetrahedronSkeleton}{%
\coordinate (vA) at (-1.4,-0.9);
\coordinate (vB) at (1.4,-0.9);
\coordinate (vC) at (0,1.05);
\coordinate (vD) at (0,-0.25);
\draw[paper edge] (vA) -- (vB) -- (vC) -- cycle;
\draw[paper edge] (vA) -- (vD) -- (vB) (vD) -- (vC);
}
\newcommand{\PaperTetrahedronPanel}[1]{%
\begin{tikzpicture}[x=1.12cm,y=1.12cm,font=\footnotesize,line cap=round,line join=round]
\path[use as bounding box] (-1.8,-1.3) rectangle (1.8,1.4);
\PaperTetrahedronSkeleton
#1%
\node[paper vertex,label={below left:$A$}] at (vA) {};
\node[paper vertex,label={below right:$B$}] at (vB) {};
\node[paper vertex,label={above:$C$}] at (vC) {};
\node[paper vertex,label={below:$D$}] at (vD) {};
\end{tikzpicture}%
}
\newcommand{\PaperGraphTTriangle}{\PaperTetrahedronPanel{%
  \PaperSubdivisionMark{vA}{vB}\PaperSubdivisionMark{vB}{vC}\PaperSubdivisionMark{vC}{vA}}}
\newcommand{\PaperGraphTStar}{\PaperTetrahedronPanel{%
  \PaperSubdivisionMark{vD}{vA}\PaperSubdivisionMark{vD}{vB}\PaperSubdivisionMark{vD}{vC}}}
\newcommand{\PaperGraphP}{\PaperTetrahedronPanel{%
  \PaperSubdivisionMark[label={below:$x$}]{vA}{vB}
  \PaperSubdivisionMark[pos=.333333,label={right:$y$}]{vB}{vC}
  \PaperSubdivisionMark[pos=.666667,label={right:$z$}]{vB}{vC}
  \PaperSubdivisionMark[label={left:$w$}]{vC}{vD}}}
\newcommand{\PaperGraphTFamily}{%
  \begin{tabular}{@{}c@{\hspace{.85cm}}c@{\hspace{.85cm}}c@{}}
    \PaperGraphTTriangle & \PaperGraphTStar & \PaperGraphP \\[-2pt]
    $T_7^{\mathrm T}$ & $T_7^{\mathrm S}$ & $T_8^{\mathrm P}$
  \end{tabular}%
}
\newcommand{\PaperDoubleSquarePanel}[1]{%
  \begin{tikzpicture}[x=1.62cm,y=1.62cm,font=\footnotesize,line cap=round,line join=round,
                      every label/.style={inner sep=1.3pt}]
    \foreach \side/\sidesign in {1/-1,2/1}{%
      \coordinate (a\side) at ({\sidesign/2},.5);
      \coordinate (b\side) at ({\sidesign/2},-.5);
      \coordinate (u\side) at ({\sidesign*(1+sqrt(3))/2},0);
      \coordinate (v\side) at ({\sidesign*(.5+sqrt(3)/6)},0);
      \draw[paper edge] (a\side) -- (u\side) -- (b\side) -- (v\side) -- cycle;
    }
    \draw[paper edge] (a1) -- (a2) (b1) -- (b2);
    #1%
    \foreach \side/\outerlabel/\innerlabel in {1/left/right,2/right/left}{%
      \node[paper vertex,label={above:$a_\side$}] at (a\side) {};
      \node[paper vertex,label={below:$b_\side$}] at (b\side) {};
      \node[paper vertex,label={\outerlabel:$u_\side$}] at (u\side) {};
      \node[paper vertex,label={\innerlabel:$v_\side$}] at (v\side) {};
    }
  \end{tikzpicture}%
}
\newcommand{\PaperDoubleSquareEar}[1]{%
  \path (u#1) -- coordinate[midway] (z#1) (v#1);
  \draw[paper edge] (u#1) -- (z#1) -- (v#1);
  \node[paper inserted] at (z#1) {};
  \path (z#1) -- node[pos=.4,above=1.8pt,inner sep=0pt] {$z_{#1}$} (v#1);
}
\newcommand{\PaperDoubleSquareChords}[1][]{%
  \draw[paper edge,#1] (a1) -- (b1) (a2) -- (b2) (a1) -- (b2);
}
\newcommand{\PaperGraphHzero}{\PaperDoubleSquarePanel{}}
\newcommand{\PaperGraphJ}{\PaperDoubleSquarePanel{%
  \PaperDoubleSquareChords[dashed]
  \PaperDoubleSquareEar{1}\PaperDoubleSquareEar{2}%
}}
\newcommand{\PaperDoubleSquareDescendant}[1]{\PaperDoubleSquarePanel{%
  \PaperDoubleSquareChords
  \draw[paper edge] (u2) -- (v2);
  \ifnum#1=9\relax
    \PaperDoubleSquareEar{1}%
  \else
    \draw[paper edge] (u1) -- (v1);
  \fi
}}
\newcommand{\PaperDoubleSquarePair}[4]{%
  \begin{tabular}{@{}c@{\hspace{.4cm}}c@{}}
    \makebox[.4\linewidth]{#1} & \makebox[.4\linewidth]{#3}\\[-2pt]
    \(\displaystyle #2\) & \(\displaystyle #4\)
  \end{tabular}%
}
\newcommand{\PaperChainSkeletonTest}{%
\begin{tikzpicture}[x=1cm,y=1cm,font=\small,line cap=round,line join=round]
\foreach \panel/\offset in {0/0,1/5.4}{%
  \begin{scope}[xshift=\offset cm]
  \coordinate (hub) at (0,0);
  \coordinate (apex) at (0,1.40);
  \coordinate (leftbase) at (-1.21,-.70);
  \coordinate (rightbase) at (1.21,-.70);
  \draw[paper edge] (apex) -- (leftbase) -- (rightbase) -- cycle;
  \foreach \tip in {apex,leftbase,rightbase}{%
    \draw[paper edge,line width=1.05pt] (hub) -- (\tip);
    \ifnum\panel=0\relax
      \path (hub) -- node[midway,paper inserted] {} (\tip);
    \fi
  }
  \foreach \point in {hub,apex,leftbase,rightbase}{\node[paper vertex] at (\point) {};}
  \ifnum\panel=0\relax
    \node at (0,-1.10) {$R=T_7^{\mathrm{S}}$};
  \else
    \begin{scope}[every node/.style={inner sep=1.5pt}]
    \path (hub) -- node[midway,right] {$2$} (apex)
          (hub) -- node[midway,above left] {$2$} (leftbase)
          (hub) -- node[midway,above right] {$2$} (rightbase);
    \path (apex) -- node[midway,above left] {$1$} (leftbase)
          (apex) -- node[midway,above right] {$1$} (rightbase)
          (leftbase) -- node[midway,above] {$1$} (rightbase);
    \end{scope}
    \node at (0,-1.10) {$S=K_4$};
  \fi
  \end{scope}
}
\draw[paper edge,->,>=stealth] (1.75,0) -- (3.65,0);
\end{tikzpicture}%
}

\tikzset{
  paper neighborhood set/.style={draw=black!70,densely dotted,line width=.60pt,rounded corners=2pt},
  paper neighborhood cross/.style={paper edge,line width=1.30pt},
  paper neighborhood optional/.style={paper edge,dash pattern=on 2.3pt off 1.4pt}
}
\newcommand{\PaperNeighborhoodCandidate}[1]{%
  \draw[black,line width=.5pt] (#1) circle[radius=3.20pt];%
}
\newcommand{\PaperSevenNeighborhoodTest}[1]{%
\begin{tikzpicture}[x=1cm,y=1cm,font=\small,line cap=round,line join=round]
\coordinate (x) at (0,1.00);
\coordinate (y) at (0,-1.00);
\coordinate (z) at (0,1.96);
\foreach \point/\pos in {a/-1.92,c/-.66,d/.66,b/1.92}{%
  \coordinate (\point) at (\pos,0);
  \draw[paper edge,black!70] (x) -- (\point) (y) -- (\point);
}
\draw[paper edge,line width=.85pt] (z) -- (a) (z) -- (b);
\ifnum#1=1\relax
  \draw[paper neighborhood optional] (z) -- (c) (z) -- (d);
\else
  \draw[paper neighborhood optional] (x) -- (y);
  \draw[paper neighborhood cross,preaction={draw=white,line width=3pt}] (c) -- (d);
\fi
\draw[paper neighborhood set] (-2.44,-.27) rectangle (2.44,.27);
\node[anchor=south east,inner sep=1pt] at (2.44,.27) {$N_{xy}$};
\foreach \point/\side in {a/left,c/left,d/right,b/right}{%
  \node[paper vertex,label={\side:$\point$}] at (\point) {};
}
\foreach \point/\side in {x/above,y/below}{%
  \node[paper vertex,label={[label distance=1.5pt]\side:$\point$}] at (\point) {};
  \PaperNeighborhoodCandidate{\point}
}
\node[paper vertex,label={above:$z$}] at (z) {};
\end{tikzpicture}%
}

\newcommand{\PaperNeighborhoodEar}[2]{%
  \coordinate (z#1) at (#2,0);
  \draw[paper edge] (z#1) -- (u#1) (z#1) -- (v#1);
  \node[paper vertex] at (z#1) {};
  \node[anchor=south,inner sep=0pt,outer sep=0pt] at (#2,.20) {$z_{#1}$};
}
\newcommand{\PaperTwoSquareNeighborhood}[1]{%
\begin{tikzpicture}[x=1cm,y=1cm,font=\small,line cap=round,line join=round]
\foreach \topvertex/\bottomvertex/\side/\columnpos/\pairlabel in
  {u/v/1/-2.14/M,a/b/1/-.68/N,a/b/2/.68/N,u/v/2/2.14/M}{%
  \coordinate (\pairlabel\side) at (\columnpos,0);
  \coordinate (\topvertex\side) at (\columnpos,.43);
  \coordinate (\bottomvertex\side) at (\columnpos,-.43);
  \node[anchor=south,inner sep=0pt,outer sep=0pt] at (\columnpos,.625)
    {$\topvertex_{\side}$};
  \node[anchor=north,inner sep=0pt,outer sep=0pt] at (\columnpos,-.625)
    {$\vphantom{b_{\side}}\bottomvertex_{\side}$};
  \node[inner sep=0pt] at (\columnpos,1.22) {$\pairlabel_{\side}$};
}
\foreach \side in {1,2}{%
  \draw[paper edge] (u\side) -- (a\side) (u\side) -- (b\side)
    (v\side) -- (a\side) (v\side) -- (b\side);
}
\draw[paper neighborhood cross] (a1) -- (a2) (b1) -- (b2);
\draw[paper neighborhood optional] (a1) -- (b1) (a2) -- (b2) (a1) -- (b2);
\ifnum#1=8\relax
  \def\startvertices{u1,v1,u2,v2}
  \draw[paper neighborhood optional] (u1) -- (v1) (u2) -- (v2);
\else
  \PaperNeighborhoodEar{1}{-3.23}
  \ifnum#1=9\relax
    \def\startvertices{z1,u2,v2}
    \draw[paper neighborhood optional] (u2) -- (v2);
  \else
    \def\startvertices{z1,z2}
    \PaperNeighborhoodEar{2}{3.23}
  \fi
  \path (-3.51,0) -- (3.51,0);
\fi
\foreach \pair in {N1,N2}{%
  \draw[paper neighborhood set]
    ([xshift=-2.8mm,yshift=-10.7mm]\pair) rectangle ([xshift=2.8mm,yshift=9.7mm]\pair);
}
\foreach \point in {u1,v1,a1,b1,a2,b2,u2,v2}{\node[paper vertex] at (\point) {};}
\foreach \point in \startvertices{\PaperNeighborhoodCandidate{\point}}
\end{tikzpicture}%
}
\newcommand{\PaperNeighborhoodEight}{\PaperTwoSquareNeighborhood{8}}

\newcommand{\PaperNeighborhoodExceptional}[1]{%
\begin{tikzpicture}[x=1cm,y=1cm,font=\small,line cap=round,line join=round,
  ear edge/.style={paper edge,line width=.85pt}]
\coordinate (x) at (0,1.22);
\coordinate (y) at (0,-1.22);
\coordinate (a) at (-1.92,0);
\coordinate (b) at (-.67,0);
\coordinate (c) at (.67,0);
\coordinate (d) at (1.92,0);
\path (a) -- (b) coordinate[midway,yshift=7.8mm] (z);
\draw[paper neighborhood set] (-2.25,-.30) rectangle (2.25,.30);
\foreach \point in {a,b,c,d}{%
  \draw[paper edge,black!70] (x) -- (\point) (y) -- (\point);
}
\draw[ear edge] (z) -- (a) (z) -- (b);
\ifnum#1=0\relax
  \path (a) -- (b) coordinate[midway,yshift=-7.8mm] (t);
  \draw[ear edge] (t) -- (a) (t) -- (b);
  \node[paper inserted,label={below:$t$}] at (t) {};
\else
  \path (c) -- (d) coordinate[midway,yshift=7.8mm] (t);
  \draw[ear edge] (t) -- (c) (t) -- (d);
  \draw[paper neighborhood optional] (x) -- (y);
  \node[paper inserted,label={above:$t$}] at (t) {};
\fi
\foreach \point in {a,b,c,d}{\node[paper vertex] at (\point) {};}
\node[inner sep=0pt] at (-2.10,0) {$a$};
\node[inner sep=0pt] at (-.44,.16) {$b$};
\node[inner sep=0pt] at (.44,.16) {$c$};
\node[inner sep=0pt] at (2.10,0) {$d$};
\node[anchor=south east,inner sep=1pt] at (2.25,.30) {$N_{xy}$};
\node[paper vertex,label={above:$x$}] at (x) {};
\node[paper vertex,label={below:$y$}] at (y) {};
\node[paper inserted,label={above:$z$}] at (z) {};
\end{tikzpicture}%
}

\newcommand{\PaperNeighborhoodEarGraph}[1]{\PaperTwoSquareNeighborhood{#1}}

\newcommand{\PaperForbiddenMinorRow}[1]{%
  \foreach \panel in {#1}{%
    \begin{minipage}[t]{.198\linewidth}\centering
      \csname PaperGraphN\panel\endcsname\\[-2pt]
      \footnotesize $N_{\panel}$
    \end{minipage}%
  }\par
}
\newcommand{\PaperForbiddenTopologicalMinors}{%
  \PaperForbiddenMinorRow{a,b,c,d,e}\smallskip
  \PaperForbiddenMinorRow{f,g,h,i}\smallskip
  \PaperForbiddenMinorRow{k,l,m,n,p}%
}

\newcommand{\PaperKTwoFourPanel}[2]{%
  \begin{tikzpicture}[x=0.9cm,y=0.9cm,font=\footnotesize,line cap=round,line join=round]
    \path[use as bounding box] (-1.9,-1.65) rectangle (1.9,1.65);
    \node[inner sep=0pt,outer sep=0pt] at (0,1.65) {\hypertarget{panel:k24-#1}{}};
    \coordinate (nx) at (0,1.2);
    \coordinate (ny) at (0,-1.2);
    \coordinate (na) at (-1.4,0);
    \coordinate (nb) at (-0.48,0);
    \coordinate (nc) at (0.48,0);
    \coordinate (nd) at (1.4,0);
    \foreach \basevertex in {na,nb,nc,nd}{%
      \draw[paper edge] (nx) -- (\basevertex) -- (ny);
    }
    #2%
    \node[paper vertex,label={above:$x$}] at (nx) {};
    \node[paper vertex,label={below:$y$}] at (ny) {};
    \node[paper vertex,label={left:$a$}] at (na) {};
    \node[paper vertex,label={[inner sep=1.1pt]right:$b$}] at (nb) {};
    \node[paper vertex,label={[inner sep=1.1pt]left:$c$}] at (nc) {};
    \node[paper vertex,label={right:$d$}] at (nd) {};
  \end{tikzpicture}%
}
\newcommand{\PaperGraphEseven}{\PaperKTwoFourPanel{a}{%
  \path (nc) -- (nd) coordinate[midway] (nz);
  \draw[paper edge] (nc) -- (nz) -- (nd);
  \node[paper inserted] at (nz) {};
  \node[inner sep=0pt,xshift=-2.8pt,yshift=5pt] at (nz) {$z$};
}}
\newcommand{\PaperGraphBseven}{\PaperKTwoFourPanel{b}{%
  \path (na) -- (nb) coordinate[midway] (nz);
  \draw[paper edge] (na) -- (nz) -- (nb);
  \draw[paper edge] (nc) -- (nd);
  \draw[paper edge,dashed] (nx) -- (ny);
  \node[paper inserted] at (nz) {};
  \node[inner sep=0pt,xshift=2.8pt,yshift=5pt] at (nz) {$z$};
}}
\newcommand{\PaperGraphEeight}{\PaperKTwoFourPanel{c}{%
  \path (na) -- (nb) coordinate[midway,yshift=7.2mm] (nz)
                      coordinate[midway,yshift=-7.2mm] (nt);
  \draw[paper edge] (na) -- (nz) -- (nb);
  \draw[paper edge] (na) -- (nt) -- (nb);
  \node[paper inserted,label={above:$z$}] at (nz) {};
  \node[paper inserted,label={below:$t$}] at (nt) {};
}}
\newcommand{\PaperGraphMeight}{\PaperKTwoFourPanel{d}{%
  \path (na) -- (nb) coordinate[midway,yshift=7.2mm] (nz);
  \path (nc) -- (nd) coordinate[midway,yshift=7.2mm] (nt);
  \draw[paper edge] (na) -- (nz) -- (nb);
  \draw[paper edge] (nc) -- (nt) -- (nd);
  \draw[paper edge,dashed] (nx) -- (ny);
  \node[paper inserted,label={above:$z$}] at (nz) {};
  \node[paper inserted,label={above:$t$}] at (nt) {};
}}
\newcommand{\PaperKTwoFourPanelRef}[1]{\hyperlink{panel:k24-#1}{\textup{(#1)}}}
\newcommand{\PaperGraphKTwoFourExtensions}{%
  {\small
   \begin{tabular}{@{}c@{\hspace{.35cm}}c@{\hspace{.75cm}}c@{\hspace{.35cm}}c@{}}
     \PaperGraphEseven & \PaperGraphBseven & \PaperGraphEeight & \PaperGraphMeight \\[-2pt]
     (a)~$E_7^0$ & (b)~$E_7^1$ & (c)~$E_8^0$ & (d)~$E_8^1$
   \end{tabular}}%
}
\newcommand{\PaperWheelPanel}[2]{%
\begin{tikzpicture}[font=\footnotesize,line cap=round,line join=round]
\path[use as bounding box] (-1.38,-1.39) rectangle (1.38,1.23);
\coordinate (w0) at (0,0);
\foreach \rim in {1,...,#1}{%
  \pgfmathsetmacro{\rimangle}{90+(1.5-\rim)*360/#1}
  \coordinate (w\rim) at (\rimangle:1.08cm);
}
\draw[paper edge] (w1) \foreach \rim in {2,...,#1} {-- (w\rim)} -- cycle;
\foreach \rim in {1,...,#1}{\draw[paper edge] (w0) -- (w\rim);}
#2%
\node[paper vertex,label={[inner sep=1.3pt]above:$0$}] at (w0) {};
\foreach \rim in {1,...,#1}{%
  \pgfmathsetmacro{\rimangle}{90+(1.5-\rim)*360/#1}
  \node[paper vertex,label={[inner sep=1.3pt]\rimangle:$\rim$}] at (w\rim) {};
}
\end{tikzpicture}%
}
\newcommand{\PaperGraphOppSpokes}{\PaperWheelPanel{4}{%
  \PaperSubdivisionMark{w0}{w1}\PaperSubdivisionMark{w0}{w3}}}
\newcommand{\PaperGraphAdjRim}{\PaperWheelPanel{4}{%
  \PaperSubdivisionMark{w1}{w2}\PaperSubdivisionMark{w2}{w3}}}
\newcommand{\PaperGraphIncSpokeRim}{\PaperWheelPanel{4}{%
  \PaperSubdivisionMark{w0}{w1}\PaperSubdivisionMark{w1}{w2}}}
\newcommand{\PaperGraphQ}{\PaperWheelPanel{4}{%
  \PaperSubdivisionMark[label={[inner sep=1.3pt]above:$x$}]{w1}{w2}
  \PaperSubdivisionMark[label={[inner sep=1.3pt]right:$y$}]{w2}{w3}
  \PaperSubdivisionMark[label={[inner sep=1.3pt]above left:$z$}]{w0}{w4}}}
\newcommand{\PaperGraphUFamily}{%
  \begin{tabular}{@{}c@{\hspace{1.65cm}}c@{\hspace{1.65cm}}c@{}}
    \PaperGraphOppSpokes & \PaperGraphAdjRim & \PaperGraphIncSpokeRim \\[-2pt]
    $U_7^1$ & $U_7^2$ & $U_7^3$ \\[5pt]
    \PaperWheelPanel{5}{\PaperSubdivisionMark{w0}{w1}} &
    \PaperWheelPanel{5}{\PaperSubdivisionMark{w1}{w2}} & \PaperGraphQ \\[-2pt]
    $U_7^4$ & $U_7^5$ & $U_8^1$
  \end{tabular}%
}

\newcommand{\PaperTraceStage}[1]{%
\begin{scope}
\coordinate (tx) at (-1.45,0);
\coordinate (ty) at (1.45,0);
\coordinate (ta) at (0,1.4);
\coordinate (tb) at (-.6,.55);
\coordinate (tc) at (.6,.55);
\coordinate (td) at (-.6,-1.15);
\coordinate (te) at (.6,-1.15);
\draw[paper edge,line width=.65pt]
 (tx)--(ta)--(ty) (tx)--(tb)--(tc)--(ty) (tx)--(td)--(te)--(ty);
\ifnum#1=0
 \draw[paper edge,line width=1.25pt] (tx)--(tb)--(tc);
 \draw[paper edge,line width=1pt,dash pattern=on 4pt off 2pt] (tx)--(tc);
 \draw[paper edge,line width=.65pt] (tx)--(ty);
\fi
\ifnum#1=1
 \draw[paper edge,line width=1.25pt] (tx)--(tb)--(tc)--(ty);
 \draw[paper edge,line width=1pt,dash pattern=on 4pt off 2pt] (tx)--(ty);
\fi
\node[trace vertex,label={left:$x$}] at (tx) {};
\node[trace vertex,label={right:$y$}] at (ty) {};
\node[trace inserted,label={above:$a$}] at (ta) {};
\node[trace inserted,label={above left:$b$}] at (tb) {};
\ifnum#1=0
 \node[trace vertex,label={above right:$c$}] at (tc) {};
\else
 \node[trace inserted,label={above right:$c$}] at (tc) {};
\fi
\node[trace inserted,label={below:$d$}] at (td) {};
\node[trace inserted,label={below:$e$}] at (te) {};
\end{scope}%
}

\newcommand{\PaperTraceInput}{%
\begin{scope}
\coordinate (gx) at (-.6,0);
\coordinate (gy) at (1.35,0);
\coordinate (ga) at (.375,.9);
\coordinate (gb) at (-.02,.34);
\coordinate (gc) at (.77,.34);
\coordinate (gd) at (-.02,-.82);
\coordinate (ge) at (.77,-.82);
\coordinate (gi) at (-1.9,.65);
\coordinate (gj) at (-1.9,-.65);
\coordinate (gh) at (2.2,.85);
\draw[trace frame] (-.78,-1.10) rectangle (1.53,1.12);
\draw[trace frame] (-2.13,-.88) rectangle (-.38,.88);
\draw[trace frame] (1.14,-.20) rectangle (2.38,1.10);
\node[font=\small] at (.375,1.35) {$B$};
\node[font=\small] at (-1.35,1.10) {$B_\triangle$};
\node[font=\small] at (1.98,1.34) {$B_e$};
\draw[paper edge,line width=.65pt]
 (gx)--(ga)--(gy) (gx)--(gb)--(gc)--(gy)
 (gx)--(gd)--(ge)--(gy) (gx)--(gc) (gx)--(gy)
 (gx)--(gi)--(gj)--(gx) (gy)--(gh);
\node[trace vertex,minimum size=5pt,label={[inner sep=0pt,label distance=7pt]below:$x$}] at (gx) {};
\node[trace vertex,minimum size=5pt,label={[inner sep=0pt,label distance=7pt]below:$y$}] at (gy) {};
\node[trace inserted] at (ga) {};
\node[trace inserted] at (gb) {};
\node[trace vertex] at (gc) {};
\node[trace inserted] at (gd) {};
\node[trace inserted] at (ge) {};
\node[trace inserted] at (gi) {};
\node[trace inserted] at (gj) {};
\node[trace vertex] at (gh) {};
\end{scope}%
}

\providecommand{\PaperDegreeUpdateLabel}{Update degree}
\newcommand{\PaperAlgorithmTrace}[9]{%
\begin{tikzpicture}[x=1cm,y=1cm,font=\small,line cap=round,line join=round,
 trace vertex/.style={paper vertex,minimum size=4.2pt},
 trace inserted/.style={paper inserted,minimum size=4.7pt},
 trace frame/.style={draw=black!65,line width=.4pt,
   dash pattern=on 2.2pt off 1.7pt,rounded corners=1.5pt},
 trace arrow/.style={->,>=stealth,draw=black,line width=.75pt}]
\path[use as bounding box] (0,-8.65) rectangle (15.8,1.95);
\begin{scope}[shift={(2.5,0)}]\PaperTraceInput\end{scope}
\begin{scope}[shift={(8,0)}]\PaperTraceStage{0}\end{scope}
\begin{scope}[shift={(13.3,0)}]\PaperTraceStage{1}\end{scope}
\node at (2.5,-1.92) {(1) $G$};
\node[align=center,font=\footnotesize] at (2.5,-2.45) {$B_\triangle,B_e$:\\[-1pt]#4};
\node at (8,-1.92) {(2) $R_0=B$};
\node[font=\footnotesize] at (8,-2.35) {#3: $x-b-c$};
\node at (13.3,-1.92) {(3) $R_1=R_0-xc$};
\node[font=\footnotesize] at (13.3,-2.35) {\PaperDegreeUpdateLabel: $\deg(c):3\to2$};
\node[font=\footnotesize] at (13.3,-2.74) {#3: $x-b-c-y$};
\draw[trace arrow] (5.04,0)--node[above=4pt,align=center,font=\footnotesize]{#1}(6.00,0);
\draw[trace arrow] (9.92,0)--node[above=4pt,align=center,font=\footnotesize]{#2 $xc$}(11.4,0);
\draw[trace arrow,rounded corners=6pt]
 (15.22,0)--(15.65,0)--(15.65,-3.35)--(2.5,-3.35)--(2.5,-4.10);
\node[fill=white,inner xsep=5pt,inner ysep=2pt] at (8,-3.35) {#2 $xy$};
\begin{scope}[shift={(2.5,-6)}]\PaperTraceStage{2}\end{scope}
\begin{scope}[shift={(8,-6)}]
 \coordinate (sx) at (-1.45,0); \coordinate (sy) at (1.45,0);
 \draw[paper edge,line width=.65pt] (sx)
   .. controls (-.7,1.45) and (.7,1.45) .. node[above=2pt] {$2$} (sy);
 \draw[paper edge,line width=.65pt] (sx)--node[above=2pt] {$3$}(sy);
 \draw[paper edge,line width=.65pt] (sx)
   .. controls (-.7,-1.45) and (.7,-1.45) .. node[below=2pt] {$3$}(sy);
 \node[trace vertex,label={left:$x$}] at (sx) {};
 \node[trace vertex,label={right:$y$}] at (sy) {};
\end{scope}
\node at (2.5,-7.92) {(4) $R=R_1-xy$};
\node[font=\footnotesize] at (2.5,-8.35) {#5};
\node at (8,-7.92) {(5) $S(R)$};
\node[font=\footnotesize] at (8,-8.35) {$\ell=(2,3,3)$};
\draw[trace arrow] (4.42,-6)--node[above=5pt,align=center,font=\footnotesize]{#6}(6.00,-6);
\draw[trace arrow] (9.92,-6)--node[above=5pt,align=center,font=\footnotesize]{#7}(11.4,-6);
\node[draw=black,rounded corners=2pt,line width=.65pt,align=center,
 text width=3.15cm,inner sep=7pt,minimum height=2.0cm] at (13.3,-6)
 {(6) $\mathsf S_7(R)$\\[5pt]#8\\[5pt]\textbf{#9}};
\end{tikzpicture}%
}

\newcommand{\PaperGraphExtension}{%
\begin{tikzpicture}[x=0.84cm,y=0.84cm,font=\footnotesize,line cap=round,line join=round]
\path[use as bounding box] (-2.1,-2.05) rectangle (2.1,1.4);
\coordinate (nt) at (-1.6,0);
\coordinate (nh) at (0,1);
\coordinate (nu) at (0,-1);
\coordinate (nv) at (1.6,0);
\path (nt) -- (nu) coordinate[midway] (nx);
\coordinate (ny) at (0,-1.65);
\coordinate (nk) at (0.75,0);
\draw[paper edge] (nt) -- (nh);
\draw[paper edge] (nh) -- (nv);
\draw[paper edge] (nu) -- (nv);
\draw[paper edge] (nt) -- (nx);
\draw[paper edge] (nx) -- (nu);
\draw[paper edge] (nt) -- (ny);
\draw[paper edge] (ny) -- (nv);
\draw[paper edge,dashed] (nh) -- (nu);
\draw[paper edge,line width=1.1pt] (nk) -- (nh);
\draw[paper edge,line width=1.1pt] (nk) -- (nu);
\draw[paper edge,line width=1.1pt] (nk) -- (nv);
\node[paper vertex,label={left:$t$}] at (nt) {};
\node[paper vertex,label={above:$h$}] at (nh) {};
\node[paper vertex,label={below:$u$}] at (nu) {};
\node[paper vertex,label={right:$v$}] at (nv) {};
\node[paper inserted,label={above:$x$}] at (nx) {};
\node[paper inserted,label={below:$y$}] at (ny) {};
\node[paper vertex] at (nk) {};
\node[inner sep=0pt] at (.92,-.19) {$k$};

\end{tikzpicture}%
}

\newcommand{\PaperGraphThreeEntries}{%
\begin{tikzpicture}[x=.9cm,y=.9cm,font=\footnotesize]
\path[use as bounding box] (-3,-.65) rectangle (3,3.25);
\coordinate (el) at (-2.5,0); \coordinate (er) at (2.5,0);
\coordinate (ei) at (0,0); \coordinate (eo) at (0,1.4);
\coordinate (ew) at (0,2.8);
\draw[paper edge,line width=1.1pt] (el) -- (er);
\draw[paper edge,dashed] (ew) -- node[above left] {$f$} (el);
\draw[paper edge,dashed] (ew) -- node[above right] {$g$} (er);
\draw[paper edge,dashed] (ew) -- node[right] {$C$} (eo);
\draw[paper edge,densely dotted] (eo) -- node[below=3pt,inner sep=0pt] {$r_1$} (el);
\draw[paper edge,densely dotted] (eo) -- node[below=3pt,inner sep=0pt] {$r_k$} (er);
\draw[paper edge,densely dotted] (eo) -- node[right] {$r_i$} (ei);
\node[paper vertex,label={below:$1\;(0)$}] at (el) {};
\node[paper vertex,label={below:$k\;(D)$}] at (er) {};
\node[paper vertex,label={below:$i\;(t_i)$}] at (ei) {};
\node[paper vertex,label={right:$o$}] at (eo) {};
\node[paper vertex,label={above:$w$}] at (ew) {};
\node[fill=white,inner sep=.5pt] at (-1.2,0) {$\cdots$};
\node[fill=white,inner sep=.5pt] at (1.2,0) {$\cdots$};
\end{tikzpicture}%
}

\newcommand{\PaperGraphMetrizabilityExample}[1]{%
\begin{tikzpicture}[x=1cm,y=.9cm,font=\footnotesize,line cap=round,line join=round]
\path[use as bounding box] (-2,-1.34) rectangle (2,1.34);
\coordinate (s) at (-1.65,0);
\coordinate (t) at (1.65,0);
\coordinate (a) at (0,.94);
\coordinate (b) at (0,.31);
\coordinate (c) at (0,-.31);
\coordinate (x) at (0,-.94);
\draw[paper edge] (s) -- (a) -- (t);
\draw[paper edge] (s) -- (b) -- (t);
\draw[paper edge] (s) -- (c) -- (t);
\draw[paper edge] (s) -- (x) -- (t);
\ifnum#1=1\relax
  \path (x) -- node[midway,paper inserted,label={below:$y$}] {} (t);
\fi
\node[paper vertex,label={left:$s$}] at (s) {};
\node[paper vertex,label={right:$t$}] at (t) {};
\node[paper vertex,label={above:$a$}] at (a) {};
\node[paper vertex,label={above:$b$}] at (b) {};
\node[paper vertex,label={below:$c$}] at (c) {};
\node[paper vertex,label={below:$x$}] at (x) {};
\end{tikzpicture}%
}

\usepackage[hidelinks]{hyperref}
\usepackage[nameinlink,noabbrev,capitalise]{cleveref}

\newtheorem{theorem}{Theorem}[section]
\newaliascnt{lemma}{theorem}
\newtheorem{lemma}[lemma]{Lemma}
\aliascntresetthe{lemma}
\newaliascnt{proposition}{theorem}
\newtheorem{proposition}[proposition]{Proposition}
\aliascntresetthe{proposition}
\newaliascnt{corollary}{theorem}
\newtheorem{corollary}[corollary]{Corollary}
\aliascntresetthe{corollary}
\theoremstyle{definition}
\newaliascnt{definition}{theorem}
\newtheorem{definition}[definition]{Definition}
\aliascntresetthe{definition}
\newaliascnt{notation}{theorem}
\newtheorem{notation}[notation]{Notation}
\aliascntresetthe{notation}
\newaliascnt{example}{theorem}
\newtheorem{example}[example]{Example}
\aliascntresetthe{example}
\newaliascnt{remark}{theorem}

\aliascntresetthe{remark}
\numberwithin{equation}{section}
\crefname{notation}{Notation}{Notations}
\Crefname{notation}{Notation}{Notations}
\newcommand{\R}{\mathbb{R}}
\newcommand{\supp}{\operatorname{supp}}
\newcommand{\HH}{K_5-e}
\renewcommand{\theenumi}{\roman{enumi}}

\title{Structural Characterization and Recognition\\
    of Metrizable Graphs}
\DeclareRobustCommand{\AuthorContactFootnote}{%
    \protect\raggedright
		Corresponding author: Xianyue Li
		(\texttt{lixianyue@lzu.edu.cn}).\\
		\settowidth{\dimen0}{Other authors' e-mail addresses: }%
		Other authors' e-mail addresses: Zhiyuan Liu
		(\texttt{lzhiyuan2026@lzu.edu.cn});\\
		\hspace*{\dimen0}Wenwei Zhang
		(\texttt{wwzhang863@163.com}).
	}
\author{
	Zhiyuan Liu \qquad
	Wenwei Zhang \qquad
	Xianyue Li\thanks{\AuthorContactFootnote}\\[6pt]
	School of Mathematics and Statistics, Lanzhou University,\\
	Lanzhou, Gansu 730000, China
}
\date{}

\begin{document}
\renewcommand{\crefrangeconjunction}{--}
\crefname{appendix}{Appendix}{Appendices}
\Crefname{appendix}{Appendix}{Appendices}
\maketitle

\begin{abstract}
A graph is metrizable if every consistent path system on it can be realized as shortest paths under positive edge weights, with ties allowed. Previous work gives a finite characterization by forbidden topological minors, which implies polynomial-time recognizability but does not provide an explicit polynomial-time recognition algorithm. We characterize metrizable subdivisions of $K_4$, $W_4$, and $K_5-e$ by the positions of the subdivided edges and the lengths of the corresponding chains, and classify metrizable terminal graphs on seven to ten vertices. Combined with the known structural theorem for terminal graphs on at least eleven vertices, these results yield a deterministic recognition algorithm. We prove sufficiency by constructing positive edge weights. For a graph with $n$ vertices and $m$ edges, the algorithm runs in $O(n^2+m)$ time and uses $O(n+m)$ space.

\end{abstract}

\setcounter{tocdepth}{3}
\begingroup
\makeatletter
\patchcmd{\l@section}{1.0em}{.35em}{}{}
\makeatother
\tableofcontents
\endgroup
\clearpage

\section{Introduction}\label{sec:introduction}

Every subpath of a shortest path is shortest between its endpoints. Suppose we prescribe a path for each pair of distinct vertices in the same component and require every nontrivial subpath to be the prescribed path for its endpoints. Can positive edge weights make all these paths shortest simultaneously? Cizma and Linial~\cite{cizma2022geodesic} call a graph \emph{metrizable} if the answer is yes for every such system. Ties among shortest paths are allowed.

When both the graph and a prescribed path system are given as input, Cizma and Linial~\cite{cizma2022geodesic} provide a polynomial-time algorithm to decide whether the system can be realized. The graph recognition problem is different: given only a graph, it asks whether every consistent path system on that graph is realizable. Cizma and Linial~\cite{cizma2022geodesic} prove that this property is characterized by a finite family of forbidden topological minors. Since testing for a subdivision of any fixed graph can be done in polynomial time, their result implies polynomial-time recognizability in principle. However, their proof does not explicitly identify the entire obstruction family or yield an explicit polynomial-time recognition algorithm. Chudnovsky, Cizma, and Linial~\cite{chudnovsky2026structure} therefore raise the problem of developing an explicit and practical recognition algorithm.

A useful reduction is obtained by deleting compliant edges. In a $2$-connected block, an edge $xy$ is compliant if its endpoints are also joined by a path of at least two edges whose internal vertices have degree two in the current graph. Deleting such an edge preserves metrizability. Repeating this operation until the graph is a cycle or has no compliant edge produces a terminal graph. Chudnovsky, Cizma, and Linial~\cite{chudnovsky2026structure} show that, for a metrizable block on at least eleven vertices, every noncycle terminal graph is either $K_{2,t}$ for some $t\geq 4$ or a subdivision of one of $K_{2,3}$, $K_4$, $W_4$, and $K_5-e$. This structural result restricts the possible underlying graphs, but the subdivision lengths still matter: subdividing a single edge of the metrizable graph $K_{2,4}$ once produces the nonmetrizable graph $N_a$ (\cref{ex:metrizability}). Thus, identifying the underlying graph alone does not determine metrizability; the positions of the subdivided edges and the lengths of the corresponding chains must also be taken into account.

For $K_{2,3}$, whose subdivisions are theta graphs with all three arms of length at least two, Wang~\cite{wang2026complete} gives a complete characterization: such a graph is metrizable if and only if its shortest arm has length two or all three arms have length three. For the other three basic graphs, we establish necessary and sufficient conditions in terms of the lengths of the chains replacing their edges (\crefrange{thm:k4-length}{thm:k5e-length}). We also classify all metrizable terminal graphs on seven to ten vertices, identifying the exceptional families through explicit local neighborhood conditions. Together with the structural theorem of Chudnovsky, Cizma, and Linial~\cite{chudnovsky2026structure}, these results give a complete characterization of metrizable terminal graphs on at least seven vertices.

Combining these structural results, we obtain the following recognition algorithm.

\begin{theorem}\label{thm:main}
Given a finite simple undirected graph $G$ with $n$ vertices and $m$ edges, metrizability can be decided deterministically in $O(n^2+m)$ time and $O(n+m)$ space.
\end{theorem}

The sufficiency of the structural criteria is established by explicit constructions of positive edge weights for the relevant graph families. The algorithm first decomposes the input graph into blocks, repeatedly deletes compliant edges in each block, and then tests the resulting terminal graph using chain lengths and local neighborhoods. \Cref{sec:reductions} develops the reductions based on supports, blocks, and compliant edges. \Cref{sec:positive} constructs edge weights for the graph families needed in the classification. \Cref{sec:recognition} establishes the structural characterization of terminal graphs, and \Cref{sec:global} presents the recognition algorithm and its complexity analysis.

\section{Notation and definitions}\label{sec:definitions}

\begin{notation}[Graphs and paths]\label{not:graphs}
Graphs are finite, simple, and undirected, except for the labeled
multigraphs used to record chains. Write $n=|V(G)|$ and $m=|E(G)|$.
The open neighborhood of $v$ is $N_G(v)$, or $N(v)$ when $G$ is clear,
and its degree is $d_G(v)=|N_G(v)|$. All paths are simple, and we identify each path with its
reversal. Let $P=v_0v_1\cdots v_k$ be a path. The length $|P|=k$ of $P$ is its
number of edges. We write $P[x,y]$ for its subpath with endpoints $x,y$.
For positive edge weights $w:E(G)\to\R_{>0}$ and vertices $x,y$ in
the same component, write
\[
 w(P)=\sum_{e\in E(P)}w(e),\qquad
 d_w(x,y)=\min\{w(Q): Q\text{ is an }xy\text{-path in }G\}.
\]
\end{notation}

\begin{definition}[Consistent path systems and metrizability]\label{def:metrizability}
A \emph{path system} $\mathcal P$ on $G$ assigns a $uv$-path
$P_{uv}$ to each unordered pair of distinct vertices $u,v$ in the same
component. Thus $P_{uv}=P_{vu}$ under our reversal convention. Isolated vertices impose no path condition. The system is
\emph{consistent} if every prescribed path $P_{uv}$ satisfies
\begin{equation}\label{eq:consistency}
 x,y\in V(P_{uv}),\quad x\ne y
 \quad\Longrightarrow\quad P_{xy}=P_{uv}[x,y].
\end{equation}
With the paths fixed, a positive edge weighting $w$ \emph{realizes}
$\mathcal P$ if $w(P_{uv})=d_w(u,v)$ holds for all these pairs
simultaneously. The graph $G$ is \emph{metrizable} if every
consistent path system on $G$ has such a realization, with ties allowed
among shortest paths.
\end{definition}

Consistency fixes which subpaths must agree. Realizability asks whether a single weighting satisfies the shortest-path inequalities for all pairs at once.

\begin{definition}[Supports and neighborly systems]\label{def:neighborly}
The \emph{support} $\supp\mathcal P$ of a path system on $G$
is the spanning subgraph consisting of all edges used by its prescribed paths.
A consistent system is \emph{neighborly} if $P_{uv}=uv$ for
every edge $uv$ of $G$. The graph is \emph{neighborly metrizable} if
every neighborly system on it has a realization.
\end{definition}

The restriction of any consistent path system to its support is
neighborly, since
the subpath identity~\eqref{eq:consistency} gives $P_{xy}=xy$ for every edge $xy$ used by a prescribed path. Each prescribed path is induced (that is, chordless) in the support,
since a chord and the subpath it spans would give two prescriptions for
the same pair. To realize the system on $G$, it suffices to realize it
on the support and extend the weights to the unused edges by \cref{lem:support}.

\begin{example}\label{ex:metrizability}
Subdividing the edge $xt$ of $K_{2,4}$ with a new vertex $y$ gives
$N_a$ \cite{chudnovsky2026structure}.
\begin{center}
\begin{tabular}{@{}c@{\hspace{2em}}c@{}}
\PaperGraphMetrizabilityExample{0} & \PaperGraphMetrizabilityExample{1}\\
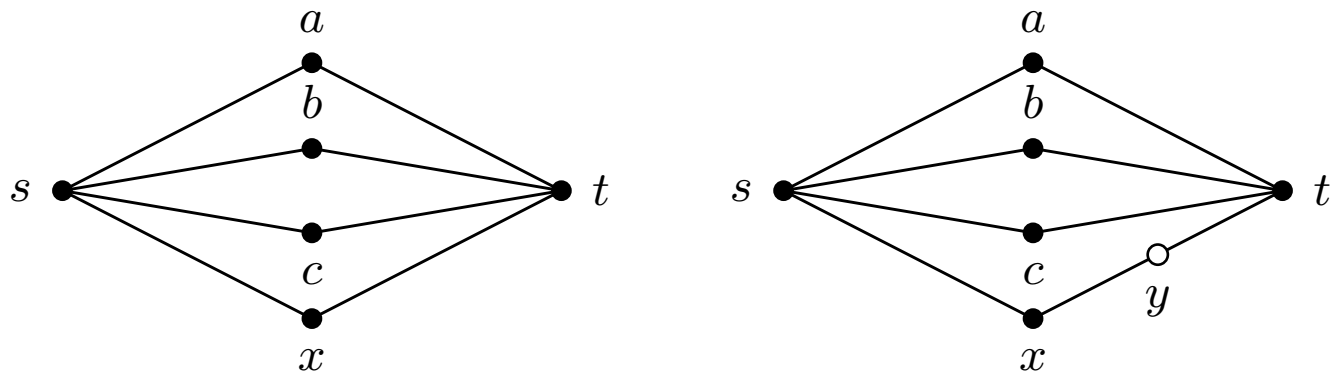
\footnotesize (a) $K_{2,4}$ (metrizable) &
\footnotesize (b) $N_a$ (non-metrizable)
\end{tabular}
\end{center}

To see that $K_{2,4}$ in (a) is metrizable, take any
consistent path system. Its support is connected and spanning, so $s,t$
have $k\ge1$ common neighbors in it. These vertices together with $s,t$
induce $K_{2,k}$, and each remaining vertex is a leaf at $s$ or $t$.
Assign weight $1$ to every edge in the support and weight $6$ to every
remaining edge.
The portion of a prescribed path in $K_{2,k}$ is induced, so it has
at most two edges and is shortest there. Any leaf edges on the path
are forced by its endpoints. Thus each prescribed path is shortest in
the support. It uses at most five unit edges, so any path using an edge
outside the support is longer.

For \(N_a\) in (b), prescribe \(atc,bsc,btyx,asxy\) for the pairs \(ac,bc,bx,ay\), respectively. For every other pair choose a path with the fewest edges. The graph has diameter two, so these other paths have only edges as proper nontrivial subpaths. The two-edge subpaths \(bty,tyx,asx,sxy\) are uniquely shortest by edge count for their endpoints. Thus all choices agree on common subpaths. Comparing the four prescribed paths with the following alternatives gives
\[
\begin{alignedat}{2}
w(atc)&\le w(asc), &\qquad w(bsc)&\le w(btc),\\
w(btyx)&\le w(bsx), &\qquad w(asxy)&\le w(aty).
\end{alignedat}
\]
On expanding the four inequalities, the weights of \(at,tc,bs,sc,bt,ty,as,sx\) occur equally often on both sides. The two remaining terms give \(2w(xy)\le0\), contradicting positivity.
\end{example}

On a finite graph every real realization gives a rational one. Scale the weights so that \(w(e)\ge1\). These bounds and all inequalities \(w(P_{uv})\le w(Q)\), with \(Q\) a competing simple path, form a finite system with integer coefficients. The constraints tight at the real solution define an affine space with a rational parametrization by Gaussian elimination. The remaining inequalities are strict there at the given point. By finiteness, a sufficiently close rational choice of the free parameters preserves all of them.

\begin{definition}[Blocks, subdivisions, and topological minors]\label{def:subdivision}
The nontrivial blocks of $G$ are its maximal $2$-connected subgraphs
and its bridges, each bridge forming a block on two vertices.
For a graph $S$ and positive integers $\ell_e$ indexed by $e\in E(S)$,
the subdivision $S(\ell)$ replaces each edge $e$ by a path that joins
the two endpoints of $e$ and has $\ell_e$ edges. All internal vertices of the replacement
paths are distinct new vertices. The \emph{long} edges of $S$ are those
in $L=\{e\in E(S):\ell_e\ge2\}$.
A graph $H$ is a \emph{topological minor} of $G$ if $G$ contains a
subdivision of $H$ as a subgraph. In this subdivision, the vertices of
$H$ have distinct images in $G$. Each edge of $H$ corresponds to a path joining the
images of its endpoints. These paths are edge-disjoint, and their
interiors are pairwise disjoint and avoid all the vertex images.
\end{definition}

\begin{definition}[Compliant reduction and the chain skeleton]\label{def:reduction}
We call a path \emph{flat} if it has at least two edges and every internal
vertex has degree two in the current graph. If the endpoints of an edge $xy$ are also
joined by a flat path, we call $xy$ a \emph{compliant edge}. Starting with a $2$-connected block,
delete one compliant edge at a time until the current graph is a cycle
or has no compliant edge. The resulting graph is a \emph{terminal graph}
of the block. A cycle is a separate stopping case because each edge has
a flat alternative along the rest of the cycle.

To describe a noncycle terminal graph, we record the maximal chains joining its
branch vertices. In any $2$-connected graph other than a cycle, the
\emph{branch vertices} are the vertices of degree at least three. A
\emph{chain} is a maximal path between branch vertices whose internal
vertices have degree two. The \emph{chain skeleton} is the multigraph
on the branch vertices with one edge for each chain, labeled by its
path and length. An edge joining branch vertices is a chain of length
one. Distinct chains with the same endpoints correspond to separate parallel
edges in the skeleton.
\end{definition}

\begin{notation}[Basic graphs]\label{not:basic-graphs}
The wheel $W_r$ has hub $0$ and rim $1\,2\cdots r\,1$, hence $r+1$ vertices. In $\HH$ the missing edge is $34$. The \emph{high} vertices $0,1,2$ have degree four and form a triangle. Each \emph{low} vertex $3,4$ has degree three and is adjacent to all three high vertices. These labels refer to the base graph throughout.

A theta graph $\Theta(a,b,c)$ consists of three pairwise internally disjoint
paths joining the same two distinct vertices. Their lengths $a,b,c$
are positive integers and may be listed in any order. Since the graph
is simple, at most one of the three lengths is one.

The prism is $C_3\square K_2$. We denote by $K'_{2,4}$ the graph obtained from $K_{2,4}$
by adding an edge between two vertices in its four-vertex part.
\end{notation}

For a vertex $v$ of $G$, write $N[v]=N(v)\cup\{v\}$ for its closed neighborhood.
Distinct vertices $u,v$ are \emph{false twins} if $N(u)=N(v)$ and \emph{true twins} if they are adjacent and $N[u]=N[v]$.

\section{Blocks, supports, and compliant reduction}\label{sec:reductions}

We first extend weights from the support of a path system. We then combine weights across blocks and reduce each $2$-connected block to a terminal graph by deleting compliant edges.

\begin{lemma}[Supports]\label{lem:support}
Let $\mathcal P$ be a consistent path system on $G$. Any realization of $\mathcal P$ on its support extends to $G$. In particular, a neighborly metrizable graph $G$ is metrizable if $G-e$ is metrizable for every $e\in E(G)$.
\end{lemma}
\begin{proof}
On \(H=\supp\mathcal P\) keep the realizing weights and give each unused edge weight \(1+\sum_{e\in E(H)}w(e)\). Any path using such an edge outweighs every prescribed path.

For the second assertion, a neighborly system is realizable by hypothesis. Otherwise choose an edge \(xy\) with \(P_{xy}\ne xy\). Consistency keeps \(xy\) off every prescribed path, so the same paths form a consistent path system on \(G-xy\). Realize it there, restrict the weights to \(H\), and extend to \(G\) as above.
\end{proof}

\pagebreak[3]
\begin{lemma}[Outside-vertex lemma]\label{lem:outside-vertex}
A consistent neighborly system is realizable if some prescribed path leaves at most two vertices outside it, or leaves three vertices \(a,b,z\) with \(N(z)=\{a,b\}\).
\end{lemma}
\begin{proof}
\emph{Reduction to two outside vertices.} Work in the component of the prescribed path. Any other component has at most three vertices and takes unit weights. Write the path as \(v_1\ldots v_t\). Paths between its vertices are the corresponding intervals. If fewer than two vertices of this component lie off the path, add leaves at \(v_1\) until there are two. Extend the prescribed paths to each leaf through \(v_1\) and restrict the final weights to the original graph. Denote the two outside vertices by \(a,b\), with \(z\) the third when present. If \(z\) is present and \(P_{ab}=azb\), suppress \(z\) and replace \(azb\) by \(ab\) in the prescribed paths. If \(P_{ab}\) avoids \(z\), then \(z\) is internal to no prescribed path, so restrict the system to the other vertices. Both operations leave a consistent neighborly system. We will arrange that the distance to \(v_i\) from the entry selected by \(P_{zv_i}\) is the smaller of its distances from \(a,b\).

\emph{Entry costs.} We seek distances \(d(a,v_i)=K+f_i\) and \(d(b,v_i)=K+g_i\). Their difference \(h_i=f_i-g_i\) determines which entry is cheaper. Mark \(v_iv_{i+1}\) with \(a+\) or \(a-\) if a prescribed path from \(a\) traverses that edge to the right or left, respectively, and define the \(b\)-marks likewise. The resulting constraints are
\[
 a+\ \text{or}\ b-:\ h_i\le h_{i+1},\qquad
 a-\ \text{or}\ b+:\ h_i\ge h_{i+1}.
\]
Two roots traversing the edge in the same direction require equality. If they traverse it in opposite directions, \(h\) must change strictly because the edge length is positive. When \(ab\) is present, set \(h_i=1\) if \(P_{av_i}\) starts with \(ab\), and \(h_i=-1\) if \(P_{bv_i}\) starts with \(ba\).

\emph{Compatibility of the marks.} Along a required increase, a value \(1\) propagates forward and \(-1\) backward. For \(a+\) this follows from \(P_{av_i}\) being a prefix of \(P_{av_{i+1}}\), and for \(b-\) from \(P_{bv_{i+1}}\) being a prefix of \(P_{bv_i}\). If both marks occur, \(1\) at the left would also force \(P_{bv_{i+1}}\) to contain \(v_i\), contrary to \(b-\); the argument for \(-1\) at the right is symmetric. The same propagation applies to decreases upon reversing the order. 

If \(z\) is present, require \(h_i<0\) when \(P_{zv_i}\) starts toward \(a\), and \(h_i>0\) otherwise. An \(a+\) forces entry from \(a\) at \(v_i\) whenever \(v_{i+1}\) has that entry, and a \(b-\) forces entry from \(b\) at \(v_{i+1}\) whenever \(v_i\) has it. Thus the sign cannot go from positive to negative along a required increase. The fixed values \(\pm1\) have the correct signs, since \(P_{zv_i}\) cannot enter via \(a\) and then go through \(b\), or vice versa. In particular, an equality edge cannot separate opposite signs. Contract the equality edges. The remaining inequalities lie on an oriented path, so choose the free values by a linear extension, in \((-1,1)\) and with the prescribed signs.

\emph{Edge lengths.} Write \(S_i=f_i+g_i\). On each path edge put \(\delta=\Delta h,\ \eta=\Delta S\) and \(2d_i=|\eta|+|\delta|\). Take \(\eta=1\) for forward or unmarked edges, \(-1\) for backward edges, and \(0\) for opposite marks. Then \(2\Delta f=\eta+\delta,\ 2\Delta g=\eta-\delta\) give the required signed lengths on marked edges and absolute increments at most \(d_i\) elsewhere. Opposite marks have \(\delta\ne0\), so all lengths are positive. 

If \(ab\) is absent, orient the chain so that \(P_{ab}=av_j\cdots v_l b\) with \(j\le l\), and put \(S_j=0\). Its interior edges have opposite marks, so \(S=0\) throughout. At the left and right boundary edges, when present, use \(\eta=-(t+1),t+1\), respectively. At the left boundary the marks are backward or absent, and at the right they are forward or absent. Every subsequent change has magnitude at most one, hence \(S>0\) off the interval.

\emph{Metric extension.} On the path use the interval distances \(d(v_i,v_j)=\sum_{i\le r<j}d_r\) for \(i<j\). Put \(d(a,b)=1\) if \(ab\) is present and \(2K\) otherwise. For either root, the increment bound gives the difference inequality for every two path vertices by summation. Choose \(K\) so large that all root-to-path distances are positive and the sum of any two distances from the same root exceeds the corresponding interval length. There are finitely many such bounds. For a triangle \(a,b,v_i\), the difference bound follows from \(|h_i|\le1\). The sum bound follows from large \(K\) when \(ab\) is present and from \(S_i\ge0\) otherwise. Give each edge its endpoint distance in this metric. The triangle inequality bounds every route from below. On a prescribed route the marked increments telescope, the fixed values \(\pm1\) account for traversing \(ab\), and \(S=0\) gives equality along \(P_{ab}\) in the nonadjacent case.

\emph{Restoring the third vertex.} Restore \(z\), if present, with equal incident weights. If suppressing \(z\) introduced the edge \(ab\), give \(az,zb\) weight \(1/2\) each. Otherwise assign them the same weight greater than \(d(a,b)\). The old distances are preserved, and the signs of \(h_i\) give the required entries from \(z\).
\end{proof}

\begin{proposition}[Closure and small graphs]\label{thm:known-positive}
Metrizability is closed under taking topological minors. All outerplanar graphs and all $K_{2,t}$ are metrizable, as are graphs on at most six vertices and bipartite graphs on seven vertices.
\end{proposition}
\begin{proof}
Cizma and Linial proved closure under topological minors and metrizability for outerplanar graphs and for $K_{2,t}$ with $t\ge4$ \cite{cizma2022geodesic}.

In each component of the support, the prescribed paths are induced. If a prescribed path omits at most two vertices of that component, apply \cref{lem:outside-vertex} to the restricted system. Otherwise, every prescribed path has at most two edges when the component has at most six vertices, and at most three edges when it has seven vertices. In a bipartite graph a shorter route than a three-edge induced path would be a single edge, by parity, and hence a chord. Unit weights suffice in both cases. Extend by \cref{lem:support}. This also covers \(K_{2,t}\) for \(t<4\).
\end{proof}

\begin{proposition}[Block decomposition]\label{prop:blocks}
A graph is metrizable if and only if every nontrivial block is metrizable.
\end{proposition}
\begin{proof}
Every block is a subgraph, so necessity follows from \cref{thm:known-positive}. Conversely, realize the restricted system on each block and combine the edge weights. In a component, the block--cut tree determines the same sequence of blocks and separating cut vertices for every simple \(uv\)-path: leaving this sequence and returning would repeat a cut vertex. All competing paths therefore have the same entry and exit in each block. Consistency prescribes the corresponding segment of \(P_{uv}\) for these two vertices. It is shortest in that block, and summing over the sequence proves that \(P_{uv}\) is shortest.
\end{proof}

Bridges are metrizable, so only the $2$-connected blocks require further tests.

\begin{proposition}[Terminal reduction]\label{prop:terminal-reduction}
Every terminal graph $R$ of a $2$-connected block $B$ is $2$-connected on $V(B)$, and $B$ is metrizable if and only if $R$ is metrizable. If $B$ is not a cycle, an edge of $B$ is compliant if and only if there is a chain of length at least two between its endpoints.
\end{proposition}
\begin{proof}
Each compliant deletion preserves metrizability and, in a noncycle block, 2-connectivity \cite{chudnovsky2026structure}. It retains every vertex, and reduction stops if a cycle is reached.

A compliant edge \(xy\) and its flat alternative form a cycle. Its internal path vertices have degree two. If \(x\) also had degree two, only \(y\) could meet the rest of the noncycle block, making \(y\) a cut vertex. Thus both ends branch and the alternative is a chain. Conversely, an edge joining the ends of a chain of length at least two is compliant.
\end{proof}

A block of a support can be a proper subgraph of an original block, so the following criterion considers $2$-connected subgraphs.

\begin{corollary}[Blocks of a support]\label{cor:support-blocks}
Let $F$ be connected. If every neighborly system on each $2$-connected subgraph of $F$ of order at least seven is realizable, then $F$ is metrizable.
\end{corollary}
\begin{proof}
Let \(\mathcal P\) be any consistent path system on \(F\), and let \(H=\supp\mathcal P\). Then \(H\) is connected and spanning because a prescribed path joins every pair of vertices. Each support edge is prescribed by consistency. Hence the system on each block of \(H\) is neighborly and is realizable by \cref{thm:known-positive} through order six and by hypothesis at larger orders. Combine the block weights as in \cref{prop:blocks} and extend to \(F\) by \cref{lem:support}.
\end{proof}

\Cref{sec:positive} applies \cref{cor:support-blocks} to the finite families used in the classification of terminal graphs.

\section{Metrizable families and their realizations}\label{sec:positive}
\begingroup
\addtolength{\abovedisplayskip}{-3pt}
\addtolength{\belowdisplayskip}{-3pt}
The sufficient conditions in \cref{sec:recognition} use two kinds of realizations. For the variable-length families we place vertices along weighted chains of arbitrary length. For the finite families we construct weights for neighborly systems on the whole graph and use edge deletions to realize systems with smaller supports.
\subsection{Theta graphs and variable-length families}\label{sec:chains}\label{sec:variable}
Deleting an unsubdivided edge of a $K_4$ subdivision leaves a theta graph $\Theta(a,b,c)$ as in \cref{not:basic-graphs}. Such deletions in \cref{thm:crsh} use the following classification.

\begin{theorem}[Theta classification {\cite{wang2026complete}}]\label{thm:theta}
For a simple theta graph $\Theta(a,b,c)$ with $1\le a\le b\le c$,
\begin{equation}\label{eq:theta}
 \Theta(a,b,c)\text{ is metrizable}
 \quad\Longleftrightarrow\quad
 a\le2\ \text{or}\ (a,b,c)=(3,3,3).
\end{equation}
\end{theorem}

\Needspace{6\baselineskip}
\begin{definition}[The variable-length families $V^i(p,q)$]\label{def:crsh}
Take the labeled base graph $\HH$ with vertices $0,1,2,3,4$ and missing edge $34$ (\cref{fig:crsh}). For positive integers $p,q$, replace $14$ and $23$ by paths $A$ and $B$ of $p$ and $q$ edges, respectively, to obtain $V^0(p,q)$.
The other three families are given by
\[
\begin{aligned}
 V^1(p,q)&=V^0(p,q)-01,\\
 V^2(p,q)&=V^0(p,q)-12,\\
 V^3(p,q)&=V^0(p,q)-\{01,02\}.
\end{aligned}
\]
\end{definition}

\begin{figure}[!htb]
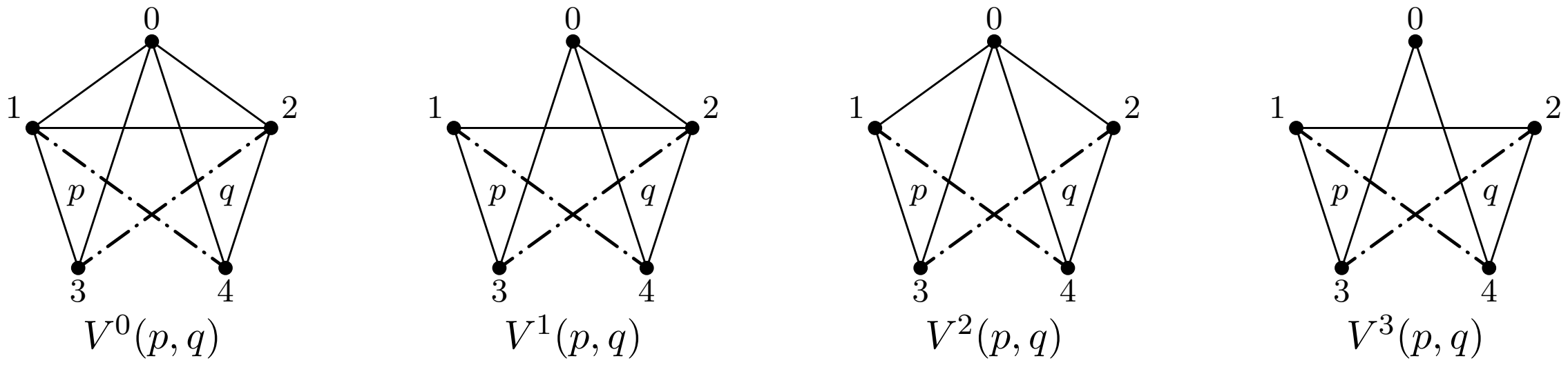

\centering
\begin{minipage}[t]{.24\linewidth}\centering
\PaperGraphH\\[-2pt]
$V^0(p,q)$
\end{minipage}
\hfill
\begin{minipage}[t]{.24\linewidth}\centering
\PaperGraphS\\[-2pt]
$V^1(p,q)$
\end{minipage}
\hfill
\begin{minipage}[t]{.24\linewidth}\centering
\PaperGraphR\\[-2pt]
$V^2(p,q)$
\end{minipage}
\hfill
\begin{minipage}[t]{.24\linewidth}\centering
\PaperGraphC\\[-2pt]
$V^3(p,q)$
\end{minipage}
\caption{Each dash-dotted segment represents an entire replacement path: \(A\) joins \(1,4\) and has \(p\) edges, and \(B\) joins \(2,3\) and has \(q\) edges. The left panel with \(p=q=1\) gives \(\HH\).}
\label{fig:crsh}
\end{figure}

\Needspace{4\baselineskip}
\begin{lemma}[Chain-restoration lemma]\label{lem:chain-restoration}
Let \(C\) be an \(s\)-\(t\) chain with degree-two internal vertices in a graph \(G\) with a consistent path system. Work in the component containing \(C\). Suppose \(P_{st}\) meets \(C\) only at its ends. Call an internal vertex \emph{central} if its prescribed paths to both ends follow \(C\). The central vertices form a possibly empty interval. List the noncentral vertices reached directly from \(s\) and \(t\), including the respective ends, as \(x_0=s,\ldots,x_{b-1}\) and \(y_0=t,\ldots,y_{c-1}\) in inward order. These two outer intervals may each consist of their end alone.

Suppress only the outer internal vertices. Represent each segment of \(C\) between consecutive retained vertices, including a single edge, by its own labeled edge. The label distinguishes the segment from any other segment or edge outside \(C\) with the same ends. For each pair of retained vertices, replace every such segment on its prescribed path by the corresponding labeled edge. Since the suppressed vertices have degree two, a simple path between retained vertices traverses in full any suppressed segment whose interior it meets. Every retained pair still has a prescribed path, and the subpath between any two vertices on its core path is the labeled image of their original prescribed subpath. Hence the core paths form a consistent path system.

Suppose a positive weighting \(w_0\) of all core edges realizes these paths, and write \(d_0\) for the distance in this labeled core. Let \(M_0\) be the sum of the \(w_0\)-weights of the edges representing \(C\), and put \(D=d_0(s,t)=w_0(P_{st})\). Each central vertex \(z\) has coordinate \(2w_0(C[s,z])-M_0\in[-D,D]\), and the weight between consecutive central vertices is half their coordinate gap. Suppose the prescribed paths have the following properties.
\begin{enumerate}\setlength{\itemsep}{0pt}\setlength{\parskip}{0pt}
\item[\textup{(a)}] A path between chain vertices follows their chain segment, except that opposite outer vertices may use their two end segments and \(P_{st}\).
\item[\textup{(b)}] The detours from \(y_j\) go precisely to \(x_0,\ldots,x_{r_j-1}\), where \(b=r_0\ge\cdots\ge r_{c-1}\ge1\).
\item[\textup{(c)}] A path from an internal vertex to a vertex off \(C\) leaves by one end, using the end on its own side if it is outer. At a central vertex the prescribed choice minimizes the two entry costs under \(w_0\).
\end{enumerate}
Then positive weights on \(C\), together with \(w_0\) off \(C\), realize the original system. All pairwise distances on \((V(G)\setminus V(C))\cup\{s,t\}\) are preserved.
\end{lemma}
\begin{proof}
If \(C\) has no internal vertices, there is nothing to restore. Its single edge \(st\) is retained as a labeled edge, so \(w_0\) already realizes the original system. We may therefore assume that \(C\) has at least one internal vertex.

To see the path pattern, the vertices reached directly along \(C\) from \(s,t\) form a prefix and a suffix. They cover \(C\), since a path from \(s\) entering through \(t\) contains the direct segment from \(t\). Their common internal vertices are the central ones. Two vertices in either interval are joined directly by consistency. An outer vertex must exit by its own end, since the segment to the other end is not prescribed. A detour between opposite outer vertices contains \(P_{st}\), and truncating it toward either end gives another detour. This gives the nested prefixes in \textup{(b)}, with the entire opposite list detouring to each end.

Choose \(0=u_0<\cdots<u_b=1\) and put \(v_0=0\). For \(j>0\) choose \(1-v_j\) in \((u_{r_j-1},u_{r_j})\) in strictly decreasing order. The gaps move weakly to the left, and repeated gaps admit distinct choices in that order. Thus \(u_i+v_j<1\) exactly when \(i<r_j\), and the sum is greater than one otherwise. Take \(\lambda>\max\{0,M_0-D\}\) and put \(M=D+\lambda\). Assign the coordinates
\[
 X_i=-M+\lambda u_i \quad\text{to }x_i,\qquad
 Y_j=M-\lambda v_j \quad\text{to }y_j.
\]
Keep the central coordinates. The two prescribed endpoint segments give \(2w_0(C[s,z])-M_0=d_0(s,z)-d_0(t,z)\), whose absolute value is at most \(D\). Since \(X_i<-D\) and \(Y_j>D\), all coordinates increase strictly along \(C\) from \(-M\) to \(M\). Half of each consecutive gap gives a positive edge weight.

A prescribed path between vertices outside the chain interior cannot traverse \(C\), by consistency with \(P_{st}\). Such a path keeps its weight. Any competitor using the chain must traverse it in full and gains \(M-M_0>0\), so the distances between those vertices remain fixed. For chain coordinates \(\xi\le\eta\), the direct cost is \((\eta-\xi)/2\). The cheapest detour uses \(P_{st}\) and its cost minus the direct cost is \(M+D-(\eta-\xi)\). For \(x_i,y_j\) the difference is \(\lambda(u_i+v_j-1)\), with the sign prescribed in \textup{(b)}. Two vertices on the same outer side, an outer and a central vertex, or two central vertices satisfy \(\eta-\xi\le M+D\). Their prescribed direct segment is therefore shortest.

For an internal vertex of coordinate \(X\) and a vertex \(r\) outside the chain, the cost through \(s\) minus that through \(t\) is \(X+D_{sr}-D_{tr}\), where \(D_{ir}=d_0(i,r)\). The triangle inequality gives \(|D_{sr}-D_{tr}|\le D\). Thus \(X<-D\) favors \(s\) and \(X>D\) favors \(t\). For any fixed vertex \(r\) outside \(C\), the entry costs from a central vertex to \(r\) through \(s\) and through \(t\) each increase by \((M-M_0)/2\). Their difference is unchanged, so the prescribed entry still attains the minimum.
\end{proof}

\begin{theorem}[Metrizability of the variable-length families]\label{thm:crsh}
For all positive integers $p,q$, the graphs $V^i(p,q)$, $0\le i\le3$, are metrizable. In particular, every subdivision of $K_4$ with at most two long edges is metrizable.
\end{theorem}

\begin{proof}
\emph{The two chains of \(V^3(p,q)\).}
Assume first that the five fixed edges \(03,04,12,13,24\) are prescribed. We construct target distances \(D_{ij}\) on the five core vertices before assigning the individual edge weights. On a chain from \(s\) to \(t\) of total weight \(M\), give \(x\) the coordinate \(X=2w(s\leadsto x)-M\). Its distances along the chain to \(s,t\) are \((M+X)/2,(M-X)/2\). Retain the endpoints and the central points. A path between retained points uses a suppressed segment in full or avoids its interior, so suppression preserves consistency. For a root \(r\), the cost of entry through \(s\) minus that through \(t\) is \(X-(D_{rt}-D_{rs})\). The prescribed entries through \(s\) form a prefix by consistency. Use coordinate \(Y\) on the second chain.

\emph{The four exit and entry choices.} For \(x\) on \(s\leadsto t\) and \(y\) on \(u\leadsto v\), write \(\ell_i=w(x\leadsto i)\) for \(i=s,t\) and \(m_j=w(j\leadsto y)\) for \(j=u,v\). The row specifies where a route first leaves the first chain, and the column where it last enters the second. The four costs are
\[
\begin{array}{c|cc}
 &u&v\\\hline
 s&\ell_s+D_{su}+m_u&\ell_s+D_{sv}+m_v\\
 t&\ell_t+D_{tu}+m_u&\ell_t+D_{tv}+m_v .
\end{array}
\]
Once the core distances are realized, each cell gives a walk of that cost. Conversely, the portion of any shortest route between its exit and entry costs at least the corresponding core distance. Thus the least cell equals \(d(x,y)\).

In row \(i\), \(P_{iy}\) selects a column. In column \(j\), \(P_{xj}\) selects a row. By consistency, the corner used by \(P_{xy}\) must be selected in both directions. We choose coordinates so that each prescribed endpoint choice minimizes the cost in its row or column. If there is just one mutual choice, this suffices: if neither map is constant, both are bijections, and their composition either fixes both rows or interchanges them. A unique mutual choice therefore makes one map constant. Moving first by that map and then by the other reaches the prescribed corner from any cell without increasing the cost.

Two opposite corners can both be selected only where the two endpoint roots disagree on each chain. On this product of intervals, fix \(x\) and one corner. The points \(y\) choosing it form a prefix when read from its entry end: moving \(y\) toward that end takes a subpath of \(P_{xy}\). Moving \(x\) toward the same corner's exit preserves the entire prefix. Thus the prefixes are nested.

In the common coordinates below, the cost of the first corner minus the second is \(X-Z\). In increasing \(Z\)-order the first corner is chosen on a suffix. Insert each \(X\) just before that suffix, preserving the order of points on its own chain. Nestedness makes these insertions compatible, even when several cuts coincide. A root that enters through the initial endpoint has entry bit \(0\), and entry through the final endpoint has bit \(1\). In the original chain order insert its threshold between the last \(0\) and the first \(1\), or outside the list for constant entry. To impose a sum \(2t_0\) on two free thresholds, translate the merged list to put their midpoint at \(t_0\), then contract it about \(t_0\) until it fits the required open interval.

\emph{Core routes and distance profiles.} We use the following coordinate order for the ten target distances.
\begin{equation}\label{eq:profile-vector}
 \mathbf d=(a,b,c,d,e,f,M_A,M_B,g,h)
 =(D_{01},D_{02},D_{03},D_{04},D_{12},D_{13},
   D_{14},D_{23},D_{24},D_{34}).
\end{equation}
All distance vectors below use this order. Give each fixed edge its endpoint distance, and give the chains \(A=14,\ B=23\), oriented as written, total weights \(M_A,M_B\). The target distances are realized if they satisfy the triangle inequalities and each prescribed core route has weight equal to its endpoint distance.

In the directions \(1\to4\) and \(2\to3\), write \(\sigma_r,\tau_r\) for the entry bits of root \(r\) on \(A,B\), respectively. Their inequalities are pointwise. The two possible pairs of competing corners determine \(Z\), the common interval \([L,U]\), and the root-\(0\) thresholds \(u,v\) for \(X,Z\).
We use \(\mathrm O\) and \(\mathrm D\) to denote the two competing-corner configurations \((1,3)/(4,2)\) and \((1,2)/(4,3)\), respectively.
\[
\begin{array}{c|c|c|c}
\text{corners}&Z&[L,U]&(u,v)\\\hline
\mathrm O:(1,3)/(4,2)&g-f+Y&[g-e,h-f]&(d-a,g-f+c-b)\\
\mathrm D:(1,2)/(4,3)&h-e-Y&[h-f,g-e]&(d-a,h-e-c+b).
\end{array}
\]
For example, the difference for the first pair is \(X-Y+f-g=X-Z\). For the second it is \(X+Y+e-h=X-Z\), so the \(B\)-list is read in reverse. With respect to the common coordinate, the points before, inside, and after the interval form the prefix, middle, and suffix, respectively. When one middle list is empty, the other still fixes the orientation if its roots disagree, and there is no cross-chain comparison to impose there. Write \(Q_{ij}\) for the prescribed core route, denoting each whole marked chain by its endpoints.

A core route containing the ends of any fixed edge must use that edge between them. For example, the route \(3214\) is excluded because its \(31\)-subpath would differ from the prescribed edge \(31\). Tracing the remaining routes gives
\[
 Q_{14}\in\{A,124,1304\},\quad
 Q_{23}\in\{B,213,2403\},\quad
 Q_{34}\in\{304,314,324,3124\}.
\]
The two letters in the side type record, in order, the first steps of \(Q_{01}\) and \(Q_{02}\). Write \(L\) for departure through \(3\) and \(R\) for departure through \(4\), giving the types \(LR,RR,LL,RL\).
A left route to $1$ gives $a=c+f$ and $\sigma_3\le\sigma_0$; a right route gives $a=d+M_A$, $\sigma_0=1$, and excludes $Q_{14}=1304$.
A right route to $2$ gives $b=d+g$ and $\tau_4\le\tau_0$; a left route gives $b=c+M_B$, $\tau_0=1$, and excludes $Q_{23}=2403$.
Type $RL$ forces $Q_{14}=A,Q_{23}=B$.

If $Q_{34}=304$, also $\sigma_3\le\sigma_0,\tau_4\le\tau_0$.
If $Q_{34}=314$, then $Q_{14}=A$, $Q_{23}\in\{B,213\}$, $\sigma_3=0$, and $\tau_4\le\tau_1$.
The case $324$ is its image under
$\pi=(1\,2)(3\,4)$. Finally, $3124$ forces
$Q_{14}=124,Q_{23}=213$, excludes $RL$, and gives
$\sigma_3=\tau_4=0$. These restrictions follow by taking
subpaths of the core routes and exhaust them. Only the $304$
case can have direction $\mathrm D$.

For side type \(LR\), put \(c=(S-u-f)/2,\ d=(S+u+f)/2\). Thus \(S=c+d\) sets the scale and \(u=d-c-f\) fixes the threshold on \(A\). The table below selects \(f\) and, for \(C\), the distance \(e=D_{12}\). In the coordinate order of \cref{eq:profile-vector}, the three profiles are
\[
\begin{aligned}
 C_0(S,f,u)&=(c+f,d+f,c,d,S,f,S+f,S+f,f,S),\\
 C(S,f,u;e)&=(c+f,d+f,c,d,e,f,e+f,e+f,f,e+2f),\\
 K(f,u)&=(c+f,d+10,c,d,20,f,20,20+f,10,20+f)\quad(S=50).
\end{aligned}
\]
Each row below fixes \(Q_{34}\) and selects a profile to realize both its core routes and its entry thresholds. In direction \(\mathrm O\), \(F_A,F_B\) record whether root \(0\) switches in the respective prefix, before the middle interval. With neither flag, put the merged list near the indicated \(t_0\), with \(u+v=2t_0\) and \(|u-t_0|,|v-t_0|<1\). With \(F_A\) alone, \(F_B\) alone, or both flags, take \((f,u,v)=(11/2,-11,0),(11/2,0,-11),(11,-11,-11)\), respectively. Keep the middle points in \((-1,1)\) and split each flagged prefix at \(-11\).
\[
\begin{array}{c|c|c|c}
 Q_{34}\ (LR,\mathrm O)&\text{no flag}&t_0&\text{with flags}\\\hline
304&C_0(40,10,u)&-10&C_0(10+f,f,u)\\
314&K(5,u)&-5&K(f,u)\\
3124&C(60,10,u;30)&-10&C(50,f,u;10+f)
\end{array}
\]
The unflagged intervals \((L,U)\) are \((-30,30),(-10,20),(-20,40)\), respectively. In the flagged cases their left endpoint is \(-10\). For instance, in row \(304\) with \(F_A\) alone, \(c=21/2,d=5\) give \((L,U)=(-10,10)\) and \((u,v)=(-11,0)\). Thus the \(A\)-prefix can switch before the two middle lists merge near zero. For \(314\) a \(B\)-suffix fits in \((20,21)\); for \(3124\) no suffix occurs. For \(304/LR/\mathrm D\) use \(C_0(2,3,-3)\), with interval \((-1,1)\) and thresholds \(-3,3\).

For \(304/RR\), set \(b=d+g,\ a=b+e,\ f=b+c-e,\ M_A=e+g,\ M_B=b+c,\ h=c+d\). In direction \(\mathrm D\), take \((c,d,e,g)=(2,1,1,2)\). In direction \(\mathrm O\), take \((20,5/2,10,5)\), replacing \(5/2\) by \(11/2\) when \(F_B\) holds. The latter two choices give \((-5,5)\) and \(B\)-threshold \(0\) or \(-6\). The \(A\)-bit is one. For \(304/RL\) use \((3,3,1,1,e,2,2,2,2,2)\), with \(e=1\) for \(\mathrm D\) and \(e=3\) for \(\mathrm O\). Both bits are one and the intervals are \((0,1),(-1,0)\), respectively.

The remaining profiles all use direction \(\mathrm O\). The last column gives an open interval in which to merge the middle lists.
\[
\begin{array}{c|l|c}\text{core path/side type}&\mathbf d&\text{merge interval}\\\hline
314/RR&(15,20,30+\beta,10,10,20,5,30,10,25)&(2,3)\\
314/LL&(30,40,10,30+u,10,20,20,30,20,40)&(14,16)\\
314/RL&(10,10,5,5,8,5,5,5,10,10)&(3,4)\\
3124/RR&(40,30,40+\gamma,20,10,20,20,30,10,40)&(9,11)
\end{array}
\]
In the first and last rows the \(B\)-threshold is \(\beta\) or \(\gamma\), and in the second row the \(A\)-threshold is \(u\). Use \((\beta,u,\gamma)=(5/2,15,10)\) for a switch in the middle. A prefix switch instead takes \(\beta=-1/2,\ \gamma=-1/2\), or \(u=19/2\) in its respective row. In the \(RL\) row both root-\(0\) entries are constant. Apply \(\pi\) for \(324\), and to interchange \(RR,LL\) for \(304,3124\).

\emph{Checking the profiles.} First check the triangle inequalities for the core distances, equivalently the three nonnegative triangle slacks for each triple. For example, at \(012\) these slacks for \(C_0\) are \(2c,2d,2f\). For \(C\) the additional bounds are \(S\ge e+2f\) and \(|u+f|\le e\). Second, the edge sums along the permitted core routes must equal the corresponding distances. For example, in the \(3124\) row of \(C\), \(D_{34}=f+e+f\), \(D_{14}=e+f\), and \(D_{23}=e+f\), as required by the three prescribed routes. Finally place the remaining prefixes and suffixes between their thresholds and the chain endpoints, whose coordinates are \(\pm M_A,\ g-f\pm M_B\), or \(h-e\pm M_B\). These placements give the prescribed row and column minima. In a middle interval the merged order also compares the two competing corners. For a free threshold the triangle slacks and the differences defining the admissible interval are affine in that threshold. It therefore suffices to substitute the two endpoints of its allowed range. At equality either minimizing entry can be prescribed.

On any chain with an outer internal vertex, \(P_{st}\) avoids the interior, since a prescribed whole chain would make every point central. The prefix and suffix argument of \cref{lem:chain-restoration} gives the nested detours and the forced outer exits. Each compressed chain has weight \(D_{st}\), so its subsegments are shortest. The entry and corner comparisons above realize the remaining compressed prescriptions.

Omit a restoration if its chain has no outer internal vertex. First apply the lemma to \(A\) with \(B\) still compressed. Replacing whole segments of \(B\) preserves the subpaths that determine the choices on \(A\). The ends and retained central vertices of \(B\) belong to the realized core and lie outside the interior of \(A\). Their pairwise distances and the weights on compressed \(B\) therefore stay fixed. This first application also realizes every prescribed path from a restored point of \(A\) to a retained point of \(B\).

Now restore \(B\) with all of \(A\) present. Its nested detours and forced outer exits depend only on the prescriptions. For a retained central \(y\in B\) and any \(r\) off \(B\), including a restored point of \(A\), the prescribed \(P_{ry}\) is now shortest. Its chosen entry attains this distance by subpath consistency, while the other entry gives a competing walk. This verifies \textup{(c)} for the second application. Restoring \(B\) preserves the distances from every vertex \(r\) outside \(B\) to the two ends of \(B\). The two entry costs from a retained central vertex \(y\in B\) to \(r\) therefore each increase by half the increase in the total weight of \(B\). Thus the previously realized \(P_{ry}\) remains shortest.

For internal points \(x\in A,y\in B\), every competing path leaves \(A\) at \(i\in\{1,4\}\) and enters \(B\) at \(j\in\{2,3\}\), since the internal vertices have degree two. The four costs above therefore give \(d(x,y)=\min_{i,j}(\ell_i+D_{ij}+m_j)\). If \(x\) is outer, \(X+D_{1j}-D_{4j}\) has the sign of \(X\) for either \(j\), since \(|X|>D_{14}\ge |D_{1j}-D_{4j}|\). Thus the minimizing exit in both columns is \(i=1\) when \(X<0\) and \(i=4\) when \(X>0\). In that row the entry prescribed by \(P_{iy}\) minimizes the cost, and consistency gives the same corner for \(P_{xy}\). An outer \(y\) is handled by interchanging the chains. If both points are central, all four costs increase by half the sum of the two chain-weight increases, preserving the minimum already attained by the prescribed corner. The single-chain comparisons cover pairs involving an endpoint. Both applications preserve the distances among the five core vertices.

This gives the weights when all fixed edges are prescribed. If a fixed edge is unused, delete it. Deleting \(03\) or \(04\) leaves one theta block with a one-edge arm, deleting \(12\) leaves \(\Theta(2,p+1,q+1)\), and deleting \(13\) or \(24\) leaves one theta block with a one-edge arm. All other blocks are bridges. By \cref{thm:theta,prop:blocks,lem:support}, \(V^3(p,q)\) is metrizable in these cases as well. Suppressing \(0\) gives a metrizable topological minor by \cref{thm:known-positive}.

\textbf{Replacing a triangle by a star.} First take a triangle \(rtu\) and three arms of lengths \(1,a,b\) from \(s\) to \(r,t,u\). If all triangle edges are prescribed, replace each used \(ij\) by \(ihj\) through a new center \(h\). Consistency forces a path meeting two triangle vertices to use their edge, so none meets all three. In the tree of prescribed paths from \(x\), any triangle edge forces entry to \(h\) through its nearer end. Two triangle edges in the tree point away from their common end and force the same entry. Once the entry through \(i\) is forced for \(x\), every vertex on the prescribed \(xi\)-segment must enter through \(i\), by the subpath identity.

At a free arm point \(x\), enter \(h\) through that arm's triangle endpoint \(i\). The prescribed \(xi\)-path follows the arm, since going around would use a triangle edge. A forced vertex on this segment must enter at \(i\). Passing it toward another entry would use two triangle edges, while going back toward \(x\) would force \(x\). At a free \(s\) use \(srh\). All suffixes now agree. Realize the resulting \(\Theta(2,a+1,b+1)\) by Theorem \ref{thm:theta} and set \(w(ij)=w(ih)+w(hj)\). Competitors expand to walks of unchanged weight. Deleting an unused triangle edge instead leaves a theta graph with a short arm of length at most two.

\emph{The graph \(V^2\).} In \(V^2\) replace triangle \(013\) by a star when the fixed edges are prescribed. Free points on \(A,B\), including \(4,2\), enter through \(1,3\), respectively, by the same suffix argument. The new center has arms of lengths \(1,p+1,q+1\) to triangle \(024\), the case just proved. An unused edge at \(0\) leaves the adjacent-arm \(K_4\) subdivision treated above. After deleting \(13\), remove \(02,04\) along \(0-3-B-2,0-1-A-4\) to leave a cycle. Reflection covers \(24\).

\emph{The graph \(V^1\).} In \(V^1\) replace triangle \(024\) by a star. Free points on \(A\), including \(1\), enter through \(4\), and a free \(3\) through \(0\). A free interior \(x\) on \(B\) enters at \(2\) if \(P_{x2}\) is direct. Otherwise \(P_{x2}\) goes via \(3\), and \(P_{x0}\) via \(30\), since entry at \(2\) would force \(20\). Any forced entry for vertex \(3\) is through \(0\) or \(2\), because \(P_{30}=30\) and \(P_{32}\subset P_{x2}\) uses no edge of the triangle \(024\). Follow \(B\) to \(3\) and use its entry. Every forced point on this segment goes through \(3\), since going through \(x\) would force \(x\). Every free point follows \(3\) by consistency of \(P_{x2}\). The chains from \(1\) to \(h\), \(h\) to \(3\), and \(3\) to \(2\) have lengths \(p+1,2,q\), with other edges \(12,13,2h\). Thus \(V^3(p+1,q)\) supplies the weights. For an unused fixed edge the following table gives the compliant reductions.

\[
\begin{array}{c|l|l|l}
\text{missing} & \text{compliant deletions }(e,P) & \text{known graph} & \text{justification}\\\hline
02 & \varnothing & V^3(p,q) & \text{earlier case}\\
12 & \varnothing & V^2(p,q) & \text{delete }01\\
24 & \varnothing & V^3(p+1,q) & \text{suppress }0\\
03 & (12,1-3-B-2),\ (24,2-0-4) & \text{cycle} & \text{outerplanar}\\
13 & (02,0-3-B-2),\ (24,2-1-A-4) & \text{cycle} & \text{outerplanar}\\
04 & (12,1-A-4-2) & \Theta(q,2,p+2) & \text{two-edge arm}
\end{array}
\]

For example, after deleting \(03\), the path \(1-3-B-2\) is flat, so \(12\) can be deleted. The vertex \(0\) then supplies the flat alternative \(2-0-4\) to \(24\). The first three rows use the preceding \(V^3,V^2\) cases and closure under topological minors. In the last three rows the cycle or theta graph is metrizable by \cref{thm:known-positive,thm:theta}. Compliant reduction and extension from the support then give the required realization (\cref{prop:terminal-reduction,lem:support}).

\emph{The graph \(V^0\).} In \(V^0\), assume all fixed edges are prescribed. If \(P_{43}\) ends in \(03\) or \(13\), replace every use of \(01\) by \(031\). The fixed triangle edges keep \(2,3\) off such a path, whose vertices other than \(0\) lie on \(A\). From \(A\) a path to \(3\) ends in \(13\) or \(03\). On the \(0\)-side of the replaced edge it must end in \(03\), since extending the path to \(1\) by \(13\) would contain \(013\). Similarly it ends in \(13\) on the \(1\)-side. The substitutions are therefore consistent. Realize on \(V^1\) and set \(w(01)=w(031)\). If \(P_{43}\) enters along \(B\), it starts with \(42\). Swap \(1,2\) and \(3,4\) to reduce via \(02\) to \(V^1(q,p)\).

An unused \(12\) leaves \(V^2\), and an unused \(01\) or \(02\) leaves a copy of \(V^1\). After deleting \(03\) or \(04\), remove \(12\) along \(1-3-B-2\) or \(1-A-4-2\) to reach a subgraph of \(V^2\). After \(13\), remove \(02\) along \(0-3-B-2\) to reach a subgraph of \(V^0-02\). Reflection covers \(24\). These paths stay flat even when \(p=1\) or \(q=1\). Finally deleting \(12\) or \(24\) from \(V^1(a-1,b)\), \(a\ge2,b\ge1\), extends \(A\) by \(31\) or \(04\), yielding chains of lengths \(a,b\) on adjacent or opposite \(K_4\) edges. Allow \(b=1\) and include \(K_4\) itself by Proposition \ref{thm:known-positive}.
\end{proof}

\subsection{Finite graphs on seven and eight vertices}\label{sec:finite}
We first construct positive edge weights for consistent neighborly systems. If a system leaves an edge unused, we realize it on the graph obtained by deleting that edge and extend the weights to the original graph by \cref{lem:support}.

In the seven-vertex cases below, a prescribed path of at least four edges is covered by \cref{lem:outside-vertex}. It suffices to treat systems in which every prescribed path has at most three edges. Deleting an edge at a subdivision vertex leaves a leaf attached to a six-vertex graph, so the resulting graph is metrizable by \crefrange{thm:known-positive}{prop:blocks}.

\Needspace{6\baselineskip}
\begin{definition}[Subdivisions $T_7^{\mathrm T},T_7^{\mathrm S},T_8^{\mathrm P}$ of the tetrahedral graph $K_4$]\label{def:t-family}
Label the vertices of the tetrahedral graph $K_4$ by $A,B,C,D$ as in \cref{fig:exceptional-subdivisions}. Subdividing each edge of the triangle $ABC$ once gives $T_7^{\mathrm T}$. Subdividing each edge of the three-edge star centered at $D$ once gives $T_7^{\mathrm S}$.
For $T_8^{\mathrm P}$, follow the path $A-B-C-D$ and replace $AB,BC,CD$ by paths of lengths $2,3,2$, respectively. The other three edges retain length one.
\end{definition}

\begin{theorem}\label{thm:t-family}\label{cor:t-family}
The graphs $T_7^{\mathrm T},T_7^{\mathrm S},T_8^{\mathrm P}$ are metrizable.
\end{theorem}

\begin{figure}[H]
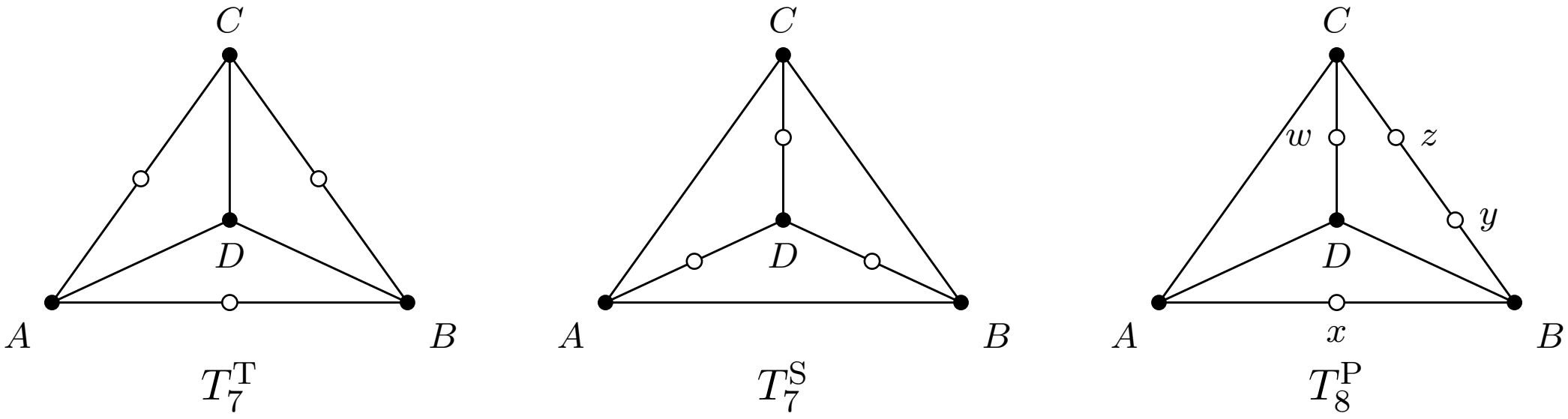

\centering
\PaperGraphTFamily
\caption{Subdivisions of \(K_4\). Hollow vertices subdivide the edges of triangle \(ABC\) (left), the three edges at \(D\) (center), and the edges of \(ABCD\) to lengths \(2,3,2\) (right).}\label{fig:exceptional-subdivisions}
\end{figure}
\begin{proof}
\emph{The subdivided triangle \(T_7^{\mathrm T}\).} In \(T_7^{\mathrm T}\), the vertices \(A,B,C\) form one part of a bipartition and \(D\) and the three subdivision vertices form the other. Thus \cref{thm:known-positive} applies.

\emph{The subdivided star \(T_7^{\mathrm S}\).}
Write \(t x_i u_i\) for the three arms, with outer triangle \(u_1u_2u_3\). If a midpoint pair uses \(x_i u_i u_j x_j\), the outside vertices are \(t,x_k,u_k\), with \(N(x_k)=\{t,u_k\}\) for the remaining index \(k\). \Cref{lem:outside-vertex} applies. 

Otherwise all midpoint pairs are prescribed through \(t\). Give the outer edges weight three and give the \(i\)-th arm total weight \(D_i=2\) if \(P_{tu_i}=t x_i u_i\), or \(D_i=5\) otherwise. Split its total as \((D_i+1)/2,(D_i-1)/2\), from \(t\) outward. A prescribed \(t u_i\)-path not using its own arm uses a weight-two arm and one triangle edge, of total weight five. The lengths \(D_i\) and the triangle weights form a metric on the four branch vertices and give their graph distances. 

For \(i\ne j\), the costs from \(x_i\) to \(u_j\) through \(t\) and through \(u_i\) differ by \((D_i+1)/2+D_j-((D_i-1)/2+3)=D_j-2\). When \(D_j=5\) consistency and the three-edge bound rule out going through \(t\), and when \(D_j=2\) both entries tie. For \(x_i,x_j\), the path through \(t\) is one unit shorter than using \(u_i u_j\). A mixed entry goes through a full arm and adds twice its outer segment weight to the path through \(t\). Deleting any outer edge gives \(\Theta(2,3,3)\), so \cref{thm:theta,lem:support} also cover proper supports.

\emph{The path subdivision \(T_8^{\mathrm P}\).} Use the chains \(A-x-B,\ B-y-z-C,\ C-w-D\) and the three edges \(AC,AD,BD\) in \cref{fig:exceptional-subdivisions}.
Write \(L=AxB,\ M=ByzC,\ R=CwD\). Neighborliness makes \(x,w\) central. If \(y\) or \(z\) is noncentral, \(P_{BC}\) avoids the interior of \(M\). Suppress its outer internal vertices. This preserves consistency because a path between retained vertices traverses each suppressed segment in full whenever it uses it. With no central point left on \(M\) the only long edges are the opposite edges \(AB,CD\). With one central point the core is \(V^3(2,2)\). In either case \cref{thm:crsh} realizes the compressed system. For its weighting \(w_0\) and distance \(d_0\), the parameter \(D\) of \cref{lem:chain-restoration} is \(D_{BC}=d_0(B,C)=w_0(P_{BC})\). Any retained central point \(p\) has coordinate \(d_0(B,p)-d_0(C,p)\in[-D_{BC},D_{BC}]\).

For \textup{(a)}, two points in the direct prefix from \(B\) or in the direct suffix from \(C\) lie on a common prescribed chain segment. Only opposite outer points can therefore detour. Their nondirect route must follow the two end segments of \(M\) and use \(P_{BC}\) between them by consistency. Truncating such a detour toward \(B\) or \(C\) gives the nested prefixes in \textup{(b)}. For \textup{(c)}, an outer point must exit by its own end, since exiting by the other would prescribe its direct segment to that end. For a retained central \(p\) and a vertex \(r\) off \(M\), let \(i\in\{B,C\}\) be the end used by \(P_{pr}\). The core realization gives \(d_0(p,r)=d_0(p,i)+d_0(i,r)\), and the cost through the other end is at least \(d_0(p,r)\) by the triangle inequality. The lemma now restores the suppressed points of \(M\).

Now suppose both \(y,z\) are central. Write \(Q\) for a prescribed core route. Once a core route enters a subdivided chain it must traverse the entire chain. If it meets both ends of a fixed edge, consistency makes them consecutive on the route. Tracing the simple core paths with these two restrictions gives
\[
\begin{gathered} Q_{AB}\in\{L,ADB,AC+M\},\quad Q_{CD}\in\{R,CAD,M+BD\},\\ Q_{BC}\in\{M,BDAC,L+AC,BD+R\}. \end{gathered}
\]
Give \(AC,AD,BD\) weights \(\ell,m,n\), respectively. Choose target distances \(a_0=D_{AB},c_0=D_{CD}\) and give the two outer chains these total weights. Write \(b\) for the weight of \(M\) and \(Y,Z\) for the coordinates of \(y,z\), with \(-b<Y<Z<b\). Coordinates \(X,W\) give the weights of \(Ax,xB,Cw,wD\) as \((a_0+X,a_0-X,c_0+W,c_0-W)/2\). For a root \(i\), the cost of entry through \(B\) minus that through \(C\) at a middle coordinate \(T\) is \(T-(D_{iC}-D_{iB})\). Write \(\alpha,\delta,u,v\) for these four thresholds at \(A,D,x,w\), respectively. At each of \(y,z\), the roots entering from \(C\) must form an initial segment in threshold order. Consistency nests the segment for \(y\) in that for \(z\). We choose core and outer weights realizing a compatible order, then place the two middle coordinates.

\emph{Core route \(Q_{BC}=BDAC\).} Its subpaths force \(Q_{AB}=ADB,\ Q_{CD}=CAD\). Use \(a_0=m+n,\ c_0=\ell+m,\ b=\ell+m+n,\ X=n-m,\ W=m-\ell\). This gives
\[
 (\alpha,\delta,u,v)=(\ell-m-n,\ \ell+m-n,\ \ell+n-m,\ m-\ell-n).
\]
The prescribed entries allow an order with \(\alpha<\delta,\ \alpha<u,\ v<\delta\). For example, when \(D\) enters through \(C\), its path contains the entry from \(A\). The other two implications follow from \(xA,wD\). If \(\alpha\) comes first, only \(v<\delta\) restricts the remaining three. If \(v\) comes first, \(\alpha\) must be next. The five resulting orders and weights are
\[
\begin{array}{c|c}
 \text{increasing thresholds}&(\ell,m,n)\\\hline
 \alpha<v<\delta<u &(1,2,3)\\
 \alpha<v<u<\delta &(2,3,2)\\
 \alpha<u<v<\delta &(1,3,1)\\
 v<\alpha<\delta<u &(3,1,2)\\
 v<\alpha<u<\delta &(3,2,1).
\end{array}
\]
Here \(a_0>|X|\) and \(c_0>|W|\), and the remaining free outer entries tie.

\emph{Core route \(Q_{BC}=L+AC\).} Consistency forces \(Q_{AB}=L\) and permits \(Q_{CD}=CAD\) or \(R\). Put \(b=a_0+\ell,\ X=n-m\). The first three thresholds are \(\alpha=\ell-a_0,\ \delta=c_0-n,\ u=\ell+n-m\). If \(wB\) enters through \(D\), put \(W=m-\ell\) and \(v=m-\ell-n\). With \(Q_{CD}=CAD\) the same three order constraints apply, so use the five rows above with \(a_0=m+n,\ c_0=\ell+m\). With \(Q_{CD}=R\), only \(\alpha<u,\ v<\delta\) are required. Those five rows still apply. The sixth order, \(v<\delta<\alpha<u\), uses \((\ell,m,n,a_0,c_0)=(1,2,3,2,3/2)\), giving thresholds \((\alpha,\delta,u,v)=(-1,-3/2,2,-2)\) and \(X=W=1\).

If \(wB\) enters through \(C\), consistency forces \(wA,wy,wz\) through \(C\) and \(xw\) through \(AC\). Put \(W=n-a_0-\ell,\ v=-b\). For \(CAD\), set \(c_0=\ell+m\). The two orders \(\alpha<\delta<u,\ \alpha<u<\delta\) use \((\ell,m,n,a_0)=(1,2,3,2),(1,3,2,2)\), respectively. For \(R\), the orders \(\delta<\alpha<u,\ \alpha<\delta<u,\ \alpha<u<\delta\) use \((\ell,m,n,a_0,c_0)=(1,2,3,2,3/2),(1,2,3,2,3),(1,3,2,2,3)\), respectively.

\emph{Core route \(Q_{BC}=BD+R\).} The reflection \((A\,D)(B\,C)(x\,w)(y\,z)\) carries the previous case to this one. It exchanges \(\ell,n\) and \(a_0,c_0\), fixes \(m,b\), and sends \((X,W)\) to \((-W,-X)\). The thresholds become \((-\delta,-\alpha,-v,-u)\), and the middle coordinates become \((-Z,-Y)\).

\emph{Core route \(Q_{BC}=M\).} Label the choices for \(AB,CD\) by \(O,H,M\) according as the route uses its own chain, the two fixed edges, or the middle chain. Write \(s=\ell+n-m\) and set
\[
 m=\ell+n-s,\quad a_0=\ell-\alpha,\quad c_0=n+\delta,\quad
 X=u-\ell,\quad W=n+v.
\]
Choose \(-b\le u,v\le b\). Substitution in the two entry costs gives the thresholds \(\alpha,\delta,u,v\). Subpath consistency allows the order \(\alpha<u,\ v<\delta\), and also \(\alpha<\delta\) if either core choice is \(H\). For \(xC,xD\) subtract the cost through \(B\) from that through \(A\), and for \(wA,wB\) subtract the cost through \(D\) from that through \(C\). The four differences are \(u-b,\ u-s,\ v+s,\ v+b\), respectively. Subtract the \(BD\) cost from the four costs for \(xw\). In the order \(AC,AD,BC,BD\) the differences are \(u+v,\ u-s,\ v+b,\ 0\).

The following bounds ensure the core triangle inequalities and positive outer segments.
\[
\begin{gathered}
 |\alpha|,|\delta|\le b,\quad s\ge\max(\alpha,-\delta),\\
 2\ell\ge\max(b+\alpha,s+\alpha,s+\delta),\quad 2\ell>\alpha+u,\\
 2n\ge\max(b-\delta,s-\alpha,s-\delta),\quad 2n>-\delta-v .
\end{gathered}
\]
An \(M\) choice fixes \(\alpha=-b\) at \(AB\) or \(\delta=b\) at \(CD\). An \(H\) fixes \(2n=s-\alpha\) or \(2\ell=s+\delta\), respectively. For \(H\) require \(s\ge b+\alpha-\delta\), also \(s>\alpha,\ s+\delta+v>\alpha\) at \(AB\), or \(s>-\delta,\ s+\delta>\alpha+u\) at \(CD\). Any free \(\ell,n\) may be \(1+b+|\alpha|+|\delta|+|u|+|v|+|s|\). If both are fixed, \(m=(\delta-\alpha)/2>0\). These bounds keep the chain segments positive while allowing us to set the order of the entry thresholds.

We now choose \(b,s\) and the free thresholds according to the prescribed \(xw\) corner, respecting the nested sets of entries at \(y,z\).
\begin{enumerate}\setlength{\itemsep}{0pt}\setlength{\parskip}{0pt}
\item[(i)] \emph{Corner \(AD\).} Set \(b=1,s=10\). Put the free thresholds in \((-1/2,1/2)\), except that \(xC\) through \(B\) forces \(u=1\), and \(wB\) through \(C\) forces \(v=-1\). Relative to the \(BD\) corner, the cost difference for \(AD\) is at most \(-9\), whereas each of the other three differences is at least \(-2\).
\item[(ii)] \emph{Corner \(BC\).} Set \(b=u=s=1,\ v=-1\). All four costs tie. Place the free \(\alpha,\delta\) in \((-1/2,1/2)\).
\item[(iii)] \emph{Corner \(AC\), with \(wB\) through \(D\).} Give the free thresholds distinct integer ranks and translate to \(u=-v\). Put \(s=u\). With neither choice \(M\), take \(b=1+\max(|\alpha|,|\delta|,|u|,|v|)\) if no \(H\) occurs, and \(b=\delta-\alpha+u\) otherwise. The latter exceeds every absolute threshold since \(\alpha<u,\ -u<\delta,\ \alpha<\delta\). With an \(M\), rank only free thresholds, take \(b\) one greater than their maximum absolute value, and set the fixed endpoints. The remaining strict \(H\) bound is \(u>-\delta\) or \(u>\alpha\). Now \(AC,AD,BD\) tie and \(BC\) costs more.
\item[(iv)] \emph{Corner \(AC\), with \(wB\) through \(C\).} Put \(s=u,\ v=-b\). With no \(M\), rank \(\alpha,\delta,u\) and translate until \(u+\delta>0\). Set \(J=\max(|\alpha|,|\delta|,|u|)\). With no \(H\) use \(b=1+J\); with an \(H\) use \(b=(J+u+\delta-\alpha)/2\), translating until all three ranks are positive. Since both \(u\) and \(\delta\) exceed \(\alpha\) when an \(H\) occurs, \(J<b<u+\delta-\alpha\) in the latter case. With an \(M\), order only free thresholds, impose \(u+\delta>0\) when \(AB=M\), take \(b\) one greater than their maximum absolute value, and set the fixed endpoints. For two \(M\)'s use \(b=1,\ s=u=0\). Relative to the \(BD\) corner, the cost difference for \(AC\) is \(u-b<0\), while the other three differences are zero.
\end{enumerate}
Reflection gives the \(BD\) corner. In each core case insert \(-b<Y<Z<b\) in the gaps specified by the roots entering from \(C\) at \(y,z\). If the gaps coincide, choose two distinct points in that gap. The three weights on \(By,yz,zC\) are \((b+Y)/2,(Z-Y)/2,(b-Z)/2\), all positive. Their sum is the realized distance \(D_{BC}=b\), so their direct subsegments are shortest. For a root and a middle point the two entry costs differ by its coordinate minus the root threshold, with the prescribed sign. The core routes and the pair \(x,w\) have already been compared. These comparisons exhaust the vertex pairs, since a competing path from outside \(M\) must last enter it through \(B\) or \(C\).

Cutting an edge of \(L\) or \(R\) leaves a leaf and a \(\Theta(2,2,4)\) block. Cutting \(M\) leaves a \(\Theta(1,3,3)\) block, with the remaining pieces of \(M\) attached at \(B\) or \(C\) as pendant paths. In each case the block is bipartite on at most seven vertices, so \crefrange{thm:known-positive}{prop:blocks} apply. Deleting \(AC\) or \(BD\) gives \(\Theta(1,3,5)\), and deleting \(AD\) gives \(\Theta(3,3,3)\). Both triples satisfy \cref{eq:theta}. Now apply \cref{lem:support}.
\end{proof}

\Needspace{8\baselineskip}
\begin{definition}[Wheels and their subdivisions]\label{def:u-family}
Start with the wheels $W_4$ and $W_5$, with hub $0$ and rim vertices numbered cyclically from $1$ (\cref{fig:finite-bases}). In $W_4$, subdivide both edges of a chosen pair once. The opposite spokes $01,03$ give $U_7^1$, the adjacent rim edges $12,23$ give $U_7^2$, and the spoke $01$ and rim edge $12$ meeting at $1$ give $U_7^3$.
In $W_5$, subdividing the spoke $01$ once gives $U_7^4$, and subdividing the rim edge $12$ once gives $U_7^5$.

Subdividing the spoke $04$ of $U_7^2$ at a new vertex $z$ gives
\[
 U_8^1=(U_7^2-04)+\{0z,z4\}.
\]
\end{definition}

\begin{figure}[H]
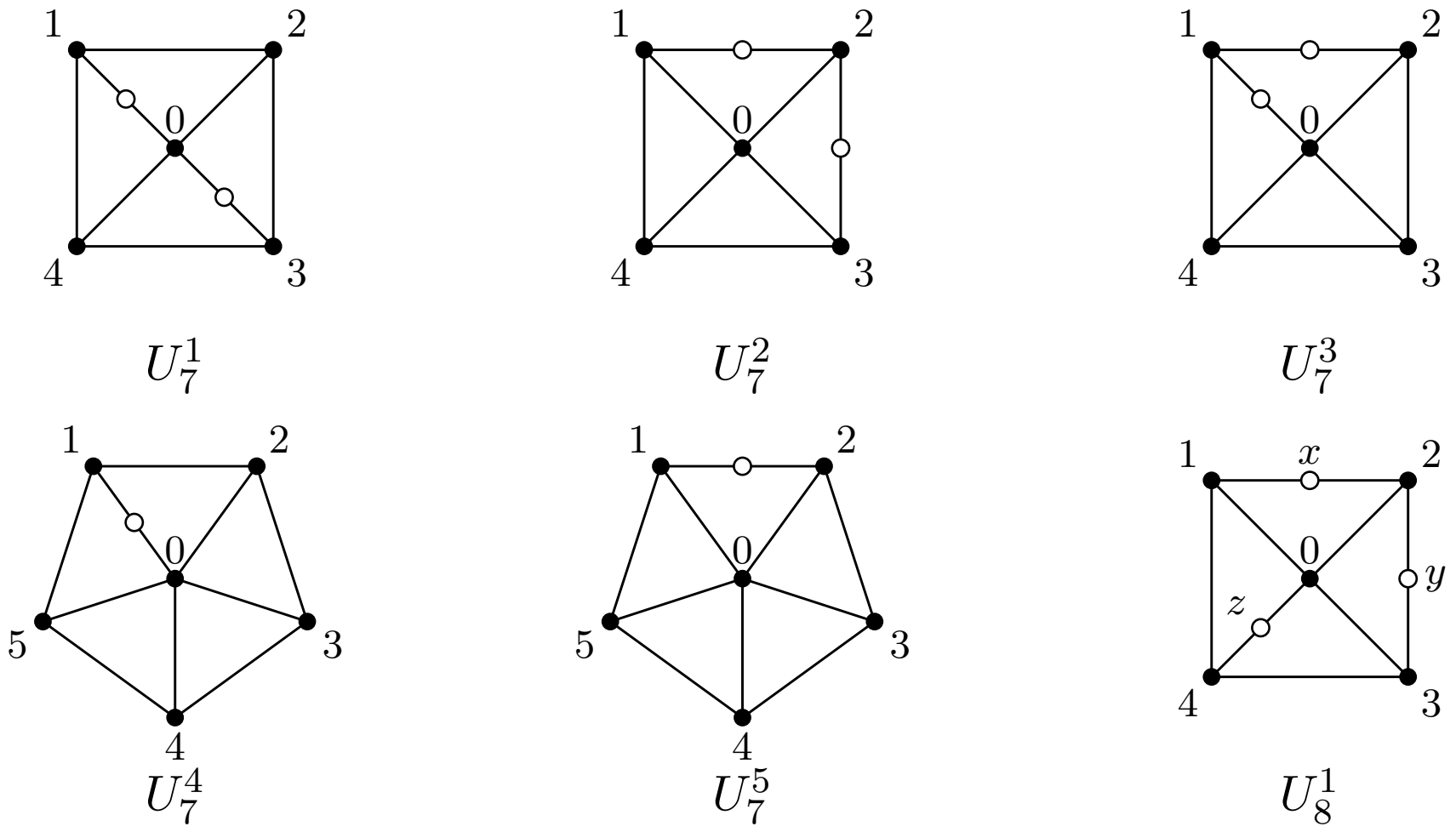

\centering
\PaperGraphUFamily
\caption{The six wheel subdivisions. Hollow vertices mark the inserted points. The base is \(W_5\) for \(U_7^4,U_7^5\) and \(W_4\) otherwise. The additional hollow point \(z\) of \(U_8^1\) lies on spoke \(04\).}\label{fig:finite-bases}
\end{figure}

\Needspace{4\baselineskip}
\begin{lemma}[Triangle-switching lemma]\label{lem:triangle-switching}
Let \(abc\) be a triangle in \(G\), and let \(\mathcal P\) be a consistent neighborly path system on \(G\). Replace \(ab\) by \(acb\) in every prescribed path that uses \(ab\), reversing the replacement when necessary. If the resulting system \(\mathcal P'\) is consistent and \(w'\) realizes it on \(G-ab\), then \(\mathcal P\) is realized by keeping \(w'\) on \(G-ab\) and setting \(w(ab)=w'(ac)+w'(cb)\).
\end{lemma}
\begin{proof}
Neighborliness and consistency make every prescribed path induced. A path using \(ab\) cannot already contain \(c\), since \(ac\) or \(bc\) would be a chord. Each replacement therefore gives a simple path. The resulting paths still form a path system and prescribe every surviving edge for its own ends.

Each original prescribed path has the same weight as its replacement. Expanding any competing \(xy\)-path in \(G\) gives an \(xy\)-walk of the same weight in \(G-ab\). Deleting closed subwalks can only reduce its weight, since the edge weights are positive. The resulting path weighs at least \(w'(P'_{xy})\), so \(P_{xy}\) is shortest in \(G\).
\end{proof}
To verify consistency after the switch \(ab\mapsto acb\), it suffices to check the new subpaths ending at the inserted vertex \(c\). For each \(x\in V(G)\setminus\{a,b,c\}\), at most one of the following identities needs to be checked for the pair \(x,c\), and only when the corresponding prescribed path has the indicated final edge.
\[
\begin{aligned}
 P'_{xc}&=P_{xa}\,ac &&\text{if \(P_{xb}\) ends with \(ab\)},\\
 P'_{xc}&=P_{xb}\,bc &&\text{if \(P_{xa}\) ends with \(ba\)}.
\end{aligned}
\]
For \(P_{ab}=ab\) itself the two checks reduce to \(P'_{ac}=ac\) and \(P'_{bc}=bc\), both guaranteed by neighborliness. Every new subpath ending at \(c\) approaches it from \(a\) or \(b\). Subpaths with both ends on the original path inherit the corresponding subpath identity after replacement. An edge used only for its own ends passes this test through any common neighbor.

\Needspace{4\baselineskip}
\begin{theorem}\label{prop:u-family}
The wheel subdivisions $U_7^1,\ldots,U_7^5,U_8^1$ and the wheel $W_6$ are metrizable.
\end{theorem}
\begin{proof}
The graph \(U_7^1\) is bipartite with part \(\{0,1,3\}\), so \cref{thm:known-positive} applies. For every seven-vertex graph below, \cref{lem:outside-vertex} covers a prescribed path of at least four edges.

We use \cref{lem:triangle-switching} for the switches below. For each switch \(ab\mapsto acb\), we check the prescribed subpaths to \(c\) and the metrizability of the deletion \(G-ab\).

\emph{The wheel subdivision \(U_7^3\).} Write \((t,u,k,h,v)=(1,2,3,4,0)\), with rim \(txukht\) and spoke \(tyv\). Deleting \(hv,kv,uv\) gives respectively \(T_7^{\mathrm S},V^3(2,2)\), or a \(K_4\) subdivision with two incident long edges. After deleting \(th\), remove \(uv,kv\) along \(vytxu,vhk\) to obtain a cycle. After \(hk\) or \(ku\), remove \(uv\) along \(vku\) or \(hv\) along \(vkh\) to obtain \(\Theta(2,2,4)\) or \(\Theta(2,3,3)\). Deleting an edge incident with a subdivision vertex leaves a leaf attached to a six-vertex graph. All reductions are covered by Theorems \ref{thm:theta}, \ref{thm:crsh} and \ref{thm:t-family} and Propositions \ref{thm:known-positive}--\ref{prop:terminal-reduction}.

\textup{(i)} A prescribed \(hkux\) leaves \(t,y,v\) outside it, so \cref{lem:outside-vertex} applies. Suppose that path is absent and no triangle switch works. If \(P_{kt}=kvyt\), failure of \(hk\mapsto hvk\) forces \(P_{hu}=hku\): all other extensions of \(hk\) require \(kht\). But then \(hv\mapsto hkv\) is consistent, since \(hvu,thv\) are excluded and \(hvy\) agrees with \(kvy\). All longer extensions of \(hv\) contain \(hvu\) or \(thv\).

\textup{(ii)} We may thus exclude \(kvyt\). The only extended use of \(kv\) is now \(kvy\). Failure of both \(kv\mapsto khv\) and \(kv\mapsto kuv\) forces \(P_{ky}=kvy,\ P_{hy}=hty,\ P_{uy}=uxty\).

If \(P_{hu}\ne hvu\), the same extension list for \(hv\) requires \(P_{tv}=thv\). Now \(uv\) can only extend to \(vux\), because \(tu,uy\) go through \(x\) and \(t\), respectively. Failure of \(uv\mapsto ukv\) forces \(P_{vx}=vux,\ P_{kx}=khtx\). This fixes \(P_{kt}=kht\), so \(hv\mapsto hkv\) is consistent, with only \(thv\) to modify.

\textup{(iii)} Hence \(P_{hu}=hvu\). The switch \(hk\mapsto hvk\) fails only if \(P_{kt}=kht\). The switch \(ku\mapsto kvu\) then fails only if \(P_{kx}=kux,\ P_{vx}\ne vux\). The alternative \(vhtx\) would fix \(P_{tv}=thv\) and allow \(hk\mapsto hvk\), whose only extension is \(kht\). Thus \(P_{vx}=vytx\), also fixing \(P_{tv}=tyv\), \(P_{hx}=htx\) and \(P_{xy}=xty\). Set \(w(hk)=w(uv)=2\) and all other weights one. The prescribed paths for \(hu,kt,uy,vx\) weigh three and every two-edge alternative for these pairs uses \(hk\) or \(uv\). The other prescribed paths weigh at most two.

\emph{The subdivided spoke of \(U_7^4\).} The subdivided spoke is \(061\), with rim \(123451\). A prescribed \(2345\) leaves \(0,1,6\) outside it, so \cref{lem:outside-vertex} applies. Otherwise assume all triangle switches fail. Every extension of \(34\) contains \(234\) or \(345\). By reflection \(P_{24}=234\), since without either extension \(34\mapsto304\) would be consistent.

\textup{(i)} With \(204\) excluded, \(02\mapsto032\) fails only with \(021\) and \(P_{13}\ne123\), or with \(205\) and \(P_{35}\ne305\). The extension \(206\) forces its required \(306\). If \(205\) is absent, failure of \(05\mapsto045\) now forces \(305\). Indeed \(051\) conflicts with \(021\), and \(506\) forces its required \(406\). But \(021,305\) leave \(123\) as the only \(13\)-path, a contradiction. Thus \(205\) is present. If \(305\) is also present, the same obstruction at \(02\) gives the same contradiction. Hence \(P_{35}=345\), as \(3215\) contains \(215\).

\textup{(ii)} Now failure of \(03\mapsto043\) requires \(306\): its only extensions left are \(306,1603\). The extensions of \(04\) are \(406,1604\). The former agrees with \(306\), so blocking \(04\mapsto034\) requires \(1604\) and excludes \(1603\). This fixes \(406\) and allows \(03\mapsto043\), a contradiction.

Deleting a half-spoke leaves a leaf and six vertices. For the representative rim deletions \(12\), \(23\), and \(34\), the subsequent sequences of spoke deletions are \((05,04,03)\), \((04,05)\), and \((02,05)\), respectively. These compliant deletions leave a cycle, \(\Theta(2,2,4)\), or \(\Theta(2,3,3)\), respectively. The spoke deletions give \(U_7^3\) or a nonincident spoke--rim subdivision \(V^1\), according as the spoke is adjacent to the subdivided one or not. These graphs are metrizable by the preceding case for \(U_7^3\), \cref{thm:theta,thm:crsh}, and \cref{thm:known-positive,prop:blocks,prop:terminal-reduction}. Apply \cref{lem:support} for proper supports.

\emph{The whole graph \(U_8^1\).}
Write \(o,p,q,r,w\) for \(0,1,2,3,4\), and \(x,y,z\) for the midpoints of \(12,23,04\). This graph is bipartite, so unit weights suffice for prescribed paths of at most three edges. A prescribed path of at least five edges again has at most two vertices outside it. A four-edge induced path through \(o\) has \(o\) in the middle, since \(o\) sees the whole opposite part. Off \(o\) there is just the cycle \(p x q y r w p\) and the leaf \(z\) at \(w\). The five paths through \(o\), the six four-edge arcs and the two paths from the leaf give, up to reflection \((p\,r)(x\,y)\) and reversal,
\[
\begin{array}{c|cccccccc}
 &A&B&C&D&G&E&F&H\\ \hline
 P&xpory&xpwry&xqorw&xqozw&pxqyr&xqyrw&pwryq&qxpwz .
\end{array}
\]
A prime denotes the reflection.

If \(G=pxqyr\) is prescribed, its outside triple \(o,w,z\) satisfies the hypothesis of \cref{lem:outside-vertex}. The three entries from \(w\) to the line are through \(p,o,r\), as in \cref{fig:three-entries}. We can therefore exclude \(G\).

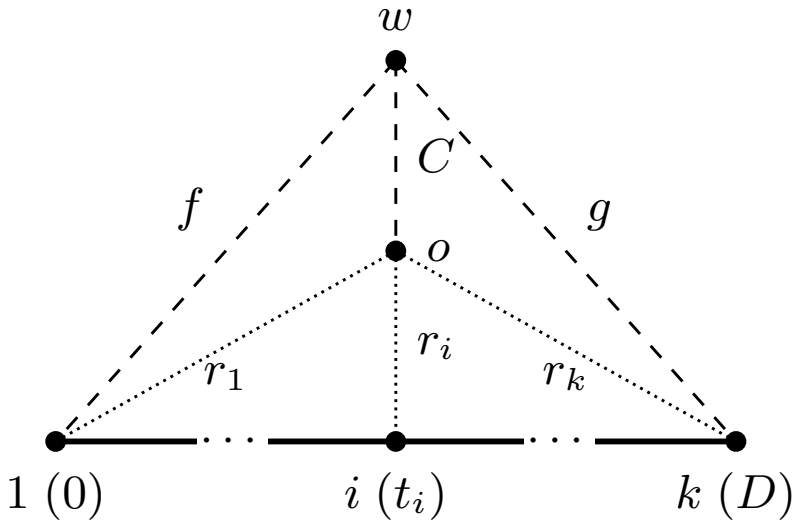
\begin{figure}[!htbp]
\centering
\begin{minipage}[c]{.52\linewidth}\centering\PaperGraphThreeEntries\end{minipage}
\hfill
\begin{minipage}[c]{.43\linewidth}\centering
\(\begin{aligned}\text{Left}&:\quad f+t_i,\\\text{Hub}&:\quad C+r_i,\\\text{Right}&:\quad g+D-t_i.\end{aligned}\)
\end{minipage}
\caption{Entries from \(w\) to vertex \(i\) on the prescribed path of weight \(D\). Its left segment has weight \(t_i\). The dashed links represent the costs \(f=d(w,p)\), \(C=d(w,o)\) and \(g=d(w,r)\). The dotted links give \(r_i=d(o,i)\).}
\label{fig:three-entries}
\end{figure}

If \(D=xqozw\) is prescribed, \(p\) can occur only as an endpoint, since each pair of its neighbors \(x,o,w\) already has its prescribed subpath on \(D\). A path through \(p\) would prescribe a different two-edge path for one of these pairs. The same observation for \(D'\) applies to \(r\).

If \(D'\) is absent, use unit weights on \(U_8^1-p\). This graph is the six-cycle \(qyrwzoq\) with chord \(or\) and a leaf \(x\) at \(q\). Its only induced four-edge paths off the leaf are \(yqozw\) and \(qyrwz\), obtained by omitting one endpoint of the chord. The first is excluded by assumption, and the second disagrees with the \(qz\)-subpath of \(D\). Thus all prescribed paths in \(U_8^1-p\) are shortest by parity and the leaf property. If \(D'\) is present, instead use unit weights on the tree \(U_8^1-\{p,r\}\), then restore \(r\) along with \(p\).

Give each edge at a restored vertex weight two. The pairwise distances of its three neighbors are \(2,2,4\) in both cases, so a passage through that vertex cannot shorten any old distance. From \(p\) to \(q\) both \(x,o\) attain the minimum. From \(p\) to \(y\) the entries through \(x,o\) are shortest, as is that through \(w\) when \(r\) was not removed. If \(r\) was removed it cannot be internal to the prescribed \(py\)-path. The entries to \(z\) through \(o,w\) tie. The only \(pr\)-paths besides the excluded \(G\) use the common neighbors \(o,w\), and their weights agree. Reflection treats the prescribed paths from a restored \(r\). These comparisons realize every system containing \(D\).

\emph{Distances through the hub.} In \(U_8^1-o\) the rim is a cycle with a leaf \(z\) at \(w\). For distinct vertices off \(o\), let \(d_0\) be their distance there: take the shorter rim arc, adding \(wz\) when a route starts or ends at the leaf. Set \(d_0(s,s)=0\). In the full graph the distances are
\[
 b(s)=\min_{v\sim o}\{w(ov)+d_0(v,s)\},\qquad
 d(o,s)=b(s),\qquad d(s,t)=\min\{d_0(s,t),b(s)+b(t)\}.
\]
Here \(b(s)\) is the least cost of leaving the hub by one spoke and then reaching \(s\) without returning to it. The last minimum compares paths avoiding \(o\) with walks through \(o\). If a shortest \(s\)-\(t\) path passes through \(o\), its weight is \(b(s)+b(t)\).

The cases \(G,D,D'\) are settled. Suppose that the system prescribes one of \(A=xpory,\ B=xpwry,\ C=xqorw\), up to reflection. In \(A\), the \(ox,oy,pr\) subpaths exclude every other four-edge type except \(H,H'\), and these prescribe different \(qz\)-paths. Thus \(A\) gives two rows up to reflection. In \(B\), the \(pr,xr,yp\) subpaths allow only \(F,F',H,H'\). Up to reflection there is no additional type, \(F\) occurs without \(H'\), or \(H'\) occurs. In the last case distinguish the two \(pz\)-routes, giving four rows for \(B\). Finally, every other four-edge choice conflicts with \(C\) on \(xw,ox,qw,qr\), or \(xr\). This gives one row for \(C\). The first two columns select the weighting, and the remaining columns give every edge weight.
\[
\begin{array}{@{}c@{\quad}l|rrrr|rrr|rr|rr@{}}
\text{Four-edge type}&\text{Further paths}&op&oq&or&oz&wp&wr&wz&xp&xq&yq&yr\\\hline
 A&\text{--}&1&1&1&1&1&1&1&1/2&3/2&3/2&1/2\\
 A&H&2&3&1&2&1&2&1&1/2&2&7/2&1/2\\
 B&\text{--}&2&1&2&1&1&1&2&1&2&2&1\\
 B&F&3&2&3&1&1&1&3&2&3&2&1\\
 B&H',\ P_{pz}=pwz&3&2&3&3&1&1&1&2&3&2&1\\
 B&H',\ P_{pz}=poz&2&3&3&2&2&1&2&1&4&1&1\\
 C&\text{--}&2&1&1&1&2&1&1&2&1&1&1
\end{array}
\]
For each row, compare the weight of an induced rim arc or an induced path through \(o\) with the two terms in the distance formula. For instance, row \(C\) gives weight two to \(op,wp,xp\) and one elsewhere. Then \(b(x)=\min\{2+2,1+1\}=2,\ b(w)=2\). Both rim arcs from \(w\) to \(x\) weigh four, as does a route through \(o\). Thus the prescribed \(xqorw\) is shortest. The same comparisons give distances \(2,3,3\) for \(ow,wq,xr\). All four short \(yp\)-routes tie at four, and all three short \(yz\)-routes at three.

Across the seven rows the only nonshortest candidate compatible with the selected subpaths and exclusions is \(oqx\) in the \(B,H',poz\) row. It costs \(3+4=7\), whereas \(opx\) costs \(2+1=3\). If \(oqx\) were prescribed, none of the three possible \(xz\)-paths \(xpoz,xpwz,xqoz\) could be prescribed: they conflict with \(oqx,poz,H'\), respectively. Since the system must prescribe an \(xz\)-path, this last candidate is impossible.

For the remaining systems, the four-edge paths all belong to \(\{E,F,H'\}\) or all belong to its reflection. Each path in the first group contains \(qyrw\), and each reflected path contains \(qxpw\). Reflect to use the first group. It fixes \(P_{qw}=qyrw\), \(P_{qr}=qyr\), and \(P_{wy}=wry\). The type \(E\) forces \(P_{rx}=ryqx\), \(F\) forces \(P_{pr}=pwr,\ P_{py}=pwry\), and \(H'\) forces \(P_{rz}=rwz,\ P_{yz}=yrwz\). The \(xz\)-paths can only be \(xpoz,xpwz,xqoz\). Thus \(E\) with \(opx\) forces \(xpoz\), and \(H'\) with \(oqx\) forces \(xpwz\). The latter also rules out \(E\). If \(H'\) occurs alone and \(ox\) uses \(q\), the \(rx\)-path is \(ryqx\) or \(rwpx\). In the second case \(pr\) uses \(w\), so \(P_{py}\) is \(poqy,pwry\), or \(pxqy\).

\Needspace{6\baselineskip}
In the next table the first column gives the \emph{entire} set of prescribed four-edge types: \(EF\), for instance, includes \(E,F\) and excludes \(H'\). The second column records additional prescribed paths. The next two columns list the edges of weight two and three, respectively, in the letter key shown. All other edges have weight one. The last column lists the remaining minimal nonshortest candidates. A dash indicates an empty entry.
{\small\[
\begin{array}{@{}c@{\quad}l@{\quad}l@{\quad}l@{\quad}l@{}}
\multicolumn{5}{c}{(a,b,c,d,e,f,g,h,i,j,k)=(op,oq,or,oz,wp,wr,wz,px,qx,qy,ry)}\\[2pt]
\text{All types}&\text{Further paths}&w=2&w=3&\text{Minimal nonshortest subpaths}\\\hline
E&opx&bcegh&\text{--}&pwz\\
E&oqx&abcdefg&h&opx\\
F&\text{--}&abcghi&\text{--}&\text{--}\\
EF&opx&aei&bcgh&pwz\\
EF&oqx&abcg&h&opx\\
EH'&\text{--}&bcdeh&\text{--}&\text{--}\\
H'&oqx,ryqx&bcdeh&\text{--}&ropx,rwpx\\
FH'&opx&adegh&bci&oqx\\
FH'&oqx&abcdhi&\text{--}&poz\\
H'&oqx,rwpx,pwry&abcdhi&\text{--}&poqy,por,poz,pxqy\\
EFH'&\text{--}&adegi&bch&\text{--}\\
H'&opx&bcdei&\text{--}&oqx\\
H'&oqx,rwpx,poqy&aei&cd&ory,por,poz\\
H'&oqx,rwpx,pxqy&abcd&\text{--}&poq,por,poz\\
\end{array}\]}
Minimality here is with respect to proper subpaths. To obtain the last column, discard absent four-edge types and words incompatible with a four-edge prescription in the row. Among the remaining nonshortest words, discard those containing a nonshortest proper subpath. For a path avoiding \(o\), compare the two rim arcs with \(b(s)+b(t)\), adding the leaf edge when needed. For an induced path through \(o\), each side has at most two edges: beyond its first neighbor of \(o\), two consecutive vertices would both have to belong to the independent set \(\{x,y,w\}\). In these rows each spoke weighs at most three and every alternative has at least three edges. Thus \(b(x),b(y),b(w)\) are the entry minima over \(\{p,q\},\{q,r\},\{p,r,z\}\), respectively. Compare each side with its \(b\)-value, and their sum with \(d_0\). For example, in the first row the rim weighs eight, \(b(w)=3\), and \(pwz\) weighs four against two for \(poz\). The other minimal candidates \(pwryq,qyrwz\) are absent four-edge types, and \(ropx,rwpx\) disagree with the \(rx\)-subpath of \(E\).

Each remaining candidate contradicts a prescription in its own row. The words \(opx,oqx\) disagree with the other \(ox\)-choice, and \(ropx,rwpx\) disagree with \(ryqx\). Competing \(py\)-words disagree with the specified \(py\)-path. Likewise \(por,poq,ory\) conflict with the forced \(pwr,pxq,oqy\), respectively. Finally, \(pwz\) conflicts with \(xpoz\), and \(poz\) with \(xpwz\). Any nonshortest prescribed path would contain a minimal nonshortest subpath, which consistency would also prescribe. These conflicts exclude all of them.

\emph{Proper supports of \(U_8^1\).} Choose a missing edge. Deleting \(or\) gives \(T_8^{\mathrm P}\) with \((A,B,C,D)=(p,q,w,o)\), and deleting \(op\) gives its reflection. Apply \cref{thm:t-family}. Deleting \(oq\) gives a \(K_4\) subdivision with opposite chains of lengths four and two, covered by \cref{thm:crsh}. Deleting an edge at \(x,y\), or \(z\) leaves a leaf and a seven-vertex bipartite graph, so \crefrange{thm:known-positive}{prop:blocks} apply. After deleting \(wp\), remove \(oq\) along \(opxq\), then \(or\) along \(opxqyr\). The result is an eight-cycle. Both deletions are compliant by \cref{prop:terminal-reduction}, and reflection covers \(wr\). Thus each single-edge deletion gives a metrizable graph. Lemma \ref{lem:support} covers every proper support.

Suppressing \(z\) in \(U_8^1\) replaces \(0z4\) by the spoke \(04\) and recovers \(U_7^2\) (\cref{def:u-family}). This topological minor is metrizable by \cref{thm:known-positive}.

\emph{The subdivided rim edge of \(U_7^5\).} The rim is \(1623451\). A three-edge path with a two-edge alternative either joins opposite rim vertices with spokes, or goes through \(0\) from \(6\) to a vertex two rim edges away. Up to reflection the possibilities are \(1543,1623,3016\).
If \(1543\) is chosen, \(03\mapsto043\) is consistent since the only extensions of \(03\) require \(103\) or \(305\). Next, with \(1623\) chosen and \(1543\) and its image excluded, use the following switches. With \(P_{14}=154\), use \(01\mapsto051\), since its only possible extension \(016\) forces \(516\). With \(P_{14}=104\) and \(P_{35}=345\), use \(03\mapsto043\) as before. With \(P_{14}=104,\ P_{35}=305\), use \(45\mapsto405\), since an extension of \(45\) would require one of the excluded \(154,345,2345\).

If only the last type occurs, assume \(P_{36}=3016\). This fixes \(103,016\), and \(205\) is the only \(25\)-path left. With \(154\) chosen, use \(04\mapsto054\), since its only extended use \(204\) agrees with \(205\). With \(104,345\) chosen, use \(03\mapsto043\) since its uses \(103,3016\) agree with \(104,4016\), the latter forced for \(46\). With \(104,305\) chosen and \(P_{24}=234\), use \(02\mapsto032\), as \(102,205\) agree with \(103,305\). For \(P_{24}=204\) use \(34\mapsto304\), since its extensions \(234,345,1543,4326\) are all excluded. If no detour occurs use unit weights.

For \(U_7^5\), deleting a rim edge leaves an outerplanar graph or a leaf attached to a six-vertex graph. View \(U_7^5\) as \(W_6\) with one spoke missing. Deleting a second spoke at distance one, two or three along the rim gives \(V^2(3,1),U_7^2,V^2(2,2)\), respectively. These graphs are metrizable by the preceding case for \(U_7^2\), \cref{thm:crsh}, and \crefrange{thm:known-positive}{prop:blocks}. Now apply \cref{lem:support}.

\emph{The wheel \(W_6\).} A nonshortest prescribed path under unit weights must contain a three-edge rim segment. \Cref{lem:outside-vertex} covers paths of at least four edges on these seven vertices, so write the prescribed segment as \(1234\) on the rim \(1234561\), with hub \(0\). Any extended use of \(01\) must be \(105\) or contain it, since \(103,104\) conflict with the segment. Similarly, \(406\) is required for an extended use of \(04\). If \(01\) or \(04\) is used only for its own ends, use \(01\mapsto021\) or \(04\mapsto034\), respectively. If both \(105,406\) are prescribed, the rim edge \(56\) has no extended use: its extensions \(165,456\) disagree with them. Use \(56\mapsto506\). Deleting a spoke leaves \(U_7^5\), and deleting a rim edge leaves an outerplanar graph. By \cref{lem:support}, \(W_6\) is metrizable.
\end{proof}

\Needspace{4\baselineskip}
\begin{definition}[The augmented $\HH$ family $A_7^1,\ldots,A_7^4$]\label{def:a-family}
Label the vertices of $\HH$ by $0,1,2,3,4$, with $34$ the missing edge. To obtain $A_7^1,A_7^2,A_7^3$, subdivide two edges of this graph once each (\cref{fig:a-family}).
For $A_7^1$, take the high--low edges $03,04$ meeting at the high vertex $0$. For $A_7^2$, take the high--low edges $03,13$ meeting at the low vertex $3$. For $A_7^3$, take the disjoint edges $01$ and $23$.
Adding the missing edge gives $A_7^4=A_7^3+34$, a subdivision of $K_5$.
\end{definition}

\begin{figure}[H]
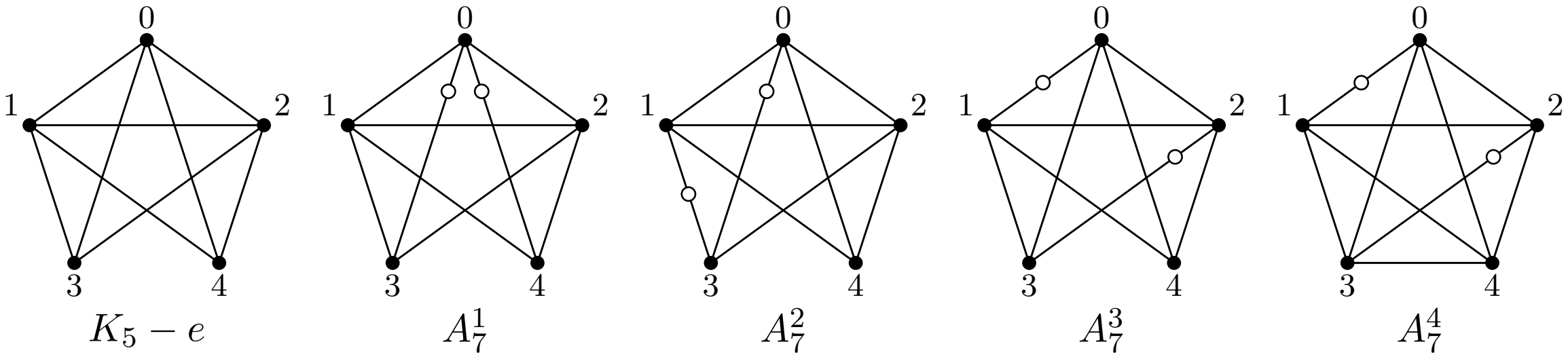

\centering
\PaperGraphAFamily
\caption{The high vertices $0,1,2$ of $\HH$ lie above its low vertices $3,4$. Hollow vertices mark subdivisions. The bottom edge $34$ appears only in $A_7^4$.}
\label{fig:a-family}
\end{figure}

\Needspace{3\baselineskip}
\begin{theorem}\label{prop:a-family}
The four graphs $A_7^1,A_7^2,A_7^3,A_7^4$ are metrizable.
\end{theorem}
\begin{proof}
\emph{The common high endpoint.} In \(A_7^1\), write the high vertices \(h,k,t\) and subdivide \(tu,tv\) at \(x,y\), respectively. In the absence of a four-edge prescribed path, unit weights work. The pairs \(tu,tv,uv\) use two-edge routes, \(xy\) uses \(xty\), and \(x\) reaches \(h,k\) in two edges through either \(t\) or \(u\). The distance from \(x\) to \(v\) is three, and the other pairs follow by symmetry. 

For the unused-edge cases, deleting \(hk\) leaves the bipartite \(U_7^1\), and deleting \(ht\) or \(kt\) gives \(U_7^2\). After deleting \(hu\), or a symmetric edge, delete \(kt\) along \(kuxt\); the remainder is a \(K_4\) subdivision with two long edges. The deletions are therefore covered by \cref{thm:crsh,prop:u-family}.

\begin{figure}[!htbp]
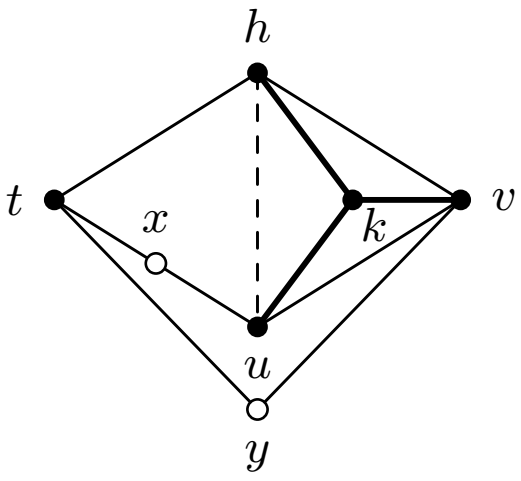

\centering
\PaperGraphExtension
\caption{The base vertices $(t,u,v,h,k)$ of $A_7^2$ correspond to $(3,1,0,2,4)$ in \cref{def:a-family}. The hollow vertices subdivide $ut$ and $vt$. Omitting the dashed edge $hu$ gives $U_7^3$.}
\label{fig:conditional-extension}
\end{figure}

\emph{The common low endpoint.} For \(A_7^2\) use the labeling in \cref{fig:conditional-extension} and chains \(txu,tyv\). After deleting \(ht\) or \(hk\), remove \(uv\) along \(uxtyv\) or \(ukv\), respectively, giving a one-long-edge \(K_4\) or \(T_7^{\mathrm T}\). Deleting \(uv\) gives \(U_7^2\). After \(ku\) or \(kv\), remove \(hv\) or \(hu\) along the two-edge path through \(k\), giving \(V^3(2,2)\). Deleting \(hu\) or \(hv\) gives \(U_7^3\). Hence these graphs are metrizable by Theorems~\ref{thm:crsh}, \ref{thm:t-family}, and~\ref{prop:u-family}, together with \cref{prop:terminal-reduction}.

In the whole graph \(A_7^2\), the vertices \(h,k,u,v\) form a clique. If \(P_{kt}\ne kht\), only \(P_{hk}\) uses \(hk\). Hence \(hk\mapsto hvk\) is consistent, and \cref{lem:triangle-switching} reduces the problem to the deletion of \(hk\) treated above.

Suppose \(P_{kt}=kht\). Blocking both \(ku\mapsto khu\) and \(kv\mapsto khv\) requires \(P_{kx}=kux,\ P_{hx}=htx,\ P_{ky}=kvy,\ P_{hy}=hty\): a path using \(ku\) beyond its endpoints must contain \(kux\), and extending this to \(kuxt\) would change \(P_{kt}\). The argument for \(kv\) is symmetric. Now \(hv\mapsto hkv\) is consistent unless \(P_{vx}=vhtx\). The extension \(thv\) has the required \(P_{kt}=kht\), and \(hvy\) is excluded. Symmetrically, \(hu\mapsto hku\) is consistent unless \(P_{uy}=uhty\). If both exceptions occur, \(uv\mapsto ukv\) is consistent since either extension \(vux,uvy\) is excluded. In each case the corresponding deletion supplies the realization required by \cref{lem:triangle-switching}.

\emph{The two disjoint edges.} Write \(A_7^3=K_5-ae\) with subdivisions \(axb,cyd\). The vertices \(c,d\) have the same open neighborhood \(\{a,b,e,y\}\). An induced path containing these false twins \(c,d\) has them as ends with a common neighbor. Without them only \(axbe\) and isolated \(y\) remain. Thus the only detours of at most three edges are \(axbe\) and \(xate\), \(t=c,d\), with conflicting \(xe\)-subpaths. For \(axbe\) assign weight one to its edges and two to the others, giving costs \(2,3,2\) for the prescribed \(ab,ae,xe\) paths, against \(4,4,5\). For \(xate\) give \(be\) weight two and all others one, so both \(xe\)-choices weigh three. Twin alternatives tie and no chord costs more than the segment it shortcuts. Without a detour use unit weights.

Deleting \(be\) leaves a bipartite graph. Up to exchanging \(c,d\), after \(ce\) remove \(bd\) along \(bed\) to get \(V^3(2,2)\), after \(ac\) remove \(bd\) along \(bxad\) to get adjacent \(K_4\)-chains of lengths three and two, and after \(bc\) one has \(V^1(2,2)\). In \(A_7^4=A_7^3+ae\), deleting a cross edge between \(\{a,b\},\{c,d\}\) gives \(V^0(2,2)\), and deleting an edge at \(e\) gives \(A_7^3\). In its five-vertex core only \(ab,cd\) are missing, so four core vertices cannot induce a three-edge path. A path containing \(x\) internally contains \(axb\), and each remaining core vertex sees both \(a,b\). If \(x\) is an endpoint, say the path starts \(xa\), then \(b\) cannot occur later and every other core vertex sees \(a\). Thus a three-edge induced path containing \(x\) must end at \(y\), and the argument is symmetric for \(y\). The endpoints \(x,y\) have no common neighbor. A longer induced path would have two consecutive three-edge subpaths both joining \(x,y\). Unit weights and Lemma \ref{lem:support} finish the proof.
\end{proof}

\subsection{Double squares and extensions of \texorpdfstring{$K_{2,4}$}{K2,4}}\label{sec:hosts}
\begin{definition}[The double square and its ear variants]\label{def:hosts}
Take two vertex-disjoint squares $a_s-u_s-b_s-v_s-a_s$, $s=1,2$. In each square, call $M_s=\{u_s,v_s\}$ the \emph{middle pair} and $N_s=\{a_s,b_s\}$ the \emph{attachment pair}. Adding the two edges $a_1a_2$ and $b_1b_2$ between the squares gives the \emph{double square} $D_8^0$ (\cref{fig:hosts}).
On side $s$, an \emph{ear} is the path $u_s-z_s-v_s$ through a new vertex $z_s$. Adding an ear on one side gives a \emph{one-ear double square}, and adding an ear on each side gives the \emph{two-ear double square} $D_{10}^0$. The other five two-ear double squares are defined by
\begin{equation}\label{eq:hosts}
\begin{aligned}
 D_{10}^1&=D_{10}^0+a_1b_1, & D_{10}^2&=D_{10}^1+a_2b_2,\\
 D_{10}^{i+}&=D_{10}^i+a_1b_2\quad(0\le i\le2).
\end{aligned}
\end{equation}
We call the eight-vertex double squares and their ear variants the \emph{double-square family}.
\end{definition}

\begingroup
\setlength{\intextsep}{5pt plus 1pt minus 1pt}
\begin{figure}[H]
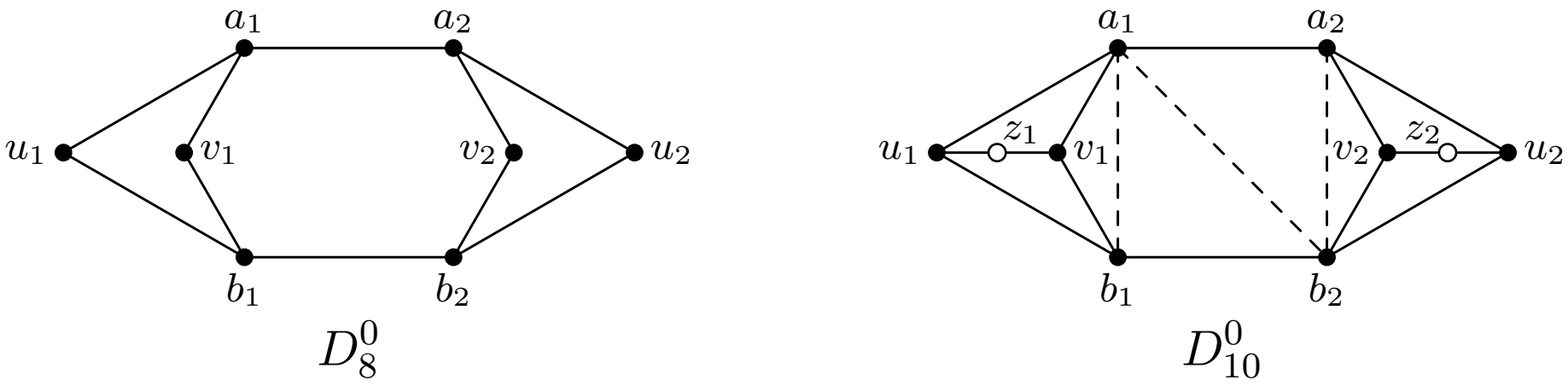

\centering
\setlength{\abovecaptionskip}{3pt}
\PaperDoubleSquarePair
  {\PaperGraphHzero}{D_8^0}
  {\PaperGraphJ}{D_{10}^0}
\caption{The double square and its two-ear variant. In the right panel, the solid edges form $D_{10}^0$; the hollow vertices are $z_1,z_2$, and the dashed edges $a_1b_1,a_2b_2,a_1b_2$ are optional.}
\label{fig:hosts}
\end{figure}
\endgroup

We first construct weights for neighborly systems on the six two-ear double squares. To treat their proper supports we will extend systems from induced subgraphs and reduce the remaining subgraphs by edge deletions.

\begin{lemma}\label{lem:neighborly-hosts}
Every neighborly system on any of the six ten-vertex two-ear double squares in \cref{def:hosts} is realizable.
\end{lemma}
\begin{proof}
Let \(A=a_1\), \(B=b_1\), \(C=a_2\), and \(D=b_2\), with ear vertices \(X=z_1\) and \(Y=z_2\). The left side is \(K_{\{U,V\},\{A,B,X\}}\) and the right side is \(K_{\{S,T\},\{C,D,Y\}}\). The extra side edges are \(AB,CD\), and the cross edges are \(AC,BD\) and possibly \(AD\). All prescribed paths are induced. The exits on the left are \(A,B\). Let \(M=d(A,B)\) be their target distance and \(h_i=d(i,A)-d(i,B)\) the difference of the two exit costs from \(i\). Choose \(h_U=-h_V\) with \(|h_U|<M\). Give \(iA,iB\) weights \((M+h_i,M-h_i)/2\) for \(i=U,V\), and \(AB\) weight \(M\) when present. All square two-edge routes between opposite vertices weigh \(M\).

Give \(XU,XV\) total weight \(M\). If both exit paths use \(U\), take \(w(XU)-w(XV)=-|h_U|\) and \(h_X=h_U\). Exchange \(U,V\) for a common entry at \(V\). If the \(A,B\) paths use \(U,V\), respectively, take the difference to be \(h_X\in[h_U,h_V]\). Comparing at each exit gives the prescribed minima and the stated \(h_X\). The new \(UV\)-route still weighs \(M\). Define \(N,k_j\) similarly on the right, with \(h_A=-M,h_B=M,k_C=-N,k_D=N\).

\textbf{Two cross edges.} Give the upper and lower edges \(AC,BD\) weights \((L-t,L+t)/2\), with \(L>|t|,\ |M-N|\le L,\ |t|\le M+N\). This protects the side and cross distances. Each path between the two sides uses exactly one cross edge, with upper-minus-lower cost \(h_i+k_j-t\). A same-side detour uses the opposite side's prescribed exit path, so only one side can detour. Encode entries to \(C,D\) by \(p_i=-1,0,1\) for upper--upper, upper--lower, lower--lower. Equal entries force the entire row by consistency at the far exit. A common entry at \(U\) forces \(p_X=p_U\), while mixed entries through \(U,V\) force \(p_U\le p_X\le p_V\), as each entry fixes the subpath from its first middle vertex. The right-hand rule is symmetric. A negative difference favors \(AC\), a positive one favors \(BD\), and zero permits either entry.

Suppose \(P_{AD}\) is upper and \(P_{BC}\) lower. Then \(A,B\) retain these entries to every right interior point. Set \(M=3,N=1,k_j=0,\ t=-(p_U+p_V)/2,\ h_i=p_i+t\) for interior \(i,j\). The differences to \(C,D,j\) are \(p_i-1,p_i+1,p_i\), with the required signs. If \(P_{AB}\) detours, take \(L=2\). The detour then weighs \(L+N=M\), as does the internal route. Otherwise take \(L=4\). Interchanging sides covers a \(CD\)-detour and the opposite mixed pattern.

It remains that \(P_{AD},P_{BC}\) both use the upper entry, up to swapping upper and lower. Neither side detours. Call a left point long if it uses the upper entry even to \(D\), and a right point long if \(B\) reaches it through the upper entry. A long point forces its entire interior row or column to be upper. Let \(r,s\) count long points in \(\{U,V\},\{S,T\}\). Set \(L=4\); ordered pairs below give the long and ordinary values, and a single zero applies to both.
\[
\begin{array}{c|c|c|c}
(r,s)&(M,N,t)&h&k\\\hline
(0,0)&(1,1,0)&0&0\\
(1,0)&(2,1,1)&(-1,1)&0\\
(0,1)&(1,2,1)&0&(-1,1)\\
(1,1)&(1,1,1)&(-1/2,1/2)&(-1/2,1/2)\\
r=2\text{ or }s=2&(1,1,1)&0&0
\end{array}
\]
The differences to the far exits are \(h+N-t\) and \(M+k-t\); the near exits always allow the upper entry. In the first four rows \(h+k-t=0\) for two ordinary points and is nonpositive if either is long. In the last row every interior pair has a long endpoint, including pairs with an ear vertex, and the difference is \(-1\).

\emph{Three cross edges.} Initially give the side bipartite edges and cross edges weight one and \(AB,CD\) weight two when present. An induced three-crossing path must be \(C-A-D-B\): extending it at either end introduces a chord. A same-side detour can only be \(A-D-B\) or \(C-A-D\). A single-crossing path between interior points reaches its first exit directly from a middle point or in two steps from an ear vertex, since each middle point sees both exits. These paths attain the initial distances. The three possible \(BC\)-routes, through \(BA,AC\), through \(BD,DC\), or through \(D,A\), all have weight three. 

The remaining possible excess starts on a route from \(B\) to \(S,T\) or from \(C\) to \(U,V\); paths to an ear vertex inherit their last edge from one of these. By symmetry suppose \(P_{BS}=P_{BA}+AC+CS\). This fixes \(P_{BC},P_{AS}\) and rules out the reverse excess from \(C\), which would approach \(B\) through \(D\).

Keep the left weights. In row I the route to \(T\) also uses \(AC\). In rows II and III it is \(BDT\), and the last edge into \(Y\) from \(B\) is \(SY\) or \(TY\), respectively. The two right-hand columns give distances in the order \(C,D,S,T,Y\).
\[
\begin{array}{c|c|c|c|c|c|c}
 & CS,CT,DS,DT&SY,TY&CD&AC,AD,BD&d(A,\cdot)&d(B,\cdot)\\\hline
 \mathrm I&2,2,2,2&2,2&4&1,3,3&1,3,3,3,5&3,3,5,5,7\\
 \mathrm {II}&1,2,2,1&1,2&3&1,2,2&1,2,2,3,3&3,2,4,3,5\\
 \mathrm {III}&1,2,2,1&2,1&3&1,2,2&1,2,2,3,4&3,2,4,3,4
\end{array}
\]
Indeed the four exits have \(d(A,B)=2,\ d(B,C)=3,\ d(C,D)=w(CA)+w(AD)\). Taking the minimum at \(A,B\) gives the displayed entries; an interior left point adds one to their minimum, or two for \(X\). The shortest internal routes to the right ear vertex tie except that \(CY\) must use \(S\) in II and \(DY\) must use \(T\) in III, as forced by \(P_{BY}\). From a left interior point the paths to \(C,S\) use \(A\), by the fixed \(BC,AS,BS\) subpaths. Both exits tie to \(D\); to \(T\) the entry is forced through \(AC\) in I and all three entries tie in II and III. For \(Y\) the last step suffices in I. In II the fixed \(BY\)-path forces entry through \(A,C,S\). In III the possible tails from \(A,B\) to \(Y\) are \(ACSY,ACTY,ADTY,BDTY\), all of weight four. Thus each prescribed route attains the indicated distance.
\end{proof}

\begin{lemma}[Neighborly induced extension {\cite{cizma2022geodesic}}]\label{lem:induced-extension}
Let $H$ be a connected induced subgraph of a connected graph $G$.
Every consistent neighborly path system on $H$ extends to
a consistent neighborly path system on $G$, preserving all
prescribed paths with endpoints in $H$.
Consequently, neighborly metrizability of $G$ implies neighborly
metrizability of $H$.
\end{lemma}

\begin{theorem}[Metrizability of the two-ear double squares]\label{thm:hosts}
The six ten-vertex two-ear double squares in \cref{def:hosts} are metrizable.
\end{theorem}

\begin{proof}
All six two-ear double squares are subgraphs of \(D_{10}^{2+}\). By \cref{cor:support-blocks,thm:known-positive}, it suffices to realize each neighborly system on a \(2\)-connected subgraph \(H\) of \(D_{10}^{2+}\) with at least seven vertices.

\emph{The entire double square survives.} If \(D_8^0\subseteq H\), a surviving ear vertex must retain both its incident edges, since \(H\) has minimum degree two. Keep exactly the optional edges present in \(H\) and add any missing ear vertices with their two edges. Up to relabeling, the result is one of the six two-ear double squares. Only edges incident to new vertices were added, so \(H\) is induced in it. Extend the system by \cref{lem:induced-extension}, realize it by \cref{lem:neighborly-hosts}, and restrict the weights to \(H\).

\emph{A base edge is missing.} Otherwise \(H\subseteq D_{10}^{2+}-e\) for a base edge \(e\). Deleting a connecting edge leaves the other cross edges with a common end, a cut vertex separating pieces of orders five and six. If \(e\) lies in a square, label it on side 1 and delete the opposite edge along the flat three-edge path through \(z_1\). The side becomes a four-edge \(a_1b_1\)-path \(Q\). Delete \(a_1b_1,a_1b_2,a_2b_2\) successively along \(Q,Q+b_1b_2,a_2a_1+Q+b_1b_2\). The first two deletions make \(b_1,a_1\) degree two in turn. What remains is a \(K_4\) subdivision with opposite chains of lengths six and two. Apply Theorem \ref{thm:crsh} and reverse the compliant deletions by Proposition \ref{prop:terminal-reduction}. In either case, Proposition \ref{thm:known-positive} gives the result for \(H\), using Proposition \ref{prop:blocks} for the cut vertex.
\end{proof}

\begin{definition}[Double-square descendants]\label{def:descendants}
Suppress the ear vertex $z_2$ in $D_{10}^{2+}$, replacing its ear by $u_2v_2$, to obtain $D_9^{5+}$. Then suppress $z_1$ in the same way to obtain $D_8^{5+}$ (\cref{fig:descendants}).
\end{definition}

\begingroup
\setlength{\intextsep}{5pt plus 1pt minus 1pt}
\begin{figure}[H]
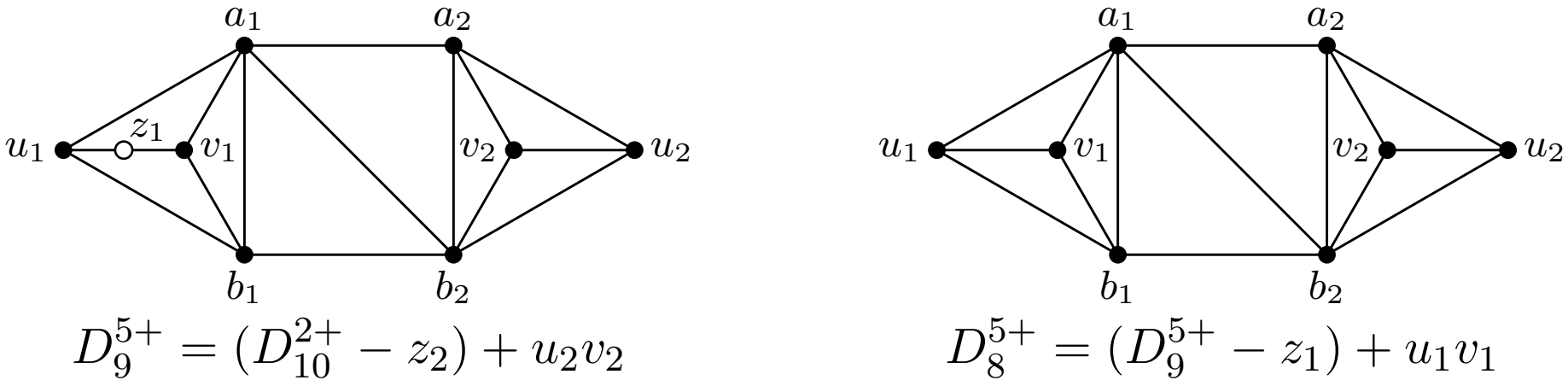

\centering
\setlength{\abovecaptionskip}{3pt}
\PaperDoubleSquarePair
  {\PaperDoubleSquareDescendant{9}}{D_9^{5+}=(D_{10}^{2+}-z_2)+u_2v_2}
  {\PaperDoubleSquareDescendant{8}}{D_8^{5+}=(D_9^{5+}-z_1)+u_1v_1}
\caption{The two double-square descendants.}
\label{fig:descendants}
\end{figure}
\endgroup

These two graphs contain the one-ear double squares of the nine-vertex classification and the double squares of the eight-vertex classification, respectively, as subgraphs.
\begin{corollary}\label{prop:descendants}
The graphs $D_9^{5+}$ and $D_8^{5+}$ are metrizable.
\end{corollary}
\begin{proof}
Both graphs are topological minors of $D_{10}^{2+}$, so the result follows from \cref{thm:hosts,thm:known-positive}.
\end{proof}

\Needspace{8\baselineskip}
\begin{definition}[Extensions of $K_{2,4}$]\label{def:exceptional-ears}
Let $K=K_{\{x,y\},\{a,b,c,d\}}$ be the labeled copy of $K_{2,4}$. Add a new vertex $z$ adjacent to two, three, or four vertices of the four-vertex part to obtain $E_7^0$, $K_{3,4}-e$, or $K_{3,4}$, respectively.
With the labels in \cref{fig:seven-extensions}\PaperKTwoFourPanelRef{a}--\PaperKTwoFourPanelRef{b}, the seven-vertex $E$-graphs are
\[
\begin{aligned}
 E_7^0&=K+\{cz,dz\},\\
 E_7^1&=K+\{az,bz,cd\}, & E_7^{1+}&=E_7^1+xy.
\end{aligned}
\]

For the eight-vertex graphs, add two paths of length two to $K$, with new internal vertices $z,t$. Their endpoint pairs in the four-vertex part are either equal or disjoint. With the labels in \cref{fig:exceptional-ears}\PaperKTwoFourPanelRef{c}--\PaperKTwoFourPanelRef{d}, the extensions are
\[
\begin{aligned}
 E_8^0&=K+\{az,bz,at,bt\},\\
 E_8^1&=K+\{az,bz,ct,dt\}, & E_8^{1+}&=E_8^1+xy.
\end{aligned}
\]
\end{definition}

\begin{figure}[!htbp]
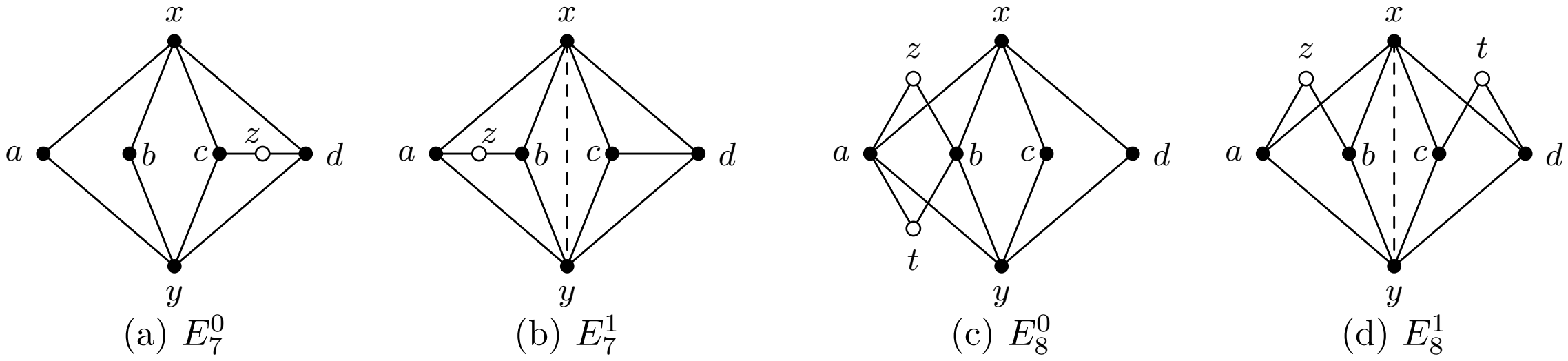

\centering
\PaperGraphKTwoFourExtensions
\caption{Seven- and eight-vertex extensions of \(K_{2,4}\). Hollow circles mark the new vertices. Adding the dashed edge \(xy\) in (b) and (d) gives \(E_7^{1+}\) and \(E_8^{1+}\), respectively.}
\label{fig:seven-extensions}\label{fig:exceptional-ears}
\end{figure}

\Needspace{5\baselineskip}
\begin{lemma}[Unit weights]\label{lem:unit-path}
A graph is distance-hereditary if every induced path is isometric, that is, it is a shortest path between its endpoints under unit edge weights \cite{howorka1977characterization}. A four-cycle has this property. Attaching a leaf, adding a true or false twin, and identifying two distance-hereditary graphs at a single vertex all preserve it. Unit weights realize every neighborly system on such a graph. When adding a false twin of a vertex \(v\), the new vertex is adjacent precisely to the vertices in \(N(v)\); for a true twin, it is adjacent precisely to the vertices in \(N[v]\).
\end{lemma}
\begin{proof}
Every prescribed path in a neighborly system is induced, so on a distance-hereditary graph it is shortest under unit weights. The four-cycle has this property, and adding a leaf or either kind of twin preserves it \cite{bandelt1986distance}. When two such graphs meet at a single vertex, any path between opposite sides must pass through that vertex. An induced path crossing it is shortest on each side, and the two distances add.
\end{proof}

\Needspace{4\baselineskip}
\begin{theorem}\label{prop:exceptional-ears}
Every extension in \cref{def:exceptional-ears} is metrizable.
\end{theorem}
\begin{proof}
The seven-vertex bipartite graphs \(E_7^0,K_{3,4}-e,K_{3,4}\) are metrizable by Proposition \ref{thm:known-positive}. For \(E_8^0\) start with \(xazbx\), add a false twin \(t\) of \(z\), leaves \(c,d\) at \(x\), and a false twin \(y\) of \(x\). For \(E_8^1,E_8^{1+}\) glue the squares \(xazbx,xctdx\) at \(x\), then add \(y\) as a false or true twin of \(x\), respectively. Lemma \ref{lem:unit-path} gives unit weights for every neighborly system on these graphs.

For a proper support, delete an unused edge. The table lists representatives up to exchanging the centers, equivalent ends, or equivalent ears. A pair \((e,P)\) means that \(e\) is deleted along the flat alternative \(P\), in the order shown. A dash means no further deletion is needed. Write \(J\) for the subdivision of \(K_4\) with opposite chains of lengths four and two.
\[
\begin{array}{c|c|l|l}
 \text{graph}&\text{missing edge}&\text{compliant deletions}&\text{result}\\\hline
 E_8^0&xc\text{ or }az&\text{--}&E_7^0+\text{leaf}\\
 E_8^0&xa&\text{--}&\text{subgraph of } D_8^{5+}\\
 E_8^1&az&\text{--}&E_7^0+\text{leaf}\\
 E_8^1&xa&(yb,yazb)&J\\
 E_8^{1+}&az&(xy,xay)&E_7^0+\text{leaf}\\
 E_8^{1+}&xa&(yb,yazb),\ (xy,xbzay)&J\\
 E_8^{1+}&xy&\text{--}&E_8^1
\end{array}
\]
In the second row the squares \(xcydx\) and \(azbta\) are joined by \(xb,ya,yb\), exhibiting the stated subgraph. Block decomposition handles an attached leaf, \cref{prop:descendants} and subgraph closure handle the double square, and \cref{thm:crsh} handles \(J\). The last row uses the preceding \(E_8^1\) cases. Reverse the compliant deletions by \cref{prop:terminal-reduction} and extend from the support by \cref{lem:support}. Finally, suppressing \(t\) in \(E_8^1,E_8^{1+}\) gives \(E_7^1,E_7^{1+}\), respectively, so topological-minor closure applies.
\end{proof}

\endgroup
\section{Classification of terminal graphs}\label{sec:recognition}

Let $R$ be any terminal graph of a $2$-connected block $B$ on $k\ge7$ vertices. By \cref{prop:terminal-reduction}, $B$ and $R$ have the same order and metrizability. Cycles are metrizable. For a noncycle with chain skeleton $S$, we have $k=|V(S)|+\sum_{e\in E(S)}(\ell_e-1)$, counting parallel chains separately. The realizations in \cref{sec:positive} give the positive cases. The forbidden topological minors below restrict the long edges and their lengths. At orders seven through ten, neighborhood tests recognize the remaining exceptional families. At larger orders the large-block theorem reduces the noncycle case to the chain test.

\Needspace{10\baselineskip}
\subsection{Forbidden topological minors and the chain test}\label{sec:classification}

\begin{lemma}[Forbidden topological minors {\cite{chudnovsky2026structure}}]\label{def:obstructions}
If $G$ contains a subdivision of any of the following graphs as a subgraph, then $G$ is non-metrizable.
In each construction, the added paths have pairwise disjoint interiors consisting of new vertices.
\begin{enumerate}
\item $N_a$. Subdivide one edge of $K_{2,4}$ once. The four internally disjoint paths between the two degree-four vertices have lengths $2,2,2,3$.
\item $N_b$. Take two four-cycles meeting only at $x$. Add an edge between the vertices opposite $x$ in the two cycles.
\item $N_c$. Subdivide one edge of $K_{3,3}$ once.
\item $N_d,N_e$. Subdivide one edge of the triangular prism once. A matching edge between the two triangles gives $N_d$, and an edge of either triangle gives $N_e$.
\item $N_f,N_h$. Replace three edges of $K_4$ by paths of lengths $2,2,3$. If the chosen edges form a triangle, the result is $N_f$. If they form a three-edge star, it is $N_h$.
\item $N_g,N_i$. Subdivide four edges of $K_4$ once each. If the two remaining edges meet, the result is $N_g$. If they are disjoint, it is $N_i$.
\item $N_k,N_l$. Start with $K_{2,4}$. For $N_k$, add a three-edge path between two vertices in the four-vertex part. For $N_l$, choose distinct vertices $r,s,t$ in that part and add two paths $r-z-s$ and $s-w-t$ with distinct new vertices $z,w$.
\item $N_m,N_n,N_p$. Each graph is obtained from the double square $D_8^0$ of \cref{def:hosts} by one operation. For $N_m$, subdivide the link $a_1a_2$ once. For $N_n$, subdivide the square edge $a_1u_1$ once. For $N_p$, add a three-edge path between the middle vertices $u_1$ and $v_1$ of the first square.
\end{enumerate}
\end{lemma}

\begin{figure}[H]
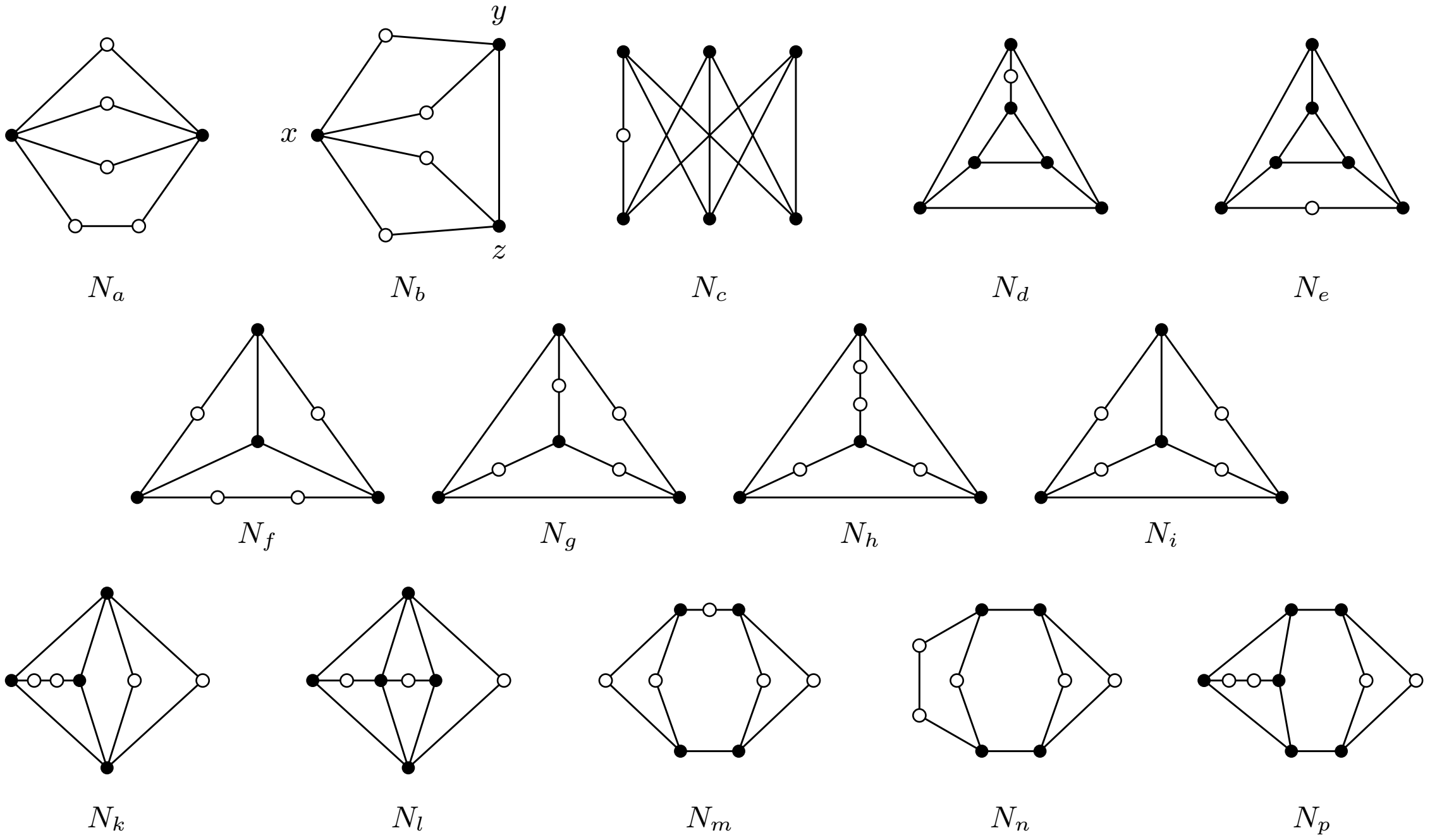

\centering
\PaperForbiddenTopologicalMinors
\caption{The fourteen forbidden topological minors used in this paper. Hollow vertices have degree two. Only the marked intersections represent vertices.}
\label{fig:obstructions}
\end{figure}

\Needspace{4\baselineskip}
\begin{theorem}[Subdivisions of $K_4$]\label{thm:k4-length}
Let \(L\) be the set of base edges of \(K_4\) replaced by chains of length at least two. The subdivision is metrizable precisely in the following cases.
\begin{enumerate}
\item $|L|\le2$, with arbitrary lengths.
\item $L$ is a three-edge path whose middle edge has length two, or whose successive lengths are $(2,3,2)$.
\item\label{case:k4-star} $L$ is a triangle or a three-edge star, with all lengths two.
\end{enumerate}
\end{theorem}
\begin{proof}
Suppose the subdivision is metrizable and has at least four long base edges. Mark any four of them. The two unmarked edges either meet or are disjoint, yielding a subdivision of \(N_g\) or \(N_i\), respectively (\cref{fig:obstructions}), even if an unmarked edge is also long. Both outcomes contradict \cref{def:obstructions}, so at most three edges are long. If three long edges form a triangle or a star, a length greater than two gives a subdivision of $N_f$ or $N_h$, respectively. If they form a path of lengths $a,b,c$, the middle chain gives an arm of length \(b\) between the two internal branch vertices. Each outer chain followed by the unsubdivided edge to the opposite internal vertex gives another arm, of length \(a+1\) or \(c+1\). The outer edges are long, so $a,c\ge2$. If $b\ge3$, the shortest arm has length at least three. This theta subgraph is metrizable by \cref{thm:known-positive}, so \cref{thm:theta} forces each arm to have length three. Hence $(a,b,c)=(2,3,2)$.

Conversely, \cref{thm:crsh} covers $|L|\le2$ and the path with lengths $(a,2,c)$, which gives $V^3(a,c)$ (\cref{fig:crsh}). The path with lengths $(2,3,2)$, the triangle and the star give $T_8^{\mathrm P},T_7^{\mathrm T},T_7^{\mathrm S}$, respectively, all metrizable by \cref{thm:t-family}.
\end{proof}

\begin{theorem}[Subdivisions of $W_4$]\label{thm:w4-length}
Let \(L\) be the set of long base edges in a subdivision of \(W_4\). The subdivision is metrizable precisely in the following cases.
\begin{enumerate}
\item $L$ is a matching of size at most two, with arbitrary lengths.
\item $L$ consists of two opposite spokes, two adjacent rim edges, or an incident spoke and rim edge, both of length two. These give $U_7^1,U_7^2,U_7^3$, respectively (\cref{fig:finite-bases}).
\item $L$ consists of two adjacent rim edges and the spoke opposite their common rim vertex, all of length two. This gives $U_8^1$.
\end{enumerate}
\end{theorem}
\begin{proof}
Suppose the subdivision is metrizable. Adjacent long spokes are excluded by \cref{def:obstructions}. For $03,04$, their chains, the paths $023,014$ and the rim edge $34$ give a subdivision of $N_b$. For the other configurations, delete the chain of a spoke. The two rim chains meeting its rim endpoint then form one chain in a \(K_4\) subdivision, so \cref{thm:k4-length} applies.

Mark any \(j\) long edges, among them \(s\) spokes. Let \(k_i\) count the marked edges incident with rim vertex \(i\). On deleting its spoke, the \(j-k_i\) marked edges away from \(i\) remain long alongside the merged rim chain. Thus \(j+1-k_i\le3\) by \cref{thm:k4-length}. Counting each rim mark twice gives \(\sum_i k_i=2j-s\).

For \(j=4\), every \(k_i\ge2\), so \(s=0\). Deleting a spoke then gives a forbidden triangle with lengths at least \(4,2,2\). This rules out any set of four long edges, even if other edges are long as well.

For \(j=3\), the marks must cover all four rim vertices. Three spokes cannot cover them, and two would have to be adjacent, a case already excluded. Three rim marks give a forbidden triangle of lengths at least \(3,2,2\) on deleting an end spoke. Opposite rim marks \(12,34\) with spoke \(04\) give a forbidden star on deleting \(01\). Adjacent rim marks \(12,23\) require spoke \(04\) to cover vertex \(4\). Deleting \(01\) gives lengths \((\ell_{04},\ell_{12}+1,\ell_{23})\). The middle length is at least three, so \cref{thm:k4-length} forces \((2,3,2)\).

Finally, let two long edges of lengths $a,b$ meet. For opposite spokes, deleting an intervening spoke gives a triangle of lengths $(a,b,2)$. Adjacent rim edges give the same triangle on deleting the opposite spoke. For an incident spoke and rim edge, say $01,12$, deleting $04$ gives a star of lengths $(a,b,2)$. Thus $a=b=2$ in each case. 

Conversely, a rim edge and a nonincident spoke give $V^1(p,q)$, and two opposite rim edges give $V^2(p,q)$. These families are metrizable by \cref{thm:crsh}, allowing either length to be one. The remaining cases give $U_7^1,U_7^2,U_7^3,U_8^1$, all metrizable by \cref{prop:u-family}.
\end{proof}

\Needspace{3\baselineskip}
\begin{theorem}[Subdivisions of $\HH$]\label{thm:k5e-length}
Consider a subdivision of \(\HH\), with high and low vertices as in \cref{not:basic-graphs}. It is metrizable precisely when its set \(L\) of long base edges has one of the following forms.
\begin{enumerate}
\item A matching of at most two high--low edges, with arbitrary lengths.
\item Two incident high--low edges of length two. Sharing a high or low vertex gives $A_7^1$ or $A_7^2$, respectively.
\item A high--high edge of length two, optionally with one disjoint high--low edge of length two. The two-edge case is $A_7^3$.
\end{enumerate}
\end{theorem}
\begin{proof}
\emph{A long high--high edge.} Suppose the subdivision is metrizable. If a high--high edge, say $12$, is long, its chain and the paths through $0,3,4$ give four internally disjoint arms between $1$ and $2$. By \cref{def:obstructions}, each must have length two to avoid $N_a$. Only $03,04$ can still be long. The four arms form a \(K_{2,4}\) with centers \(1,2\). A chain of length at least three on \(03\) or \(04\) joins two vertices of its four-vertex part and gives a subdivision of \(N_k\). If both chains are long, they join \(0\) to \(3,4\) and give a subdivision of \(N_l\).

\emph{Only high--low edges are long.} Make each high vertex the hub in turn by deleting the edge between the other two. All long edges survive in every wheel, so there are at most three by \cref{thm:w4-length}. If there are three, each hub has one long spoke. The other two long edges must be adjacent on the rim. Since their high ends differ, they share a low end. Each pair is the pair of rim marks for one of the three hubs. Thus their low ends agree pairwise, and all three edges meet the same low vertex. The long spoke then meets the two long rim edges at their common end, whereas \cref{thm:w4-length} places it opposite that end. Thus there are at most two long edges, all high--low, and if there are two, they must either be disjoint and form a matching or share a single endpoint, which may be high or low. Two long edges sharing a high vertex become opposite spokes, and two sharing a low vertex become adjacent rim edges. In either case both have length two.

Conversely, a matching of high--low edges gives $V^0(p,q)$, covered by \cref{thm:crsh}. A single high--high edge of length two gives a six-vertex graph, covered by \cref{thm:known-positive}. The remaining graphs $A_7^1,A_7^2,A_7^3$ are metrizable by \cref{prop:a-family}.
\end{proof}

\begin{corollary}[Seven-vertex subdivisions]\label{thm:seven-subdivision-length}
A seven-vertex subdivision of $K_5,W_5$ or $W_6$ is metrizable exactly when its subdivided edges form a matching and each is subdivided once.
\end{corollary}
\begin{proof}
To obtain seven vertices, we must insert two vertices in $K_5$, one in $W_5$, and none in $W_6$. In $K_5$, subdividing $ab$ twice gives $N_a$ with the three other two-edge $ab$-paths. Subdividing incident edges $ab,ac$ once each gives $N_b$ with the paths $adb,aec$ and edge $bc$. By \cref{def:obstructions}, the two subdivided edges must therefore be disjoint, giving $A_7^4$. In $W_5$, subdividing a spoke or a rim edge gives $U_7^4$ or $U_7^5$, respectively. These three graphs and $W_6$ are metrizable by \cref{prop:a-family,prop:u-family}.
\end{proof}

\begin{figure}[!htbp]
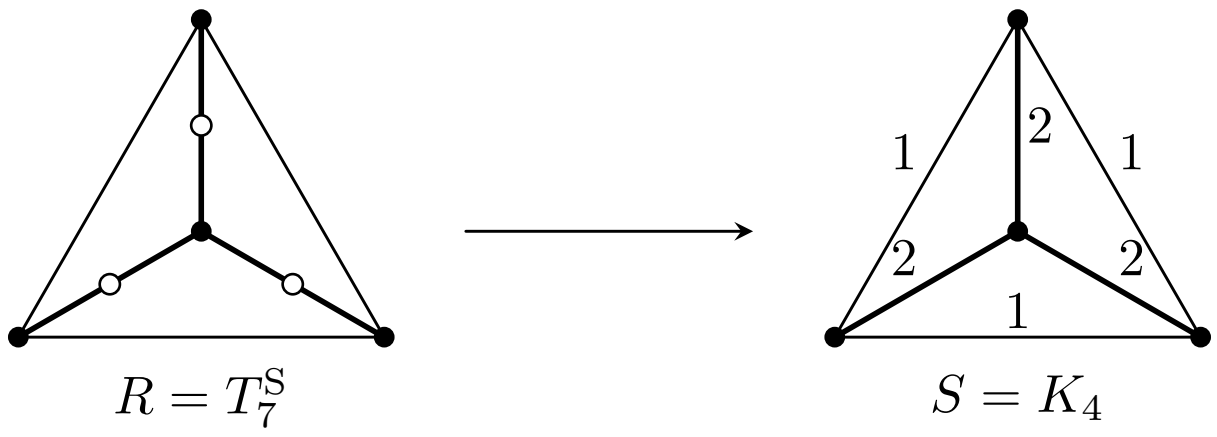

\centering
\PaperChainSkeletonTest
\caption{Testing $R=T_7^{\mathrm S}$. Each bold chain has one hollow internal vertex. The corresponding edges labeled $2$ form a star in $K_4$, so $\mathsf S_7(R)$ holds by \cref{thm:k4-length}(\ref{case:k4-star}).}
\label{fig:chain-skeleton-test}
\end{figure}

\Needspace{9\baselineskip}
\begin{definition}[Chain test $\mathsf S_k$]\label{def:chain-test}
A noncycle terminal graph $R$ on $k\ge7$ vertices passes the chain test, written $\mathsf S_k(R)$, if its chain skeleton $S$ satisfies one of the following conditions.
\begin{enumerate}
\item $S$ has two vertices. In $R$, either $k-2$ chains of length two join them, giving $K_{2,k-2}$, or three chains join them and form a theta graph. In the latter case, the shortest arm has length two or all three arms have length three (\cref{thm:theta}).
\item $S$ is $K_4$, $W_4$, or $\HH$, and the chain lengths satisfy the corresponding criterion in \cref{thm:k4-length,thm:w4-length,thm:k5e-length}. \Cref{fig:chain-skeleton-test} illustrates the $K_4$ case.
\item $k=7$, $S$ is $K_5$, $W_5$, or $W_6$, and its long edges form a matching and all have length two (\cref{thm:seven-subdivision-length}).
\end{enumerate}
\end{definition}

\begin{lemma}[The chain test and metrizability]\label{lem:chain-metrizability}
Let $R$ be a noncycle terminal graph on $k\ge7$ vertices whose chain skeleton is of a type listed in \cref{def:chain-test} for that order. Then $R$ is metrizable if and only if it passes the chain test $\mathsf S_k$.
\end{lemma}
\begin{proof}
If $S$ has two vertices, a chain of length one would be an edge parallel to a longer chain, hence compliant. Thus each of the \(r\ge3\) chains has length at least two. For $r=3$, \cref{thm:theta} gives exactly the stated arm lengths. For $r\ge4$, a chain of length at least three together with any three others gives a subdivision of $N_a$, forbidden by \cref{def:obstructions}. If all chains have length two, then $R\cong K_{2,k-2}$ is metrizable by \cref{thm:known-positive}.

For $K_4,W_4,\HH$, the equivalence is \crefrange{thm:k4-length}{thm:k5e-length}. At order seven, \cref{thm:seven-subdivision-length} gives it for $K_5,W_5,W_6$ as well.
\end{proof}

\subsection{Terminal graphs on seven vertices}\label{sec:seven}

\begin{theorem}[Seven vertices]\label{thm:seven-rule}
A seven-vertex terminal graph $R$ is metrizable if and only if at least one of the following holds.
\begin{enumerate}
\setlength{\itemsep}{2.5pt}\setlength{\parskip}{0pt}
\item $R$ is a cycle.
\item $R$ passes the chain test $\mathsf S_7$.
\item $R$ is isomorphic to one of the five $K_{2,4}$ extensions $E_7^0$, $K_{3,4}-e$, $K_{3,4}$, $E_7^1$, and $E_7^{1+}$.
\end{enumerate}
Equivalently, $R$ is metrizable if and only if it contains none of $N_a,N_b,N_c,N_d,N_e$ as a subgraph.
\end{theorem}

\begin{proof}
We first exclude prism subdivisions. We then distinguish a simple skeleton, where a two-vertex cut determines the remaining cases, from a skeleton with parallel chains.

A metrizable graph avoids the five subgraphs by Lemma \ref{def:obstructions}. Suppose \(R\) avoids them and is not a cycle. A proper prism subdivision has to be \(N_d\) or \(N_e\). In an unsubdivided prism label the triangles \(abc,a'b'c'\) and the matching \(aa',bb',cc'\). By 2-connectivity the seventh vertex \(w\) has at least two prism neighbors. Adjacent neighbors give a subdivided prism edge. For nonadjacent neighbors \(a,b'\), the paths \(awb',abb',aa'b',acc'b'\) give \(N_a\). Each skeleton edge lifts to a chain, so \(S\) also excludes prism subdivisions. Put \(b=|V(S)|\). The skeleton is loopless, has minimum degree three counting multiplicities, and is 2-connected for \(b\ge3\).

\textbf{Simple skeleton.} For \(b\le5\), minimum degree three implies \(b\ge4\). At \(b=4\) the graph is complete; at \(b=5\) each vertex is missing at most one neighbor, so the missing edges form a matching. This leaves \(K_4,W_4,K_5-e,K_5\). Every seven-vertex \(K_4\) subdivision passes. On the other three bases the excluded placements give \(N_b\), \(N_a\), or \(N_a,N_b\), respectively (Theorems \ref{thm:w4-length}--\ref{thm:k5e-length} and Corollary \ref{thm:seven-subdivision-length}).

\emph{Three-connected skeletons on six or seven vertices.} For \(b=6,7\), suppose first that \(S\) is 3-connected. If there were two vertex-disjoint cycles, the set version of Menger's theorem would give three vertex-disjoint links with distinct ends on each cycle \cite{diestel2010graph}. The attachments split each cycle into three arcs, forming a subdivided triangle. The links give the three matching paths between the two triangles. This gives the excluded prism subdivision. The classification of simple graphs of minimum degree at least three with no two vertex-disjoint cycles shows that \(S\) is either a wheel, which passes the chain test, or a graph of the form \(K_{3,b-3}\) with possible additional edges in its three-vertex part \cite{chudnovsky2026structure,lovasz1965graphs}. Write \(A=\{x,y,h\}\) for the three-vertex part and \(B\) for the other part, and choose any \(p\in B\). For \(b=6\) a subdivided cross edge gives \(N_c\). Subdividing an added \(xy\) gives \(K_{3,4}-e\) if it is the only added edge. A second edge \(xh\) gives \(N_a\) via \(xhpy\) and three two-edge \(xy\)-paths avoiding \(h,p\). For \(b=7\) any added \(xy\) gives \(N_a\) via \(xyph\) and the three other two-edge \(xh\)-paths, leaving \(K_{3,4}\).

\emph{A two-vertex cut.} At a two-cut \(\{x,y\}\) each component has at least two vertices by minimum degree. A two-vertex component is an edge complete to \(\{x,y\}\). For \(b=6\) both components are edges. Subdividing either gives \(E_7^1\) or \(E_7^{1+}\). Subdividing any other edge gives four \(xy\)-paths of lengths \(2,2,2,3\), hence \(N_a\). For \(b=7\) the two-vertex component supplies two \(xy\)-paths of length two. For \(N_a\) we need internally disjoint \(xy\)-paths of lengths two and three through the remaining path or triangle. In a path, both ends see \(x,y\) and the middle sees at least one, giving the required paths. In a triangle where each of \(x,y\) sees two or more vertices, use a common neighbor and the remaining pair. Otherwise, if only \(c\) sees \(x\), the two two-edge \(yc\)-paths, the two two-edge \(yx\)-paths and \(xc\) give \(N_b\).

\textbf{Parallel chains.} Parallel chains have length at least two by terminality. Two pairs with disjoint ends require eight vertices. Two pairs sharing an end use all seven, and a link avoiding that end gives \(N_b\) by 2-connectivity. Thus all parallel chains join one pair \(x,y\) and \(2\le b\le5\). For \(b=2\) the five internal vertices give \(\Theta(2,2,4),\Theta(2,3,3),K_{2,5}\) or \(N_a\). For \(b=3\) the third vertex has at most one edge to each of \(x,y\), contradicting minimum degree three. 

For \(b=4\) the other vertices \(u,v\) see each other and \(x,y\). Three short \(xy\)-chains with \(xuvy\) give \(N_a\), as does lengthening either of two parallel chains or subdividing one of \(xu,xv,yu,yv\). Subdividing \(uv\) gives \(E_7^0\). For \(b=5\) the parallel chains use both insertions. The other three vertices induce a path or triangle, covered by the preceding three-vertex-component argument.

Conversely, cycles, the chain cases and the extensions are metrizable by Proposition \ref{thm:known-positive}, Lemma \ref{lem:chain-metrizability} and Theorem \ref{prop:exceptional-ears}, respectively.
\end{proof}

\begin{figure}[H]
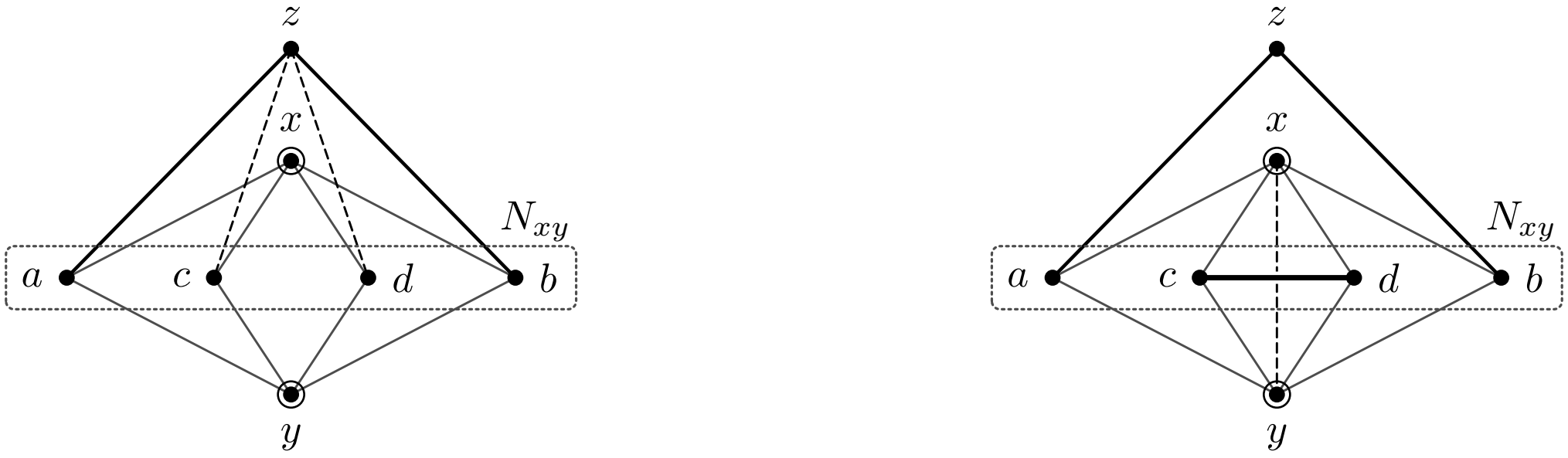

\centering
\begin{minipage}[t]{.47\linewidth}\centering
\PaperSevenNeighborhoodTest{1}\par\smallskip
(\ref{case:a7-independent})\quad \(E(R[N_{xy}])=\varnothing,\quad xy\notin E(R)\)
\end{minipage}\hfill
\begin{minipage}[t]{.47\linewidth}\centering
\PaperSevenNeighborhoodTest{2}\par\smallskip
(\ref{case:a7-one-edge})\quad \(E(R[N_{xy}])=\{cd\},\quad N(z)=\{a,b\}\)
\end{minipage}
\caption{Testing $\mathsf E_7$. Rings mark the trial pair $\{x,y\}$ and the dotted frame encloses $N_{xy}$. In (\ref{case:a7-independent}), $a,b$ are any two neighbors of $z$. Dashed edges are optional.}
\label{fig:seven-neighborhood-test}
\end{figure}

\Needspace{9\baselineskip}
\begin{definition}[Extension test $\mathsf E_7$]\label{def:ear-tests}
In a seven-vertex graph $R$, consider a pair of vertices $\{x,y\}$ with
\[
 N_{xy}=N(x)\setminus\{y\}=N(y)\setminus\{x\},\qquad |N_{xy}|=4.
\]
Write \(z\) for the remaining vertex. The graph passes \(\mathsf E_7\) if some such pair satisfies one of the two rows below (\cref{fig:seven-neighborhood-test}).
\begingroup
\setcounter{enumi}{0}
\providecommand{\theHenumi}{}
\renewcommand{\theHenumi}{Eseven.\arabic{enumi}}
\begin{center}
\begin{tabular}{@{}clll@{}}
 & Edges within $N_{xy}$ & \(xy\) & Neighbors of $z$\\ \hline
\refstepcounter{enumi}\label{case:a7-independent}(\theenumi) & none & absent & \(N(z)\subseteq N_{xy},\quad |N(z)|\ge2\)\\
\refstepcounter{enumi}\label{case:a7-one-edge}(\theenumi) & a single edge $uv$ & optional & \(N(z)=N_{xy}\setminus\{u,v\}\)
\end{tabular}
\end{center}
\endgroup
\end{definition}

\begin{lemma}\label{lem:e7-recognition}
A seven-vertex graph $R$ satisfies $\mathsf E_7(R)$ if and only if it is isomorphic to one of the five extensions in \cref{thm:seven-rule}.
\end{lemma}
\begin{proof}
If $N_{xy}$ is independent, $z$ has two, three or four neighbors in it, giving $E_7^0,K_{3,4}-e,K_{3,4}$, respectively. If $N_{xy}$ spans one edge, $z$ is adjacent exactly to the other two vertices. This gives $E_7^1$ when $xy$ is absent and $E_7^{1+}$ when it is present. Conversely, in each extension the two centers of its $K_{2,4}$ satisfy the corresponding condition of the test (\cref{def:exceptional-ears}).
\end{proof}

\begin{corollary}[Seven-vertex criterion]\label{cor:seven-criterion}
For a noncycle terminal graph $R$ on seven vertices,
\[
 R\text{ is metrizable}\quad\Longleftrightarrow\quad \mathsf S_7(R)\lor\mathsf E_7(R).
\]
\end{corollary}
\begin{proof}
For a noncycle, \cref{thm:seven-rule} leaves $\mathsf S_7$ and the five extensions, which \cref{lem:e7-recognition} identifies with $\mathsf E_7$.
\end{proof}

\subsection{Terminal graphs on eight to ten vertices}\label{sec:eight-ten}

The terminal graphs considered here are \(2\)-connected by \cref{prop:terminal-reduction}. At these orders a metrizable \(2\)-connected graph is planar and contains no subdivision of the prism or of \(W_5\) \cite{cizma2022geodesic}.

\begin{lemma}[Structural lemma]\label{lem:chain-or-square}
Let $H$ be a metrizable noncycle terminal graph on $k\in\{8,9,10\}$ vertices with no subdivision of $K'_{2,4}$. If $H$ contains no two vertex-disjoint cycles, then it passes the chain test $\mathsf S_k$. If $H$ contains two vertex-disjoint cycles, then it contains a copy of $D_8^0$ such that, after relabeling, the edges of $H$ between the two squares are $a_1a_2$, $b_1b_2$, and possibly $a_1b_2$.
\end{lemma}
\begin{proof}
\emph{No two vertex-disjoint cycles.} First suppose the skeleton has parallel edges, and take two corresponding \(xy\)-chains. Each has length at least two by terminality. A second pair with disjoint ends gives a disjoint cycle. If the two pairs share only \(x\), their other ends are linked in the skeleton with \(x\) deleted. Lifting the link to \(H\) and adjoining the four chains gives a subdivision of \(N_b\).

Suppose there is a third branch vertex. By \(2\)-connectivity it lies on an \(xy\)-path outside the parallel chains. Choose a longest such path \(P\) through a third branch vertex. A \(P\)-ear has distinct ends on \(P\) and its edges and interior off \(P\). An ear with both ends internal to \(P\) would form a cycle disjoint from the parallel chains. If an ear of length at least two joins an internal vertex \(u\) to \(x\), then \(P[x,u]\) is at least as long: replacing that segment retains the branch vertex \(u\). The ear and this segment give two long \(xu\)-arms. Together with the two \(xy\)-chains and \(P[u,y]\), they give \(N_b\) as a topological minor. The argument at \(y\) is the same.

At an internal branch vertex of \(P\), every extra edge is therefore a chord to an end: any component off \(P\) incident there has a second attachment by \(2\)-connectivity. After exchanging \(x,y\) if necessary, choose a chord \(xu\) of minimum span among chords from \(x\). By terminality, \(P[x,u]\) has an internal branch vertex \(v\). Its extra edge must be \(vy\), by minimality. The two parallel chains, \(P[x,v]+vy\), and \(xu+P[u,y]\) are four \(xy\)-arms of length at least two. The segment \(P[v,u]\) joins the last two arms internally, giving the excluded subdivision of \(K'_{2,4}\).

Thus a nonsimple skeleton has only two vertices. A simple skeleton has minimum degree at least three and no two disjoint cycles, since any two such cycles lift to \(H\). By the classification of Lovász it is \(K_5\), a wheel, or \(K_{3,t}\) with possible edges in the three-vertex part \cite{chudnovsky2026structure,lovasz1965graphs}. Planarity excludes \(K_5\) and \(t\ge3\). For \(t=1\) the degree bound forces \(K_4\). For \(t=2\) the added edges must cover the three-vertex part, giving \(W_4\) or \(K_5-e\). A wheel with at least five rim vertices contains a subdivision of \(W_5\). The surviving skeletons therefore satisfy the hypotheses of Lemma \ref{lem:chain-metrizability}, which gives \(\mathsf S_k\).

\emph{Two vertex-disjoint cycles.} By \(2\)-connectivity and Menger's theorem, two vertex-disjoint paths join the cycles. Trim each to the segment from its last vertex on the first cycle to its first subsequent vertex on the second. Denote these links by \(ac,bd\). They have distinct ends on each cycle and interiors off both. Choose the cycles and links to maximize the number of cycles on which the two attachments are nonconsecutive. We show that both pairs are nonconsecutive.

Suppose \(a,b\) are consecutive on the first cycle. Let \(K\) be the component of \(H-\{a,b\}\) containing the interior of the long \(ab\)-arc.

\emph{(i) The second cycle lies outside \(K\).} The link interiors also lie outside \(K\). The two-cut argument of \cite{chudnovsky2026structure} applies to \(J=H[V(K)\cup\{a,b\}]\). To see that \(J\) is \(2\)-connected, delete any one vertex. Then a path in \(H\) between surviving vertices of \(J\) can bypass each excursion outside \(J\) using \(ab\), or by omitting an excursion that returns to its starting point.

Take a longest \(ab\)-path \(P\) in \(J\). If it misses a vertex, a component off \(P\) has two attachments \(p,s\), giving a \(P\)-ear of length at least two. By maximality \(P[p,s]\) is at least as long. The ear and this segment form a cycle with nonconsecutive attachments \(p,s\). If \(P\) spans and two chords \(pr,qs\) cross in the order \(p,q,r,s\), the paths \(P[p,q]+qs\) and \(pr+P[r,s]\) give such a cycle. In both constructions \(P[a,p]\) and \(P[s,b]\) extend the old links and keep \(c,d\) fixed, contrary to our choice.

If \(P\) spans and no chords cross, choose a chord of smallest span, allowing \(ab\). An interior vertex of its segment has no neighbor outside \(J\), and a chord at that vertex would cross the chosen chord or have smaller span. The segment is therefore flat and the chord compliant, contrary to terminality.

\emph{(ii) The second cycle lies in \(K\).} Take a shortest path in \(K\) from the interior of the long \(ab\)-arc to the second cycle or either link interior. Its first vertex \(u\) lies on the arc, and its interior misses both cycles and links. If it ends on the second cycle away from \(c,d\), it gives a third link and hence a prism subdivision. If it ends at \(v\) inside \(ac\), the path from \(b\) through \(a\) to \(v\) and the path along the long arc from \(b\) to \(u\) and then to \(v\) form a cycle. Both paths have length at least two. The old link \(bd\) and the remainder of \(ac\) link \(b,v\) to \(d,c\), improving the first pair. An endpoint inside \(bd\) is symmetric. We may therefore assume the path ends at \(c\). If \(c,d\) are nonconsecutive, their two cycle arcs and the two \(cb\)-paths through \(a,u\) are four long arms. The link \(bd\) completes a subdivision of \(N_b\).

\emph{(iii) Both attachment pairs are consecutive.} Interchanging the cycles in (i) and (ii) gives a path from an interior vertex \(v\) of the long \(cd\)-arc to \(a\) or \(b\). If it meets the new \(uc\)-path, their union contains a \(uv\)-link off both cycles and the original links, giving a third link. If the paths are disjoint and the new path ends at \(a\), then \(uc,va,bd\) themselves give three disjoint links. In the remaining case four internally disjoint \(bc\)-paths run through \(a,u,d,v\), respectively: use \(ba+ac\), the long arc from \(b\) to \(u\) followed by \(uc\), \(bd+dc\), and \(bv\) followed by the long arc from \(v\) to \(c\). The remaining first-cycle arc from \(a\) to \(u\) joins the first two arms internally. This gives a subdivision of \(K'_{2,4}\), the final contradiction.

With both pairs nonconsecutive, the four cycle arcs have length at least two. An arc of length at least three gives a subdivision of \(N_n\), and a link of length at least two gives a subdivision of \(N_m\). Thus the two cycles are squares joined by two edges at opposite vertices on each square. This is \(D_8^0\).

A middle-to-middle cross edge gives a third link and hence a prism subdivision. An attachment-to-middle edge \(a_1u_2\) gives \(N_b\) via \(a_1u_1b_1,a_1v_1b_1,a_1u_2b_2,a_1a_2v_2b_2,b_1b_2\). Both remaining diagonals together give a \(K_{2,4}\) centered at \(a_1,b_1\) with side vertices \(u_1,v_1,a_2,b_2\), and \(a_2u_2b_2\) completes \(K'_{2,4}\). Thus at most one additional cross edge occurs.
\end{proof}

\begin{theorem}[Eight vertices]\label{thm:eight-rule}
An eight-vertex terminal graph $R$ is metrizable if and only if at least one of the following holds.
\begin{enumerate}
\setlength{\itemsep}{2.5pt}\setlength{\parskip}{0pt}
\item $R$ is a cycle.
\item\label{case:eight-chain} $R$ passes the chain test $\mathsf S_8$.
\item\label{case:eight-extensions} $R$ is isomorphic to one of the three $K_{2,4}$ extensions $E_8^0$, $E_8^1$, and $E_8^{1+}$.
\item\label{case:eight-double-square} $R$ is isomorphic to a double square obtained from $D_8^0$ in \cref{def:hosts} by adding the indicated optional edges. On each side $s$, one may add the middle edge $u_sv_s$ alone or together with the attachment edge $a_sb_s$. The cross edge $a_1b_2$ may be added independently.
\end{enumerate}
\end{theorem}

\begin{proof}
Suppose $R$ is metrizable and is not a cycle.

\noindent\textbf{A subdivision of \(K^\prime_{2,4}\).} Four internally disjoint \(xy\)-arms have length at least two, and an ear joins two arms internally. A longer arm gives a subdivision of \(N_a\), so the underlying \(K_{2,4}\) is intact. Write \(a,b,c,d\) for its four-vertex part and \(z,t\) for the outside vertices. An external \(xy\)-ear of length at least three gives a subdivision of \(N_a\), as does a center-to-side ear of length at least two extended to the other center. A side-to-side ear of length at least three gives a subdivision of \(N_k\). An edge \(zt\) is also impossible, since two disjoint links from \(\{z,t\}\) to the base would extend it to such a long ear. Neither outside vertex can see both a center and a side vertex. One adjacent only to the centers would supply a short \(xy\)-arm, leaving three short arms beside the long \(xy\)-path through the required side-to-side ear, again \(N_a\).

Thus both neighborhoods lie in the four-vertex part and have size at least two. Two chosen pairs meeting in exactly one vertex give \(N_l\), ruling out a third neighbor in either set. The two pairs are therefore equal or disjoint.

\emph{Equal neighborhoods.} If \(N(z)=N(t)=\{a,b\}\), edges \(ab,xy\) would be compliant along \(azb,xcy\). An edge \(ac\) gives \(N_b\) via \(azb,atb,acy,axdy,by\), and \(cd\) gives \(N_k\) with centers \(a,b\). This leaves \(E_8^0\).

\emph{Disjoint neighborhoods.} With pairs \(\{a,b\},\{c,d\}\), edges \(ab,cd\) would be compliant. An edge \(ac\) joins the disjoint squares \(xazbx,yctdy\) by a third link beside \(xd,by\), giving a prism subdivision. Only \(xy\) is optional, giving \(E_8^1,E_8^{1+}\).

If \(R\) contains no subdivision of \(K'_{2,4}\), \cref{lem:chain-or-square} gives case~(\ref{case:eight-chain}) or a copy of \(D_8^0\) with the stated cross edges. At order eight the two squares exhaust \(V(R)\). Without \(u_sv_s\), the flat path \(a_su_sb_s\) excludes \(a_sb_s\) by terminality, giving case~(\ref{case:eight-double-square}).

Conversely, cycles are metrizable. Lemma \ref{lem:chain-metrizability} covers the chain test and Theorem \ref{prop:exceptional-ears} covers the extensions. Every listed double square is a subgraph of \(D_8^{5+}\), so Corollary \ref{prop:descendants} and Proposition \ref{thm:known-positive} apply.
\end{proof}

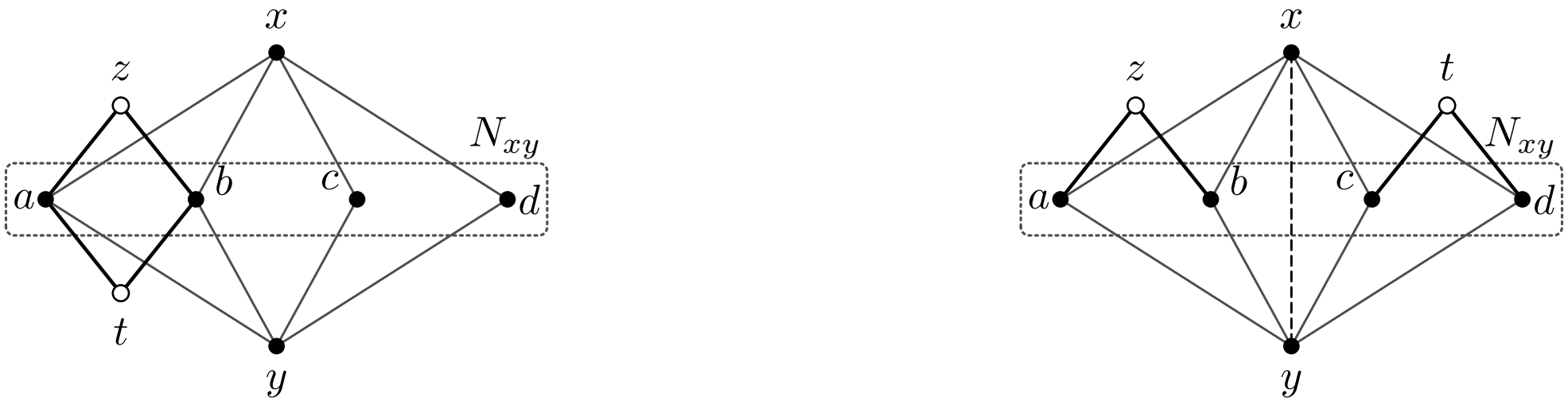
\begin{figure}[H]
\centering
\begin{minipage}[t]{.47\linewidth}
\centering
\PaperNeighborhoodExceptional{0}\par\smallskip
\(N(z)=N(t)=\{a,b\},\qquad xy\notin E(R)\)
\end{minipage}\hfill
\begin{minipage}[t]{.47\linewidth}
\centering
\PaperNeighborhoodExceptional{1}\par\smallskip
\(N(z)=\{a,b\},\qquad N(t)=\{c,d\}\)
\end{minipage}
\caption{Testing $\mathsf E_8$. The dotted frame encloses the common neighborhood $N_{xy}$. The dashed edge $xy$ in the right panel is optional.}
\label{fig:exceptional-neighborhood-checks}
\end{figure}

\Needspace{16\baselineskip}
\begin{definition}[Extension test $\mathsf E_8$]\label{def:e8-test}
In an eight-vertex graph $R$, consider a pair $\{x,y\}$ whose common neighborhood
\[
 N_{xy}=N(x)\setminus\{y\}=N(y)\setminus\{x\}
\]
is an independent set of four vertices. For the remaining vertices \(z,t\), require \(N(z),N(t)\subseteq N_{xy}\) and \(|N(z)|=|N(t)|=2\). The graph passes \(\mathsf E_8\) if some choice of the pair also satisfies one of the following (\cref{fig:exceptional-neighborhood-checks}).
\begin{enumerate}
\item $N(z)=N(t)$ and $xy\notin E(R)$.
\item $N(z)\cap N(t)=\varnothing$. The edge $xy$ is optional.
\end{enumerate}
\end{definition}

\Needspace{4\baselineskip}
\begin{lemma}\label{lem:e8-recognition}
An eight-vertex graph $R$ satisfies $\mathsf E_8(R)$ if and only if it is isomorphic to $E_8^0,E_8^1$ or $E_8^{1+}$.
\end{lemma}
\begin{proof}
The common neighborhood gives the four-vertex part of a $K_{2,4}$ with centers $x,y$. If $N(z)=N(t)$, the two ears join the same pair and $xy$ is absent, giving $E_8^0$. If the neighborhoods are disjoint, the ears join disjoint pairs, giving $E_8^1$ or $E_8^{1+}$ according as $xy$ is absent or present. Conversely, the two centers in each extension satisfy the corresponding condition (\cref{fig:exceptional-ears}\PaperKTwoFourPanelRef{c}--\PaperKTwoFourPanelRef{d}).
\end{proof}

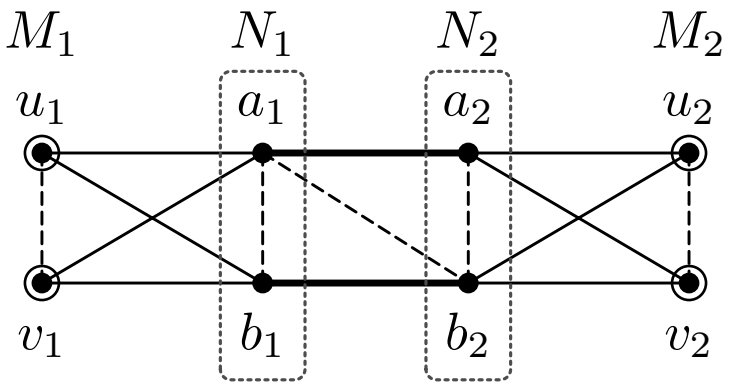
\begin{figure}[H]
\centering
\PaperNeighborhoodEight\par\smallskip
\(N_s=N(u_s)\setminus\{v_s\}=N(v_s)\setminus\{u_s\}=\{a_s,b_s\}\qquad(s=1,2).\)
\caption{Testing $\mathsf D_8$. Rings mark the starting pairs $M_1,M_2$, and dotted frames enclose the attachment pairs $N_1,N_2$. The bold edges form the matching between the squares. Dashed lines mark optional edges.}
\label{fig:neighborhood-checks}
\end{figure}

\Needspace{8\baselineskip}
\begin{definition}[Double-square test $\mathsf D_8$]\label{def:double-squares}
In an eight-vertex graph $R$, choose a middle pair $M_1=\{u_1,v_1\}$ and determine its attachment pair from
\[
 N_1=N(u_1)\setminus\{v_1\}=N(v_1)\setminus\{u_1\},\qquad |N_1|=2.
\]
Choose a middle pair \(M_2\) among the four remaining vertices. The same equality must recover the other two as \(N_2\). Test the two squares separately: an edge within \(N_s\) is allowed only if \(M_s\) spans an edge. Finally inspect the edges between \(N_1\) and \(N_2\). The \emph{cross-edge condition} requires a matching of size two and allows at most one further edge. If a choice passes all these tests, write \(\mathsf D_8(R)\) (\cref{fig:neighborhood-checks}).
\end{definition}

\begin{lemma}\label{lem:d8-recognition}
An eight-vertex graph $R$ satisfies $\mathsf D_8(R)$ if and only if it is one of the double squares in \cref{thm:eight-rule}, up to isomorphism.
\end{lemma}
\begin{proof}
On each side the neighborhood equality recovers the four-cycle between $M_s$ and $N_s$. The attachment edge requires the middle edge. Label the matching $a_1a_2,b_1b_2$ so that any additional cross edge is $a_1b_2$. This gives case~(\ref{case:eight-double-square}) of \cref{thm:eight-rule}. Conversely, the middle pairs of each listed double square satisfy the test.
\end{proof}

\begin{corollary}[Eight-vertex criterion]\label{cor:eight-criterion}
For a noncycle terminal graph $R$ on eight vertices,
\[
 R\text{ is metrizable}\quad\Longleftrightarrow\quad \mathsf S_8(R)\lor\mathsf E_8(R)\lor\mathsf D_8(R).
\]
\end{corollary}
\begin{proof}
Of the three noncycle cases in \cref{thm:eight-rule}, (\ref{case:eight-chain}) is $\mathsf S_8(R)$. By \cref{lem:e8-recognition,lem:d8-recognition}, (\ref{case:eight-extensions}) and~(\ref{case:eight-double-square}) are equivalent to $\mathsf E_8(R)$ and $\mathsf D_8(R)$, respectively.
\end{proof}

\begin{theorem}[Nine vertices]\label{thm:nine-rule}
A nine-vertex terminal graph $R$ is metrizable if and only if at least one of the following holds.
\begin{enumerate}
\setlength{\itemsep}{2.5pt}\setlength{\parskip}{0pt}
\item $R$ is a cycle.
\item $R$ passes the chain test $\mathsf S_9$.
\item $R$ is isomorphic to a one-ear double square constructed as follows. Add the ear $u_1-z_1-v_1$ to $D_8^0$. On the side with the ear, the attachment edge $a_1b_1$ is optional. On the other side, one may add $u_2v_2$ alone or together with $a_2b_2$. The cross edge $a_1b_2$ may be added independently.
\end{enumerate}
\end{theorem}

\begin{proof}
A metrizable noncycle terminal graph at order nine or ten contains no subdivision of \(K'_{2,4}\) \cite{chudnovsky2026structure}. If the nine-vertex graph fails \(\mathsf S_9\), \cref{lem:chain-or-square} gives a copy of \(D_8^0\) with the stated cross edges.

\hypertarget{claim:external-ear}{\emph{External ears at orders nine and ten.}} At either order an external ear (a path of length at least two with distinct ends on the double square and interior outside it) cannot replace a cross or square edge, by \(N_m,N_n\), respectively. For nonadjacent ends in opposite squares, two middle ends give a third link and hence a prism subdivision. Otherwise label one end \(a_1\) and the other \(b_2\) or \(u_2\), extending through \(u_2b_2\) in the latter case. This path and \(a_1a_2v_2b_2\) form a cycle joined to the first square by \(b_1b_2\). The two \(a_1b_1\)-arcs complete a subdivision of \(N_b\). On one side an ear between attachments would give a subdivision of \(N_a\) via the two square arcs and the route through the opposite square. Thus an ear joins a middle pair and has length two by \(N_p\).

At order nine any two neighbors of the outside vertex \(z_1\) are such an ear's ends, hence \(N(z_1)=\{u_1,v_1\}\) up to exchanging sides. The flat path \(u_1z_1v_1\) forbids \(u_1v_1\) by terminality. The edge \(a_1b_1\) is optional, and on the other side \(a_2b_2\) requires \(u_2v_2\) as at order eight. The optional cross edge gives all stated choices. Conversely cycles and the chain cases are metrizable (Lemma \ref{lem:chain-metrizability} for the latter), and the one-ear double squares lie in \(D_9^{5+}\) (Corollary \ref{prop:descendants} and Proposition \ref{thm:known-positive}).
\end{proof}

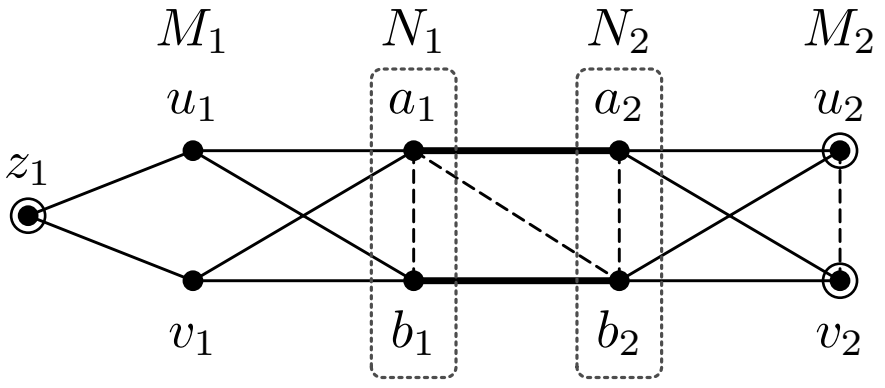
\begin{figure}[H]
\centering
\PaperNeighborhoodEarGraph{9}\par\smallskip
\(M_1=N(z_1),\qquad N_2=N(u_2)\setminus\{v_2\}=N(v_2)\setminus\{u_2\}.\)
\caption{The one-ear test $\mathsf D_9$. Rings mark the trial vertex $z_1$ of degree two and the middle pair $M_2$ on the earless side. Dotted frames enclose the attachment pairs, bold edges form the matching between the squares, and dashed edges are optional.}
\label{fig:ear-neighborhood-checks}
\end{figure}

\Needspace{9\baselineskip}
\begin{definition}[Double-square test $\mathsf D_9$]\label{def:d9-test}
In a nine-vertex graph $R$, choose a degree-two vertex $z_1$. Its two neighbors determine the middle pair $M_1=N(z_1)=\{u_1,v_1\}$ on the side with the ear (\cref{fig:ear-neighborhood-checks}). Determine the attachment pair on that side from
\[
 N_1=N(u_1)\setminus\{z_1\}=N(v_1)\setminus\{z_1\},\qquad |N_1|=2.
\]
On the earless side, partition the remaining four vertices into pairs $M_2,N_2$. As in \cref{def:double-squares}, require $N(u)\setminus M_2=N_2$ for each $u\in M_2$, and allow an edge within $N_2$ only if $M_2$ spans an edge. If some such choice meets the cross-edge condition on $N_1,N_2$, then $R$ passes the test, written $\mathsf D_9(R)$.
\end{definition}

\Needspace{4\baselineskip}
\begin{lemma}\label{lem:d9-recognition}
A nine-vertex graph $R$ satisfies $\mathsf D_9(R)$ if and only if it is one of the one-ear double squares in \cref{thm:nine-rule}, up to isomorphism.
\end{lemma}
\begin{proof}
The neighborhood equalities recover the ear $u_1-z_1-v_1$ and both four-cycles (\cref{fig:ear-neighborhood-checks}). On the first square the attachment edge is optional. On the second it requires the middle edge. The cross-edge condition joins the squares as in \cref{thm:nine-rule}. Conversely, the ear vertex and opposite middle pair of every listed one-ear double square satisfy the test.
\end{proof}

\begin{corollary}[Nine-vertex criterion]\label{cor:nine-criterion}
For a noncycle terminal graph $R$ on nine vertices,
\[
 R\text{ is metrizable}\quad\Longleftrightarrow\quad \mathsf S_9(R)\lor\mathsf D_9(R).
\]
\end{corollary}
\begin{proof}
By \cref{lem:d9-recognition}, $\mathsf D_9$ recognizes precisely the one-ear double squares listed alongside $\mathsf S_9$ in \cref{thm:nine-rule}.
\end{proof}

\Needspace{5\baselineskip}
\begin{theorem}[Ten vertices]\label{thm:ten-rule}
A ten-vertex terminal graph $R$ is metrizable if and only if at least one of the following holds.
\begin{enumerate}
\setlength{\itemsep}{2.5pt}\setlength{\parskip}{0pt}
\item $R$ is a cycle.
\item $R$ passes the chain test $\mathsf S_{10}$.
\item $R$ is isomorphic to one of the six two-ear double squares in \cref{def:hosts}, namely $D_{10}^i$ or $D_{10}^{i+}$ for $0\le i\le2$.
\end{enumerate}
\end{theorem}

\begin{proof}
A metrizable noncycle terminal graph of order ten contains no subdivision of \(K'_{2,4}\) \cite{chudnovsky2026structure}. If it fails \(\mathsf S_{10}\), \cref{lem:chain-or-square} gives a copy of \(D_8^0\) with two outside vertices \(z,t\). The \hyperlink{claim:external-ear}{ear restriction} in the proof of Theorem \ref{thm:nine-rule} allows only two-edge ears joining a middle pair. As at order eight, an edge \(zt\) would lie on an external ear of length at least three by two disjoint links to the base. Thus each outside vertex sees exactly one middle pair. If both ears lie on side 1, the four two-edge paths from \(u_1\) to \(v_1\) through \(a_1,b_1,z,t\) form \(K_{2,4}\). The additional path \(a_1a_2u_2b_2b_1\) joins two vertices of its four-vertex part and gives a subdivision of \(N_k\). There is one ear per side. Each ear is flat, so terminality excludes both middle edges \(u_sv_s\). The zero, one or two attachment edges give \(D_{10}^i\) for \(0\le i\le2\) up to relabeling, with \(D_{10}^{i+}\) when \(a_1b_2\) is present. Conversely, cycles are metrizable. The chain cases and the six two-ear double squares are metrizable by Lemma \ref{lem:chain-metrizability} and Theorem \ref{thm:hosts}.
\end{proof}

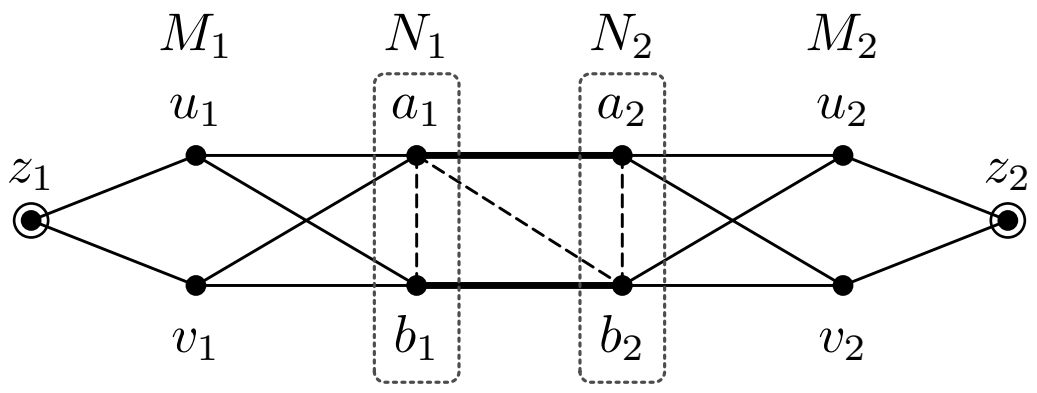
\begin{figure}[H]
\centering
\PaperNeighborhoodEarGraph{10}\par\smallskip
\(M_s=N(z_s),\qquad N_s=N(u_s)\setminus\{z_s\}=N(v_s)\setminus\{z_s\}\qquad(s=1,2).\)
\caption{The two-ear test $\mathsf D_{10}$. Rings mark the two vertices $z_1,z_2$ of degree two. Dotted frames enclose the attachment pairs, bold edges form the matching between the squares, and dashed edges are optional.}
\label{fig:two-ear-neighborhood-test}
\end{figure}

\Needspace{9\baselineskip}
\begin{definition}[Double-square test $\mathsf D_{10}$]\label{def:d10-test}
The ten-vertex graph $R$ must have exactly two degree-two vertices $z_1,z_2$. Their neighborhoods give the middle pairs $M_s=N(z_s)$ (\cref{fig:two-ear-neighborhood-test}). For each $s=1,2$, the attachment pair $N_s$ must satisfy the neighborhood equality for the side with the ear in \cref{def:d9-test}. The graph passes the double-square test, written $\mathsf D_{10}(R)$, if these four pairs $M_1,N_1,M_2,N_2$ partition $V(R)\setminus\{z_1,z_2\}$ and $N_1,N_2$ satisfy the cross-edge condition of \cref{def:double-squares}.
\end{definition}

\begin{lemma}\label{lem:d10-recognition}
A ten-vertex graph $R$ satisfies $\mathsf D_{10}(R)$ if and only if it is isomorphic to one of the six two-ear double squares in \cref{def:hosts}.
\end{lemma}
\begin{proof}
The degree-two vertices recover the two ears. On each side, the neighborhood equality for $N_s$ recovers the four-cycle, leaving $a_sb_s$ optional. The cross-edge condition gives the matching and at most one additional cross edge (\cref{fig:two-ear-neighborhood-test}). These choices give precisely the six two-ear double squares. Conversely, in each two-ear double square every middle vertex has degree three, and each attachment vertex has degree at least three from its two square edges and a matching edge. Only the ear vertices have degree two. Their neighborhoods give the required partition, and the edges between the attachment pairs satisfy the cross-edge condition.
\end{proof}

\Needspace{3\baselineskip}
\begin{corollary}[Ten-vertex criterion]\label{cor:ten-criterion}
For a noncycle terminal graph $R$ on ten vertices,
\[
 R\text{ is metrizable}\quad\Longleftrightarrow\quad \mathsf S_{10}(R)\lor\mathsf D_{10}(R).
\]
\end{corollary}
\begin{proof}
The six two-ear double squares in \cref{thm:ten-rule} are characterized by $\mathsf D_{10}$ (\cref{lem:d10-recognition}).
\end{proof}

\subsection{Terminal graphs on at least eleven vertices}\label{sec:large}

\begin{theorem}[At least eleven vertices]\label{thm:large-rule}
A terminal graph $R$ on $k\ge11$ vertices is metrizable if and only if it is a cycle or passes the chain test $\mathsf S_k$.
\end{theorem}
\begin{proof}
By the large-block theorem \cite{chudnovsky2026structure}, a metrizable $2$-connected noncycle of order $k\ge11$ with no compliant edge has a two-vertex chain skeleton or one of $K_4,W_4,\HH$. On these types, \cref{lem:chain-metrizability} characterizes metrizability by $\mathsf S_k$. This proves both directions for noncycles, and cycles are metrizable.
\end{proof}

\Needspace{8\baselineskip}
\section{Recognition algorithm and complexity}\label{sec:global}

\subsection{Recognition algorithm}\label{sec:algorithm}

The algorithm first decomposes \(G\) into blocks and uses their orders and edge counts to decide the small and overly dense cases. In each remaining block \(B\), it deletes compliant edges until it reaches a terminal graph \(R\) on the same \(k=|V(B)|\) vertices (\cref{prop:terminal-reduction}). A cycle passes immediately. For a noncycle, the row for \(k\) in \cref{tab:terminal-criteria} gives the acceptance condition. The test \(\mathsf S_k\) reads the chain lengths on the skeleton. The neighborhood tests \(\mathsf E_k,\mathsf D_k\) detect the \(K_{2,4}\) extensions and the members of the double-square family, respectively.

\begingroup
\setlength{\intextsep}{6pt plus 1pt minus 1pt}
\begin{table}[H]
\centering
\caption{Metrizability criteria for noncycle terminal graphs by order}\label{tab:terminal-criteria}
\begin{tabular}{c|l}
  Order $k$ & Acceptance condition\\ \hline
  $7$ & $\mathsf S_7(R)\lor\mathsf E_7(R)$\\
  $8$ & $\mathsf S_8(R)\lor\mathsf E_8(R)\lor\mathsf D_8(R)$\\
  $9$ & $\mathsf S_9(R)\lor\mathsf D_9(R)$\\
  $10$ & $\mathsf S_{10}(R)\lor\mathsf D_{10}(R)$\\
  $k\ge11$ & $\mathsf S_k(R)$
\end{tabular}
\end{table}

\noindent By \cref{thm:known-positive}, only blocks on at least seven vertices need testing in \cref{alg:recognition}.

\begin{algorithm}[H]
\caption{Recognizing metrizable graphs}\label{alg:recognition}
\algrenewcommand\algorithmicrequire{\textbf{Input:}}
\algrenewcommand\algorithmicensure{\textbf{Output:}}
\algtext*{EndFor}
\algtext*{EndWhile}
\small
\begin{algorithmic}[1]
\Require Adjacency lists of a finite simple undirected graph \(G\) with vertices \(0,\ldots,n-1\).
\Ensure Whether $G$ is metrizable.
\State Compute the block decomposition of $G$;
\For{each block $B$ with $k\ge7$ vertices}
  \State \algorithmicif{} $k\ge8$ and $|E(B)|>3k-6$ \algorithmicthen{} \Return \textbf{false};
  \State $R\gets B$;
  \While{$R$ is not a cycle}
    \State Scan the maximal chains of $R$, recording their endpoints and lengths;
    \State \algorithmicif{} no compliant edge is found \algorithmicthen{} \textbf{break};
    \State Delete the first compliant edge $xy$ found in this scan and update both degrees;
  \EndWhile
  \State \algorithmicif{} $R$ is a cycle \algorithmicthen{} \textbf{continue} with the next block;
  \State \algorithmicif{} $R$ fails every test for $k$ in \cref{tab:terminal-criteria} \algorithmicthen{} \Return \textbf{false};
\EndFor
\State \Return \textbf{true};
\end{algorithmic}
\end{algorithm}
\endgroup

Each scan visits the branch vertices in increasing order of their input labels and takes their unvisited incident edges in adjacency-list order. Starting along each such edge, it continues through degree-two vertices to the next branch vertex and records the chain's endpoints and length. Every edge of a $2$-connected noncycle graph lies on a unique maximal chain, so the scan covers all edges.

A chain of length at least two with adjacent ends $x,y$ witnesses the compliant edge $xy$. The algorithm deletes the edge witnessed by the first such chain in the scan and updates both endpoint degrees. If a cycle remains, the block passes. Otherwise the next scan uses the updated degrees.

\Needspace{7\baselineskip}
A full scan that finds no compliant edge ends the reduction at a noncycle terminal graph $R$. Its branch vertices are the vertices of the chain skeleton, and each recorded chain gives an edge between its endpoints labeled with its length. The algorithm first tests $\mathsf S_k(R)$ on this skeleton, where $k=|V(R)|$. If the chain test fails, it applies any neighborhood tests in the row for $k$ in \cref{tab:terminal-criteria} to $R$. One successful test suffices for the block. If every test fails, the algorithm rejects $G$. It accepts $G$ when all blocks pass.

\begin{figure}[H]
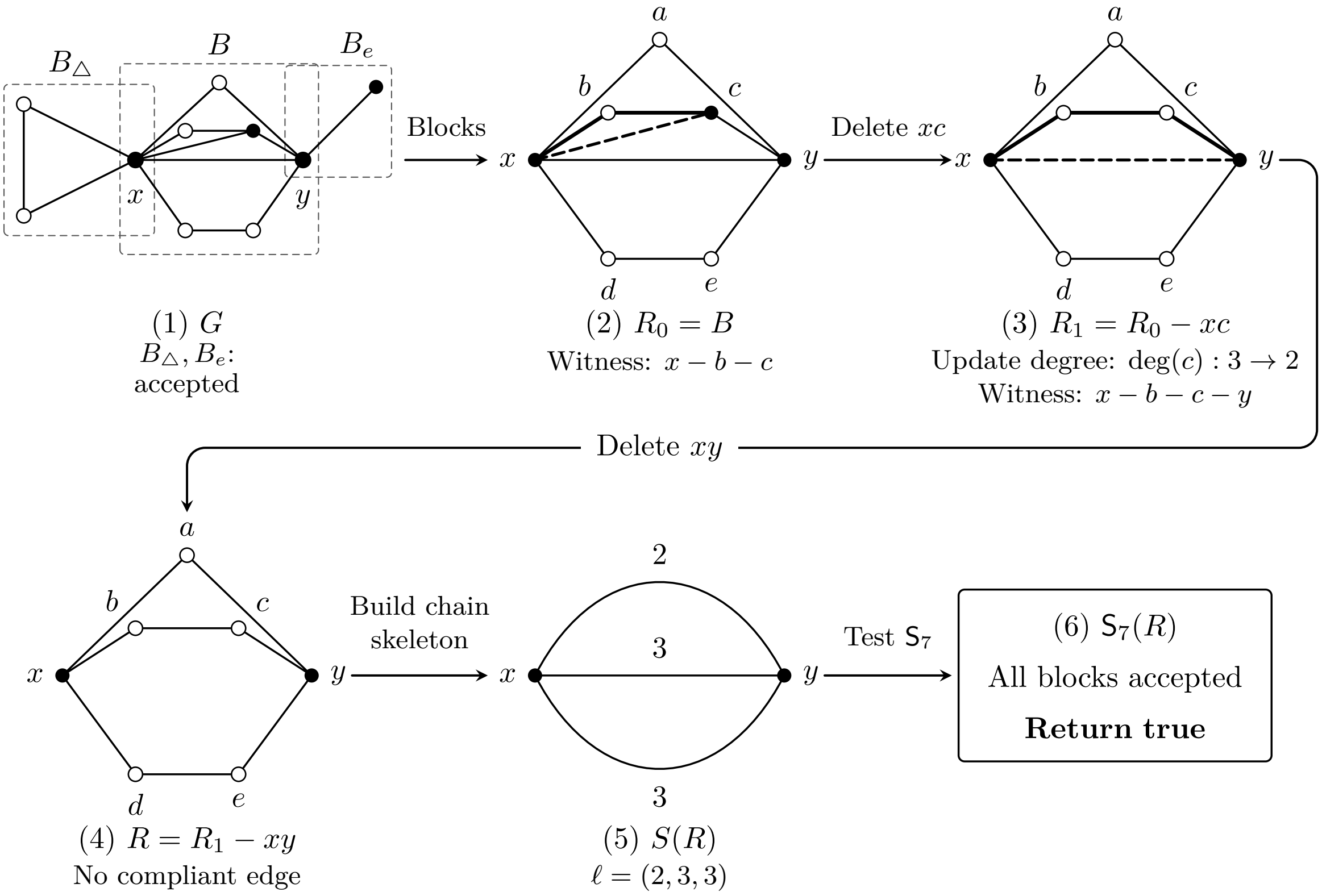

\centering
\renewcommand{\PaperDegreeUpdateLabel}{Update degree}
\PaperAlgorithmTrace
{Blocks}{Delete}{Witness}{accepted}{No compliant edge}
{Build chain\\skeleton}{Test $\mathsf S_7$}{All blocks accepted}{Return true}
\caption{A run of \cref{alg:recognition}. Dashed frames mark the blocks. In each deletion panel, the bold chain witnesses the removal of the dashed edge. The final skeleton has three parallel edges labeled \(2,3,3\), so the terminal graph \(R\) passes \(\mathsf S_7\).}
\label{fig:algorithm-trace}
\end{figure}

\Needspace{3\baselineskip}
\Cref{fig:algorithm-trace} illustrates the scan order. In panel (1), the triangle \(B_\triangle\) and bridge \(B_e\) pass immediately. The seven-vertex block \(B\) enters the loop in panel (2). Both \(x-b-c\) and \(x-a-y\) witness compliant edges. Starting at \(x\) with \(xb\) records \(x-b-c\) first, so the algorithm deletes \(xc\). In panel (3), \(c\) now has degree two and the new chain \(x-b-c-y\) witnesses the deletion of \(xy\). Panel (4) is terminal. Its three \(xy\)-chains give the parallel edges of lengths \(2,3,3\) in panel (5). The shortest arm has length two, so \(R\) passes \(\mathsf S_7\) and the algorithm accepts \(G\) in panel (6).

\subsection{Correctness and complexity}\label{sec:correctness-complexity}

\begin{proof}[Proof of \cref{thm:main}]\leavevmode\par\nopagebreak
\noindent\textbf{Correctness.}
Each iteration deletes an edge or exits, so reduction terminates. Let $B$ have $k$ vertices and $q$ edges. Blocks with $k\le6$ are metrizable (\cref{thm:known-positive}). For $k\ge8$, a metrizable block is planar \cite{cizma2022geodesic}, so $q>3k-6$ rules out metrizability.

By \cref{prop:terminal-reduction}, an edge $xy$ of a $2$-connected noncycle block is compliant if and only if a chain of length at least two joins its ends. Testing every such chain for adjacent ends finds precisely the compliant edges. Deleting any one preserves metrizability, so $B$ is metrizable exactly when its terminal graph $R$ is. A terminal cycle passes because it is metrizable. For noncycle terminal graphs, \cref{cor:seven-criterion,cor:eight-criterion,cor:nine-criterion,cor:ten-criterion} give the necessary and sufficient conditions in \cref{tab:terminal-criteria} for orders seven through ten, respectively. \Cref{thm:large-rule} gives the criterion for $k\ge11$. These tests accept exactly the metrizable blocks. Isolated vertices impose no path condition, so by \cref{prop:blocks} the algorithm returns true exactly when $G$ is metrizable.

\textbf{Time per block.} Keep the original adjacency-list order, an activity flag for each edge, and the current vertex degrees. In a block with \(k\) vertices and initially \(q\) edges, tracing all maximal chains costs \(O(k+q)\) per scan. For each chain of length at least two, save its scan index and group it by the branch vertex from which it was traced. For each nonempty group, scan its start vertex's adjacency list once. At each active neighbor store the current group's timestamp and the corresponding edge. A chain identifies a compliant edge precisely when its opposite endpoint has the current timestamp. Keep the successful query of smallest scan index across all groups, together with its stored edge. The lists contribute at most \(2q\) entries in total, and each chain requires one query.

After each deletion the graph is still \(2\)-connected on \(k\) vertices, hence has at least \(k\) edges. There are at most \(q-k\) deletions and one final scan. For a block that passes the density test, \(q\le3k-6\) when \(k\ge8\), and \(q\le21\) when \(k=7\). Thus reduction costs \(O(k^2)\).

\Needspace{9\baselineskip}
For \(7\le k\le10\), the candidate bounds in \cref{tab:neighborhood-candidates} are independent of the input size.

\begingroup
\setlength{\intextsep}{3pt}
\setlength{\abovecaptionskip}{1pt}
\begin{table}[H]
\centering
\caption{Upper bounds on the number of candidate configurations in the neighborhood tests}\label{tab:neighborhood-candidates}
\small
\renewcommand{\arraystretch}{0.92}
\begin{tabular}{@{}c|lr@{}}
  Test & Candidate choices & Upper bound\\ \hline
  \(\mathsf E_7\) & An unordered pair \(\{x,y\}\) & \(21\)\\
  \(\mathsf E_8\) & An unordered pair \(\{x,y\}\) & \(28\)\\
  \(\mathsf D_8\) & A pair \(M_1\), then two of the four vertices outside \(M_1\cup N_1\) as \(M_2\) & \(168\)\\
  \(\mathsf D_9\) & A degree-two vertex \(z_1\), then two of the remaining four as \(M_2\), leaving \(N_2\) & \(54\)\\
  \(\mathsf D_{10}\) & The unique pair when exactly two vertices have degree two & \(1\)
\end{tabular}
\end{table}
\endgroup

Neighborhood equalities or complements determine the remaining sets. Each candidate involves at most ten vertices and \(45\) possible edges, so each neighborhood test requires \(O(1)\) time. Here the chain test \(\mathsf S_k\) also takes \(O(1)\) time because the numbers of vertices and chain records are bounded.

For \(k\ge11\), use the chain records from the final scan. If the skeleton has two vertices, count the chains and check their lengths. Otherwise, compare its vertex and edge counts with those of \(K_4\), \(W_4\), and \(K_5-e\). If none matches, \(\mathsf S_k\) fails. Otherwise, the matching pair uniquely identifies the candidate base graph. Check isomorphism and the length conditions using at most \(5!\) vertex bijections. This takes \(O(k+q)\) time.

\textbf{Total time and space.} In a graph with \(c\) components, its block--cut trees give \(\sum_B(k_B-1)=n-c\), summing over all nontrivial blocks, including bridges. Within each nontrivial component, order the blocks by a traversal of its block--cut tree. Each block after the first then meets the union of the preceding blocks in exactly one cut vertex. Since \(k_B\le n\) and \(k_B\le2(k_B-1)\), we have \(\sum_B k_B^2\le2n(n-c)\). Compute the blocks by depth-first search \cite{tarjan1972depth}. Once the edges have their block labels, a pass over the vertices in input order and their adjacency lists builds ordered lists for every block in \(O(n+m)\) time. The total time is \(O(n^2+m)\). The input, block lists, degrees, activity flags, and the chain records and timestamp arrays for the current block occupy \(O(n+m)\) words in all.
\end{proof}

\section{Conclusion}\label{sec:conclusion}

In this paper, we have established structural criteria for the metrizability of subdivisions of $K_4$, $W_4$, and $K_5-e$, and classified the metrizable terminal graphs on seven to ten vertices. Together with the known characterization of theta graphs and the structural theorem for terminal graphs on at least eleven vertices, our results provide a complete structural characterization of metrizable terminal graphs of all orders. The sufficiency of the criteria is established through explicit constructions of positive edge weights. Based on these structural results, we have developed a deterministic recognition algorithm with $O(n^2+m)$ running time and $O(n+m)$ space.

Several questions remain for further investigation. One natural direction is to improve the running time of the recognition algorithm. In particular, it would be interesting to determine whether the quadratic dependence on $n$ can be eliminated, possibly leading to a linear-time algorithm. Another direction is to develop certificate-producing recognition algorithms. When an input graph is not metrizable, such an algorithm could output an explicit consistent path system that cannot be realized by positive edge weights, or a suitable structural obstruction. This would provide a more informative recognition procedure and further clarify the structural reasons for non-metrizability.

\bibliographystyle{abbrv}
\AddToHookNext{cmd/bibitem/before}{\addcontentsline{toc}{section}{\refname}}
\bibliography{bib/references}

\begin{thebibliography}{1}

\bibitem{bandelt1986distance}
H.-J. Bandelt and H.~M. Mulder.
\newblock Distance-hereditary graphs.
\newblock {\em Journal of Combinatorial Theory, Series B}, 41(2):182--208,
  1986.

\bibitem{chudnovsky2026structure}
M.~Chudnovsky, D.~Cizma, and N.~Linial.
\newblock The structure of metrizable graphs.
\newblock {\em Discrete \& Computational Geometry}, 75(1):73--92, 2026.

\bibitem{cizma2022geodesic}
D.~Cizma and N.~Linial.
\newblock Geodesic geometry on graphs.
\newblock {\em Discrete \& Computational Geometry}, 68(1):298--347, 2022.

\bibitem{diestel2010graph}
R.~Diestel.
\newblock {\em Graph theory}, volume 173 of {\em Graduate Texts in
  Mathematics}.
\newblock Springer, fourth edition, 2010.

\bibitem{howorka1977characterization}
E.~Howorka.
\newblock A characterization of distance-hereditary graphs.
\newblock {\em The Quarterly Journal of Mathematics}, 28(4):417--420, 1977.

\bibitem{lovasz1965graphs}
L.~Lov{\'a}sz.
\newblock On graphs not containing independent circuits.
\newblock {\em Mat. Lapok}, 16:289--299, 1965.
\newblock In Hungarian.

\bibitem{tarjan1972depth}
R.~Tarjan.
\newblock Depth-first search and linear graph algorithms.
\newblock {\em SIAM Journal on Computing}, 1(2):146--160, 1972.

\bibitem{wang2026complete}
G.~Wang.
\newblock A complete classification of metrizable and strictly metrizable theta
  graphs.
\newblock arXiv:2606.16357v2, 2026.
\newblock \url{https://arxiv.org/abs/2606.16357v2}.

\end{thebibliography}

\end{document}